\documentclass[11pt,a4paper,reqno]{amsart}
\usepackage[hmargin=25mm,vmargin=30mm]{geometry}
\usepackage{amssymb}
\usepackage{microtype}
\usepackage{booktabs}
\usepackage[hidelinks,bookmarksnumbered,bookmarksdepth=3,hypertexnames=false]{hyperref}
\hypersetup{
  pdftitle={Newton polygons and exceptional zeros of Pellarin L-series},
  pdfauthor={Junrong Luo and Su Hu}
}

\makeatletter
\renewcommand{\l@section}{\@tocline{1}{3pt}{1pc}{}{\bfseries}}
\renewcommand{\l@subsection}{\@tocline{2}{0pt}{3pc}{3pc}{\small}}
\makeatother

\newtheorem{theorem}{Theorem}[section]
\newtheorem{lemma}[theorem]{Lemma}
\newtheorem{proposition}[theorem]{Proposition}
\newtheorem{corollary}[theorem]{Corollary}
\theoremstyle{definition}
\newtheorem{definition}[theorem]{Definition}
\theoremstyle{remark}
\newtheorem{remark}[theorem]{Remark}
\newtheorem{example}[theorem]{Example}
\numberwithin{equation}{section}

\allowdisplaybreaks[2]

\newcommand{\F}{\mathbb F}
\newcommand{\Fp}{\mathbb F_p}
\newcommand{\Fq}{\mathbb F_q}
\newcommand{\ZZ}{\mathbb Z}
\newcommand{\Cinf}{\mathbb C_\infty}
\newcommand{\Abar}{\overline{\F}_q}
\newcommand{\cL}{\mathcal L}
\newcommand{\cD}{\mathcal D}
\newcommand{\cB}{\mathcal B}
\newcommand{\cP}{\mathcal P}
\newcommand{\I}{\mathcal I}
\newcommand{\wtp}{\widetilde\pi}
\newcommand{\ind}{\mathbf 1}
\newcommand{\uu}{\mathbf u}
\newcommand{\xx}{\mathbf x}
\newcommand{\yy}{\mathbf y}
\newcommand{\ordX}{\operatorname{ord}_X}
\DeclareMathOperator{\ord}{ord}
\DeclareMathOperator{\sort}{sort}
\DeclareMathOperator{\pred}{pred}
\DeclareMathOperator{\cost}{cost}
\DeclareMathOperator{\Disc}{Disc}
\DeclareMathOperator{\Gal}{Gal}
\DeclareMathOperator{\Tr}{Tr}
\DeclareMathOperator{\length}{length}
\DeclareMathOperator{\Fitt}{Fitt}
\DeclareMathOperator{\num}{num}

\title[Newton polygons and exceptional zeros]
  {Newton polygons and exceptional zeros of~Pellarin~$L$-series}

\author[J. Luo]{Junrong Luo}
\address{School of Mathematics and Statistics, Wuhan University, Wuhan, Hubei 430072, China}
\email{\href{mailto:junrong_luo@whu.edu.cn}{junrong\_luo@whu.edu.cn}}

\author[S. Hu]{Su Hu}
\address{Department of Mathematics, South China University of Technology, Guangzhou, Guangdong 510640, China}
\email{\href{mailto:mahusu@scut.edu.cn}{mahusu@scut.edu.cn}}


\begin{document}

\begin{abstract}
For a prime power $q=p^f$, call $N\ge1$ admissible if
$N\equiv1\pmod{q-1}$ and its base-$q$ digit sum is at least $q$. We
prove that the polynomial factor $B_N(X,\theta)$ of the one-variable
Pellarin $L$-series over $\Fq[\theta]$ has no zero at $\theta^{p^j}$
for $j\in\ZZ$, settling a conjecture of Angl\`es, Ngo Dac and Tavares
Ribeiro. Cyclic digit grouping at $X=0$ and finite path optimization at
$X=\infty$ determine both Newton polygons of $B_N(X,Z)$ in $Z$ even where
power-sum methods fail, each with distinct slopes of non-$p$-power
magnitude. A Hasse derivative filtration gives the counts and $p$-power
multiplicities of distinct exceptional zeros by valuation, not
determined by the Newton polygons. For explicit nondegenerate
Bernoulli--Carlitz sequences $BC_{q^j(m+1)-1}$ ($q-1\mid m>0$), we
prove exponential asymptotics in $j$ for the total degree of new simple
prime divisors above a degree threshold quadratic in $j$. For prime
$d\to\infty$ and $t=o(\log d)$, at most a proportion $q^{-d/f+o(d)}$ of degree-$d$
primes divide the numerator of $BC_{q^d-N}$ for some admissible
$N<q^d$ having at most $t$ nonzero base-$q$ digits, with sharp exponent
over $\F_4$ for $t=4$. The Herbrand--Ribet--Taelman theorem
transfers both estimates to prime conductors supporting nonzero
class-module components.
\end{abstract}
\maketitle
\setcounter{tocdepth}{2}
\tableofcontents

\section{Introduction}\label{sec:intro}
Let $\mathrm B_n$ denote the $n$th Bernoulli number. For a positive even
integer $n$, Euler's formula for the Riemann zeta function reads
\[
 \frac{\zeta(n)}{(2\pi i)^n}=-\frac{\mathrm B_n}{2\,n!}.
\]
By the theorem of von Staudt and Clausen the denominator of
$\mathrm B_n$ in lowest terms is the product of the primes $\ell$
such that $\ell-1\mid n$. Much less is known about its numerator.
For instance, B\'erczes and Luca \cite[Theorem~1]{BL} proved that
for almost all positive integers $m$ the numerator of $\mathrm B_{2m}$
has a prime divisor greater than $\frac14\log m$.

Kummer's criterion suggests asking whether the numerator of
$\mathrm B_n$ has a prime divisor $\ell>n+1$. Indeed, an odd
prime $\ell$ divides the class number of $\mathbb Q(\mu_\ell)$ if and only if it divides the
numerator of some $\mathrm B_n$ with $n$ even and $2\le n\le\ell-3$.
The theorem of Herbrand and Ribet \cite[Main Theorem~(1.1)]{Ribet}
specifies the part of the class group to which each such $n$ contributes.
If $\chi_\ell$ is the character giving the action on $\mu_\ell$, then
$\mathrm B_n\equiv0\pmod\ell$ if and only if the
$\chi_\ell^{1-n}$-eigenspace of the class group modulo $\ell$ is nonzero.
Fix an odd integer $k\ge3$. For $\ell\ge k+2$, taking $n=\ell-k$
gives $\chi_\ell^{1-n}=\chi_\ell^k$. The conjecture that
$\mathrm B_{\ell-k}\not\equiv0\pmod\ell$ for infinitely many
primes $\ell$ \cite[Conjecture~A]{ANT} is equivalent, by
\cite[(7.2)]{Kaneko}, to the nonvanishing of the finite double
zeta value of index $(1,k-1)$.

Let $\Fq$ be a finite field of order $q=p^f$ and characteristic $p$,
and let $\theta$ be an indeterminate over $\Fq$. The analogue of $\ell-k$ is
$q^d-N$, with $N>1$ fixed and $N\equiv1\pmod{q-1}$. Angl\`es, Ngo Dac and Tavares Ribeiro
\cite[Theorem~B]{ANT} proved that the Bernoulli--Carlitz number
$BC_{q^d-N}$ is nonzero modulo \emph{every} prime of degree $d$
in $\Fq[\theta]$ for all sufficiently large $d$. When the
base-$q$ digit sum of $N$ is at least $q$, their proof uses a
polynomial $B_N(X,Z)$ associated with a Pellarin $L$-series $L_N(X)$.
In this case, for $q^d>N$, a prime of degree $d$ divides the
numerator of $BC_{q^d-N}$ if and only if it divides $B_N(\theta,\theta)$.

Up to a nonzero constant, $L_N(X)$ factors as $B_N(X,\theta)$ times an
infinite product whose zeros lie on the $q$-power Frobenius orbit of
$\theta$. Angl\`es, Ngo Dac and Tavares Ribeiro conjectured that
$B_N(X,\theta)$ has no zero on this orbit. We compute the Newton
polygons of $B_N$ in $Z$ at $X=0$ and $X=\infty$. At each place
$B_N$ splits completely with distinct root valuations. At zero
none of the orders is a power of $p$, which proves the conjecture.
Thus the roots of $B_N(X,\theta)$ are precisely the \emph{exceptional
zeros} of $L_N$, those outside the Frobenius orbit. The polygon
at infinity gives their valuations. We also compute their multiplicities.

For $e\ge0$, nonvanishing at $\theta^{q^{-e}}$ means that the
graph $Z=X^{q^e}$ is not a component of the curve $B_N(X,Z)=0$.
For $q^e>N$ this follows already from the proof of
\cite[Lemma~4.2]{ANT}. In this range a prime $P$ of degree
at least $e$ divides the numerator of $BC_{q^e-N}$ if and
only if a root of $P$ is the $X$-coordinate of a point of intersection.

Fix a positive multiple $m$ of $q-1$. Appending $j$ copies of
the digit $q-1$ to $m$ in base $q$ gives $n_j=q^j(m+1)-1$.
For an explicit class of such $m$ and all sufficiently large $j$,
the numerator of $BC_{n_j}$ has a prime divisor $P$ which occurs
to the first power and divides none of the preceding numerators.
For suitable $c>0$ the sum of the degrees of such primes $P$
with $\deg P>cj^2$ is asymptotic to $Dq^j$ for an explicit $D>0$.

We next fix $d$ and let $N$ run over the integers $1<N<q^d$
with $N\equiv1\pmod{q-1}$ and at most $t$ nonzero base-$q$ digits.
For fixed $t$, as $d$ tends to infinity through primes, the
proportion of primes of degree $d$ dividing at least one of
the numerators of $BC_{q^d-N}$ is at most
$q^{-d/f+o(d)}$. Over $\F_4$ four nonzero digits suffice to attain
this exponent.

For each prime $P$ contributing to the degree sum above, put
$d=\deg P$ and write $n_j=q^d-N$. Since $d>cj^2$, the proportion
of nonzero digits among the $d$ base-$q$ digits of $N$ tends to
one as $j\to\infty$. In the second problem this proportion is
at most $t/d$.

\subsection{Background and setup}
We use the usual notation
\[
 A=\Fq[\theta],\qquad K=\Fq(\theta),\qquad K_\infty=\Fq((1/\theta)).
\]
Write $\Cinf$ for the completion of an algebraic closure of $K_\infty$,
with $v_\infty(\theta)=-1$. We denote by $A_{+,d}$ the set of monic
polynomials of degree $d$ in $A$ and put $A_+=\bigcup_{d\ge0}A_{+,d}$.
The series defining the Carlitz zeta values
\[
 \zeta_A(n)=\sum_{a\in A_+}\frac{1}{a^n}\in K_\infty
 \qquad(n\ge1)
\]
converges even for $n=1$. For the analogue of Euler's formula one
replaces the multiplicative group by the Carlitz module $C$, on
which $\theta$ acts by $C_\theta(x)=\theta x+x^q$.

We follow \cite[p.~138 and Theorems~9.2--9.3]{Carlitz} and
\cite[pp.~982--983]{ANT} for the factorial and exponential of Carlitz
and the Bernoulli--Carlitz numbers. For the base-$q$ expansion $n=\sum_h n_hq^h$ we put
\begin{gather*}
 \mathfrak D_h=\prod_{0\le i<h}(\theta^{q^h}-\theta^{q^i}),\qquad
 \Pi\Bigl(\sum_h n_hq^h\Bigr)=\prod_h\mathfrak D_h^{n_h}
 \quad(0\le n_h<q),\\
 e_C(z)=\sum_{h\ge0}\frac{z^{q^h}}{\mathfrak D_h},\qquad
 \frac{z}{e_C(z)}=\sum_{n\ge0}\frac{BC_n}{\Pi(n)}z^n .
\end{gather*}
Here $\mathfrak D_0=\Pi(0)=1$ and $BC_n=0$ unless $q-1\mid n$.
The exponential satisfies $e_C(\theta z)=C_\theta(e_C(z))$ and its
kernel is $\wtp A$ for a fundamental period $\wtp$. Carlitz's formula
is
\[
 \frac{\zeta_A(n)}{\wtp^n}=\frac{BC_n}{\Pi(n)}
 \qquad(n>0,\ q-1\mid n).
\]

Taelman's class number formula \cite[Theorem~1]{Taelman} expresses
a special $L$-value of a Drinfeld module as the product of a
regulator and the monic generator of the Fitting ideal of a finite
$A$-module, the class module. For $C$ over $A$ the class module is
zero and the regulator is $\log_C(1)=\zeta_A(1)$, where $\log_C$
is the inverse of $e_C$ near the origin \cite[Example~3]{Taelman}.
To obtain the analogue of the cyclotomic class groups considered
above we take $C$ over the rings of integers of its division fields.

By a prime we mean a monic irreducible polynomial in $A$. For a prime
$P$ of degree $d$ put $C[P]=\ker C_P$ and $K(P)=K(C[P])$. Write
$\mathcal O(P)$ for the integral closure of $A$ in $K(P)$ and set
$K(P)_\infty=K(P)\otimes_K K_\infty$. For $p$-divisibility of the class number
of the maximal real subfield see \cite{Feng,LL}. We consider
the Taelman class module and its eigenspaces modulo $P$,
\begin{align*}
 H_P&=C(K(P)_\infty)\big/\bigl(e_C(K(P)_\infty)+C(\mathcal O(P))\bigr),\\
 V_P(N)&=\{v\in H_P/PH_P:\sigma_a v=(a\bmod P)^N v
                  \text{ for all }a\in A,\ P\nmid a\},
\end{align*}
where $\sigma_a$ acts on $C[P]$ by $C_a$ under the identification
$\Delta_P=\Gal(K(P)/K)\simeq(A/P)^\times$.
Angl\`es and Taelman \cite[Theorem~A]{AT15} proved an equivariant
class number formula over $A[\Delta_P]$ for the $L$-values at $1$
of the characters of $\Delta_P$.

Write $\num$ for the monic numerator in lowest terms. For
$2\le N\le q^d-2$ with $N\equiv1\pmod{q-1}$ the
Herbrand--Ribet--Taelman theorem gives
\[
 P\mid\num(BC_{q^d-N})\quad\Longleftrightarrow\quad V_P(N)\ne0.
\]
For $n=q^d-N$ we have $1-n\equiv N\pmod{q^d-1}$, just as in the
classical case. See \cite[Theorems~1 and~6]{HRT},
\cite[Theorem~C]{AT15} and the refinement in \cite[Theorem~9.16]{APT}.
The condition $q-1\mid n$ says precisely that the character of
exponent $N$ restricts to the identity on $\Fq^\times$. We call $N$
the \emph{complement} of $n$ with respect to $q^d$.
For example, over $\F_2$ the only entry in Taelman's table
\cite[Table~1]{HRT} for primes of degree at most five is
\[
 P=\theta^4+\theta+1,\qquad n=9.
\]
Thus $P\mid\num(BC_9)$, or equivalently $V_P(7)\ne0$, since
$2^4-9=7$. We shall return to this example below.

Angl\`es and Pellarin \cite[Theorem~2 and Conjecture~3]{AP}
related the nonvanishing of $BC_{q^d-N}$ modulo primes of large
degree $d$, for fixed $N$, to the zeros of a multivariable
$L$-series. If $\ell_q$ denotes the base-$q$ digit sum, the nonvanishing result
of \cite[Theorem~B]{ANT} states that, for $1<N<q^d$ with
$N\equiv1\pmod{q-1}$,
\[
 BC_{q^d-N}\not\equiv0\pmod P
 \qquad\text{whenever}\qquad d\ge N\frac{\ell_q(N)-1}{q-1}.
\]
To see how the digit sum enters this question, let $\alpha$ be a
root of $P$. Under the embedding $A/P\hookrightarrow\Abar$ sending
$\theta$ to $\alpha$, the character occurring in $V_P(N)$ takes the
value $a(\alpha)^N$ at $\sigma_a$. In fact, if
$N=\sum_{h=0}^{d-1}b_hq^h$ is the base-$q$ expansion, then
\[
 a(\alpha)^N=\prod_{h:\,b_h\ne0}a(\alpha^{q^h})^{b_h}.
\]
The sum $\ell_q(N)=\sum_h b_h$ is the \emph{type} of the character
\cite[\S9.1.1]{APT}. The number of distinct conjugates of $\alpha$
at which we evaluate $a$ is the number of nonzero digits of $N$.

\emph{Pellarin $L$-series and power sums.}
Making these evaluations first at independent indeterminates
$t_1,\ldots,t_s$ leads to the $L$-series of Pellarin \cite{Pellarin}.
The series
\[
 \cL_s(\mathbf t)=\sum_{d\ge0}\sum_{a\in A_{+,d}}
                  \frac{a(t_1)\cdots a(t_s)}{a(\theta)}
\]
belongs to the Tate algebra $K_\infty\langle t_1,\ldots,t_s\rangle$.
For $s=1$, Pellarin's formula \cite[Theorem~1]{Pellarin} reads
\[
 \cL_1(t)=\frac{\wtp}{(\theta-t)\omega(t)},\qquad
 \omega(t)=\lambda_\theta\prod_{\nu\ge0}
               (1-t/\theta^{q^\nu})^{-1},
\]
where $\lambda_\theta^{q-1}=-\theta$ and the period is chosen so that
$(\theta-t)\omega(t)$ takes the value $\wtp$ at $t=\theta$.
The Anderson--Thakur function $\omega$ \cite[\S2.5]{AT} satisfies
$\sigma\omega=(t-\theta)\omega$, where $\sigma$ raises the
coefficients to the $q$th power and fixes the indeterminates.

We now specialize the $t_i$ to powers of one indeterminate $X$.
For a positive integer $N$ write
\begin{equation}\label{digits}
 N=\sum_{h\ge0}b_hq^h=\sum_{j=1}^s q^{h_j},\qquad
 0\le b_h<q,\qquad s=\ell_q(N).
\end{equation}
Since $a(X^{q^h})=a(X)^{q^h}$, taking $t_j=X^{q^{h_j}}$ gives
\[
 L_N(X)=\sum_{d\ge0}\ \sum_{a\in A_{+,d}}\frac{a(X)^N}{a(\theta)}.
\]
On the closed unit disc each summand of degree $d$ has absolute value
at most $|\theta|^{-d}$, and the sum taken by degrees extends to an
entire function on $\Cinf$ \cite[Corollary~5.2]{ANT}. At a root
$\alpha$ of $P$ we recover the $L$-value at $1$ for the character
$a\mapsto a(\alpha)^N$ modulo $P$.
If $s=1$, then $N=q^a$ and Pellarin's formula gives all the zeros of
$L_N(X)=L_1(X^{q^a})$. They are $\theta^{q^j}$ for $j\ge1-a$, each
of multiplicity $q^a$. We interpret negative iterates of Frobenius
in a perfect closure.

The $L$-series of Pellarin occur in deformations of the Goss zeta
function \cite[\S2.1]{AP}, \cite[\S4.2.4]{APT}, \cite{ANTtw}.
In the Goss zeta function one studies the zeros in the variable $z$
which records the degree of $a\in A_+$. For $q=p$, Wan \cite{Wan}
computed the slopes by truncating the expansion of a $p$-adic integer.
Extending the argument of Diaz-Vargas \cite[p.~317]{DV} for prime
fields, Sheats \cite{Sheats} proved for arbitrary $q$ that the
zeros are simple and belong to $K_\infty$. For ordinary curves
Kramer-Miller and Upton \cite{KMU} used a trace formula.
In $L_N(X)$ we sum over all degrees and study the zeros in $X$.
The power sums $S_i(N)=\sum_{a\in A_{+,i}}a(X)^N$ occur in both
questions. At weight $-N$ the coefficient of $z^i$ in the Goss
zeta function is a scalar multiple of $S_i(N)|_{X=\theta}$.
Sheats proved that for each nonzero power sum a unique composition
of $N$ without carries in base $p$ gives the leading term. For
$q-1\mid N$, Gekeler \cite[\S4]{Gekeler} gave an algorithm for the
composition of maximal length.
By the B\"ockle--Sheats formula
\cite[Theorem~1.2(a)]{Boeckle}, \cite{Sheats},
\[
 \max\{i:S_i(N)\ne0\}
   =\min_{b\ge0}\left\lfloor\frac{\ell_q(p^bN)}{q-1}\right\rfloor .
\]
Perkins \cite[Theorems~1.3 and~3.1]{Perkins} proved the multivariable analogue.

\subsection{Main results}
Suppose henceforth, unless otherwise specified, that
$N\equiv1\pmod{q-1}$ and $s>1$, so that $s=q+(q-1)r$ with $r\ge0$.
In this range the zeros of $\cL_s$ cancel all the poles of the
product of the $\omega(t_i)$. Indeed, Angl\`es and Pellarin
\cite[Corollary~21]{AP} showed that
\[
 \cB_s(\mathbf t,\theta)=
 (-1)^{r+1}\frac{\cL_s(\mathbf t)\omega(t_1)\cdots\omega(t_s)}{\wtp}
\]
is a symmetric polynomial in the $t_i$ with coefficients in $A$.
By the class number formula of Angl\`es, Pellarin and Tavares
Ribeiro \cite[Theorem~5.11, Proposition~7.2 and Theorem~7.7]{APT},
$\cB_s$ generates the Fitting ideal over $A[\mathbf t]$ of the
class module of $\phi_\theta=\theta+\bigl(\prod_i(t_i-\theta)\bigr)\sigma$.
This module is free of rank $r$ over $\Fq[\mathbf t]$.

Thus $\cB_s(\mathbf t,Z)$ is the characteristic polynomial of
$\theta$ on the class module. As in \cite[Theorem~3.2 and \S4.1]{ANT}, put
$B_N(X,Z)=\cB_s(X^{q^{h_1}},\ldots,X^{q^{h_s}},Z)$ and write
\begin{equation}\label{coeff}
 B_N(X,Z)=\sum_{i=0}^r A_i(X)Z^{r-i}\in\Fp[X,Z],\qquad A_0=1.
\end{equation}
For $s=q$ we have $B_N=1$. If $s>q$ and $N\le q^d-2$, let $\alpha$
be a root of a prime $P$ of degree $d$. Then
$B_N(\alpha,Z)$ generates the Fitting ideal over $\Fq(\alpha)[Z]$
of the component of $H_P\otimes_{\Fq}\Fq(\alpha)$ on which $\sigma_a$
acts by $a(\alpha)^N$, with $Z$ acting by $\theta$
\cite[Corollary~9.3]{APT}.

Setting $Z=\theta$ and using $B_N(0,Z)=Z^r$ and $L_N(0)=L_1(0)\ne0$,
we deduce from \cite[(4.2), (5.7)]{ANT} that
\begin{equation}\label{normalized}
 \frac{L_N(X)}{L_N(0)}
 =\frac{B_N(X,\theta)}{\theta^r}
   \prod_{\substack{h\ge0\\ b_h>0}}\prod_{\nu\ge0}
   \left(1-\frac{X^{q^h}}{\theta^{q^\nu}}\right)^{b_h}.
\end{equation}
The zeros of the infinite product,
$S_N=\{\theta^{q^j}:j\in\ZZ,\ Nq^j\ge1\}$, are the \emph{trivial
zeros} of $L_N$. The remaining zeros are called \emph{exceptional}.
By \eqref{normalized} every exceptional zero is a root of
$B_N(X,\theta)$ of the same multiplicity
\cite[Proposition~5.10]{ANT}. The converse holds if the two
factors have no common zero.

Angl\`es, Ngo Dac and Tavares Ribeiro \cite[Conjecture~D]{ANT}
conjectured that $B_N(X,\theta)$ has no zero on the whole orbit
$\{\theta^{q^j}:j\in\ZZ\}$, including the points with $Nq^j<1$.
They proved nonvanishing at every $a\in A$, in particular at every
$\theta^{p^j}$ with $j\ge0$ \cite[Theorem~4.4]{ANT}. For negative
$q$-power iterates they treated prime fields and the $q$-minimal
indices, for which the minimum in the power-sum degree formula
is attained at $b=0$ \cite[Theorems~6.8 and~7.7]{ANT}.
Write $k=\lfloor\log_q N\rfloor$. If $f\nmid j$, choose $c\in\Fq$
with $c^{p^j}\ne c$. Then $B_N(c^{p^j},c)=(c-c^{p^j})^r\ne0$
by \cite[Lemma~4.1(4)]{ANT}. For $h>k$ the point $\theta^{q^{-h}}$
is excluded by the bound $v_\infty(x)\le-1/N$ for roots $x$ of
$B_N(X,\theta)$ in \cite[proof of Lemma~4.2]{ANT}. It remains to
treat $\theta^{q^{-h}}$, $1\le h\le k$, when $q>p$ and $N$ is
not $q$-minimal.
Our first result gives nonvanishing on the full $p$-power orbit.

\begin{theorem}\label{orbit}
For every prime power $q=p^f$ and every positive integer
$N\equiv1\pmod{q-1}$ with $\ell_q(N)\ge q$,
\[
 B_N(\theta^{p^j},\theta)\ne0\qquad(j\in\ZZ).
\]
\end{theorem}

\noindent
The case $j\in f\ZZ$ establishes Conjecture~D.

\emph{The two Newton polygons.}
We ask how the characteristic polynomial $B_N(X,Z)$ factors
in $Z$ over $\Fp((X))$ and $\Fp((1/X))$, and what the orders
of its roots are at the two places.
For $q$-minimal $N$, Angl\`es, Ngo Dac and Tavares Ribeiro
\cite[Theorems~6.8 and~7.7]{ANT} used truncated $L$-series and
power sums to compute the Newton polygon in $X$ of
$\theta^{-r}B_N(X,\theta)$ at infinity. Its vertices are $(\deg_X S_i(N),i)$ for $0\le i\le r$,
and all root valuations lie in the interval
$(-q^{-k},-q^{-(k+1)})$. This excludes the negative $q$-power
iterates. For other $N$ the formula for the vertices can fail
even when all the power sums in the formula are nonzero. For $q=4$ and $N=106$
one has $r=1$ and
$S_1(106)\ne0$, yet $\deg_X S_1(106)=64$ whereas $\deg_X A_1=40$.
For $q=4$ and $N=682$ the last power sum needed in the formula
vanishes. Here $r=2$, $S_2(682)=0$ and $\deg_X A_2=680$.
The two root valuations $-1/640$ and $-1/40$ lie on opposite sides
of $-4^{-4}$ \cite[pp.~1022--1023]{ANT}.

For Theorem~\ref{orbit} we need only the polygon at $X=0$.
Indeed, since $\theta$ is transcendental, a zero at $\theta^{p^j}$
would give the identity $B_N(X,X^{p^{-j}})=0$. It therefore
suffices to exclude powers of $p$ among the orders at zero.
At infinity, Angl\`es, Ngo Dac and Tavares Ribeiro
\cite[Corollaries~6.10 and~7.9(2)]{ANT} proved that $B_N$ has
$r$ simple roots in $\Fp((1/X))$ for $q$-minimal $N$, in
particular over a prime field. We prove that $B_N$ splits into
distinct linear factors over both $\Fp((X))$ and $\Fp((1/X))$
for every $N$ under consideration. We compute all $r$ orders
at zero and all $r$ pole orders at infinity, even when some
of the $S_i(N)$ with $i\le r$ vanish.

Suppose $r\ge1$. For $0\le b<f$ put
\[
 \mu_b(N)=\left\lfloor\frac{\ell_q(p^bN)-1}{q-1}\right\rfloor,\qquad
 M=M(N)=\min_{0\le b<f}\mu_b(N),
\]
so that $\mu_0(N)=r+1$ and $1\le M\le r+1$.
Thus $N$ is $q$-minimal if and only if $M=r+1$. For $q>2$ the
B\"ockle--Sheats formula identifies $M$ with the largest $i$
for which $S_i(N)\ne0$. If $M\le r$, put
$\tau=f-\min\{1\le b<f:\mu_b(N)=M\}$.
We normalize $\ordX X=1$ and put $\ordX 0=+\infty$.

\begin{theorem}\label{polygons}
Suppose $r\ge1$. All coefficients $A_i$ are nonzero. Put
$F_i=\ordX A_i$, $D_i=\deg_X A_i$, and for $1\le i\le r$ write
$\rho_i=F_i-F_{i-1}$ and $\lambda_i=D_i-D_{i-1}$.
\begin{enumerate}
\item[(1)] At zero one has
\[
 1<\rho_1<\cdots<\rho_r<N,\qquad \rho_i\notin p^\ZZ,
\]
with at most one $\rho_i$ in each interval $(p^v,p^{v+1})$, $v\in\ZZ$.
As a polynomial in $Z$, $B_N$ has $r$ distinct roots in $X\Fp[[X]]$
of orders $\rho_1,\ldots,\rho_r$. For every $j\in\ZZ$,
\[
 \ordX B_N(X,X^{p^j})=\sum_{i=1}^r\min\{\rho_i,p^j\}.
\]
\item[(2)] At infinity one has
\begin{equation}\label{strict}
 N>\lambda_1>\cdots>\lambda_r>1,\qquad
 \lambda_i\equiv1\pmod{q-1},\qquad \lambda_i\notin p^\ZZ.
\end{equation}
The $r$ roots in $Z$ belong to $\Fp((1/X))$ and have respective pole
orders $\lambda_1,\ldots,\lambda_r$. If $M\le r$, then
\begin{equation}\label{tailbound}
 \lambda_k>\sum_{i=k+1}^r\lambda_i+(p-1)p^\tau\qquad(M\le k\le r).
\end{equation}
\end{enumerate}
\end{theorem}

Part~(1) implies Theorem~\ref{orbit}, the case $r=0$ being
trivial. By part~(2), the Newton polygon in $X$ of
$\theta^{-r}B_N(X,\theta)$ at infinity has vertices $(D_i,i)$ for
$0\le i\le r$ (see the proof of Theorem~\ref{fact}). For $q$-minimal
$N$, comparison with \cite[Theorems~6.8(2) and~7.7(2)]{ANT} gives
$D_i=\deg_X S_i(N)$.

Both polygons enter the following intersection count.
For every integer $a\ge0$ and every $c\in\overline{\F}_q^\times$,
the curves $B_N(X,Z)=0$ and $Z=cX^{p^a}$ have precisely
\[
 \sum_{i=1}^r\bigl(\max\{\lambda_i,p^a\}-\min\{\rho_i,p^a\}\bigr)
\]
affine intersections with $X\ne0$, counted with multiplicity.
Indeed, no $\lambda_i$ or $\rho_i$ is a power of $p$. Factoring
at infinity gives the degree of $B_N(X,cX^{p^a})$ as the sum of
the maxima, and factoring at zero gives its order there as the
sum of the minima (cf.~Corollary~\ref{split} for $c=1$).

At infinity, Proposition~\ref{initial} gives $q^k<\lambda_i<N$
for $1\le i<M$, where $k=\lfloor\log_q N\rfloor$. The lower bound
can fail at $i=M$ even though $S_M(N)\ne0$. For instance,
$q=4$ and $N=106$ give $M=1$ and $\lambda_1=40<4^3$.
For $M\le i\le r$, \eqref{tailbound} shows that $\lambda_i$
exceeds the sum of all subsequent pole orders.
Over a prime field, $M=r+1$ and the two lists take the simple form
\[
 \rho_i=d_0(1+(p-1)i),\qquad \lambda_i=N-d_0((p-1)i)
 \qquad(1\le i\le r),
\]
where $d_0(u)$ is the sum of the first $u$ summands in \eqref{digits}
arranged in increasing order, with repetitions. For $q=4$ and
$N=682=2+8+32+128+512$ we have $M=\tau=1$ and
\[
 (\rho_1,\rho_2)=(10,160),\qquad (\lambda_1,\lambda_2)=(640,40),
\]
so $\lambda_2<4^4<\lambda_1$. For $Z=cX^{64}$ the intersection count above is
$(640+64)-(10+64)=630$ for every $c\ne0$.
Here $v_2(640)=7$ and $v_2(40)=3$. More generally, for
$q=p^2$ the valuations $v_p(\lambda_i)$,
$M\le i\le r$, are odd and strictly decreasing
(Theorem~\ref{twolayers}).

We use the class-module determinant \cite[(3.2)]{ANT} with the
basis in opposite orders at the two places (Proposition~\ref{mat}).
We arrange the base-$p$ digits of $N$ in $f$ layers according to
their positions modulo $f$. At zero, cyclic grouping gives a
recursion for $F_i$ (Proposition~\ref{rec} and Lemma~\ref{unique}).

At infinity we adapt the digit matrices of Kramer-Miller and Upton
\cite[(24) and (28)]{KMU} for the Goss zeta function. We factor the
Frobenius term in \eqref{forward} into finite rectangular matrices
and apply the Cauchy--Binet formula to its minors. A path through
this product has a prescribed step at each empty layer. The
subdiagonal shift in \eqref{forward} restricts the endpoints, but
allows fewer than $i$ paths to contribute to $A_i$. This is
essential for $i>M$, since the least layer width is $M$.

Uncrossing two paths strictly increases their total weight. Hence
$D_i$ is bounded above by the maximum weight of a family of
non-crossing paths (Proposition~\ref{reduction}). To rule out
cancellation in characteristic~$p$, we prove that a unique
family attains the maximum (Theorem~\ref{pathmax}). For $i\ge M$
we cut the paths at layer $\tau$, the last of width $M$.

\emph{Valuations and multiplicities.}
To count the distinct exceptional zeros of a given valuation and
determine their multiplicities, it suffices by Theorem~\ref{orbit}
and \eqref{normalized} to consider the roots of $B_N(X,\theta)$. Monicity in
$Z$ confines the poles of $Z$ on $B_N=0$ to the branches above
$X=\infty$. On the $i$th branch the projection to the $Z$-line has
ramification index $\lambda_i$, giving $\lambda_i$ roots of
valuation $-1/\lambda_i$, counted with multiplicity. In
characteristic~$p$ the local factor may be inseparable, so the
number of distinct roots can be smaller.
To compute multiplicities in $X$ we use separability in $Z$
(Theorem~\ref{polygons}). We combine Hasse derivatives in $X$ with
monic greatest common divisors in $\Fp(X)[Z]$ to separate the
factors by inseparable degree. With
$\partial_X^{[a]}B_N=[U^a]B_N(X+U,Z)$, put
\begin{equation}\label{gcd}
 G_0=B_N,\qquad G_{j+1}=\gcd_Z(G_j,\partial_X^{[p^j]}B_N)\qquad(j\ge0).
\end{equation}

\begin{theorem}\label{intro:zeros}
Let $s=q+(q-1)r$, $r\ge0$, and put $\Lambda=\deg_X B_N$, with
$D_0=0$ and empty sums understood as zero.
\begin{enumerate}
\item[(1)] One has $\Lambda=D_r=\sum_{i=1}^r\lambda_i$. The exceptional
zeros of $L_N$ in $\Cinf$ are precisely the $\Lambda$ roots of
$B_N(X,\theta)$, with the same multiplicities. Exactly $\lambda_i$ of
them, counted with multiplicity, have valuation $-1/\lambda_i$. For
$r\ge1$ and $M\le i\le r$ this number exceeds the sum of the counts for
all larger indices. The order of vanishing of $L_N$ at
$\theta^{q^j}$ is $\sum_{h\ge0,\,h+j\ge0}b_hq^h$ for every $j\in\ZZ$.
\item[(2)] Each $G_j$ lies in $\Fp[X,Z]$. For $r\ge1$ it is $1$ as soon as
$j>\min\{\max_i v_p(\rho_i),\max_i v_p(\lambda_i)\}$. For $r=0$ it is
always $1$. All geometric multiplicities of exceptional zeros are powers
of $p$. For each $j\ge0$, the number of distinct exceptional zeros of exact multiplicity
$p^j$ is
\[
 \frac{\deg_X G_j-\deg_X G_{j+1}}{p^j}.
\]
For each $i$ there is a unique monic irreducible factor of $B_N$ in
$\Fq((1/Z))[X]$ with roots of valuation $-1/\lambda_i$, where $Z$
has valuation $-1$. If its inseparable degree is $\varepsilon_i$, the
corresponding class consists of $\lambda_i/\varepsilon_i$ distinct
zeros, each of multiplicity $\varepsilon_i$. Moreover, the pole
order $\lambda_i$ occurs in the Newton polygon of $G_j$ at infinity
precisely when $p^j\mid\varepsilon_i$.
\end{enumerate}
\end{theorem}

In particular, $\deg_Z(G_j/G_{j+1})$ is the number of valuation
classes in which the exceptional zeros have multiplicity $p^j$.

For $q=p$ every exceptional zero has multiplicity $p^{v_p(N)}$
(Theorem~\ref{hasse}). Over $\F_4$, consider again $N=682$.
The horizontal lengths $640$ and $40$ in the Newton polygon
of \cite[pp.~1022--1023]{ANT} count zeros with multiplicity.
Since $B_{682}(X,Z)=F(X^2,Z)$ with $F$ separable in its first
variable (Section~\ref{limits}), there are $320$ distinct zeros
of valuation $-1/640$ and $20$ of valuation $-1/40$, all double.
This corrects the count of distinct zeros in \cite[p.~1023]{ANT}.

For $q>p$, multiple exceptional zeros can occur even when $p\nmid N$.
For instance, over $\F_4$ we have
\[
 B_{43}=Z+X^{10}+X^{34}+X^{40},
\]
so all $20$ distinct exceptional zeros are double.
Even for $q$-minimal indices, the two Newton polygons
do not suffice to recover the multiplicities. Over $\F_4$, the roots in
$Z$ of $B_{91}$ and $B_{94}$ both have order $10$ at zero and pole
order $88$ at infinity, yet $(G_1,G_2)=(1,1)$ gives $88$ simple
exceptional zeros for $B_{91}$, whereas $(G_1,G_2)=(B_{94},1)$
gives $44$ distinct double exceptional zeros for $B_{94}$
(Section~\ref{limits}).

\emph{Prime divisors of Bernoulli--Carlitz numbers.}
Theorem~\ref{orbit} rules out the Frobenius graph $Z=X^{q^e}$ as
a component of $B_N(X,Z)=0$. The two Newton polygons in
Theorem~\ref{polygons} give the total multiplicity of their affine
intersections away from $X=0$. We now study the degrees of the
corresponding closed points over $\Fq$.
For $q^e>N$ and $\ell_q(N)\ge q$, cancelling the factor $\Pi(N)$ in
\cite[Proposition~4.3(1)]{ANT} yields
\[
 \frac{BC_{q^e-N}}{\Pi(q^e-N)}
 =(-1)^r\frac{B_N(\theta,\theta^{q^e})}
 {\displaystyle\prod_{0\le h<n<e}(\theta^{q^h}-\theta^{q^n})^{b_h}}.
\]
For $\deg P=d\ge e$ the denominator on the right and
$\Pi(q^e-N)$ are $P$-units.

If $e=d$ and $\alpha$ is a root of $P$, then $\alpha^{q^d}=\alpha$.
We thus recover the criterion of \cite[Proposition~4.3(2)]{ANT}
\[
 P\mid\num(BC_{q^d-N})\quad\Longleftrightarrow\quad
 B_N(\alpha,\alpha)=0.
\]
The polynomial on the diagonal is independent of $d$. Its degree
is $\Lambda$ by Theorem~\ref{polygons}(2), and by translation and
Theorem~\ref{polygons}(1) it has order $r$ at each point of $\Fq$.
For $r=0$ it is the constant $1$.

For $1<N<q^d$ with $N\equiv1\pmod{q-1}$ put
\[
 \mathcal T_d(N)=\{P:\deg P=d,\ P\mid\num(BC_{q^d-N})\}.
\]
For $r\ge1$, removing the rational zeros of the diagonal polynomial
gives the bound of Corollary~\ref{fixed},
\[
 \sum_{\substack{d\ge2\\q^d>N}}d\,|\mathcal T_d(N)|\le\Lambda-qr.
\]
For $q=4$ and $N=682$, \cite[Theorem~B]{ANT} gives $d<2046$
whenever $\mathcal T_d(N)\ne\varnothing$.
Here $\Lambda-qr=680-8=672$. This bound for the sum also follows
from the explicit polynomial in \cite[p.~1022]{ANT}, since
$(X^4-X)^2$ divides $B_{682}(X,X)$ by \cite[Lemma~4.1(4)]{ANT}.
Corollary~\ref{fixed} further gives $d\le56$ if $\gcd(d,12)=1$.
In fact there are just six primes, all of degree $110$, and the
sum is $660$ (Example~\ref{sixprimes}).

\subsubsection*{New prime divisors.}
Let $n>1$ be divisible by $q-1$. We are interested in the prime
divisors $P$ of $\num(BC_n)$ for which $n<q^{\deg P}-1$. For such a prime of degree
$d$ the Herbrand--Ribet--Taelman theorem gives $V_P(q^d-n)\ne0$.
Consider first $n=q^j-1$. Writing
$[i]=\theta^{q^i}-\theta$, we have by a formula of Carlitz
\[
 BC_{q^j-1}=(-1)^j\frac{\displaystyle\prod_{i=1}^{j-1}
                      [j-i]^{q^i-2}}{[j]}.
\]
As Thakur observed \cite[Theorem~3 and its proof]{Thakur12},
each fixed prime divides the numerator to arbitrarily high powers
as $j$ increases. Yet every prime divisor of the numerator has
degree less than $j$, since $[i]$ is the product of the primes
whose degrees divide $i$. For $q\ge3$, Perkins
\cite[Corollaries~3.14 and~3.19]{PerkinsExplicit} gave lower
bounds in terms of the digits of $n$ for the orders of $\num(BC_n)$
at primes of degrees one and two.

Only the digits $0$ and $q-1$ can be appended to $n$ to give
another multiple of $q-1$. Appending $0$ gives $qn$, and by Carlitz's formula and
$\zeta_A(qn)=\zeta_A(n)^q$ we have
\[
 \frac{BC_{qn}}{\Pi(qn)}
   =\left(\frac{BC_n}{\Pi(n)}\right)^q.
\]
If $qn<q^{\deg P}-1$, both factorials are $P$-units. Hence
$v_P(BC_{qn})=qv_P(BC_n)$ and no new prime occurs in this range.

Appending $j$ copies of $q-1$ to a multiple $m$ of $q-1$ gives
$n_j=q^j(m+1)-1$. For which $m$ does $\num(BC_{n_j})$ have a new
prime divisor in this range for all sufficiently large $j$?
A related question of Zsigmondy type for the Carlitz module was
settled by Nguyen \cite[Theorem~1.1]{Nguyen}. For $q>2$ he
classified the pairs $a,u\in A_+$ with $\deg(au)>0$ for which
$C_a(u)$ has a prime divisor dividing none of the $C_c(u)$ with
$0\le\deg c<\deg a$. Here we compare the numerator of $BC_{n_j}$
only with those of $BC_{n_1},\ldots,BC_{n_{j-1}}$.

\begin{theorem}\label{intro:newprimes}
Let $m>0$ be divisible by $q-1$, and put
\begin{gather*}
 n_j=q^j(m+1)-1\quad(j\ge1),\qquad L=1+\lfloor\log_q(m+1)\rfloor,\\
 g=q^L-1-m,\qquad b=\frac{\min_{0\le a<f}\ell_q(p^ag)}{q-1}-1.
\end{gather*}
Then $g$ is a positive multiple of $q-1$ and $b$ is a nonnegative integer.
A prime is \emph{new at $j$} if it divides $\num(BC_{n_j})$ and none
of $\num(BC_{n_i})$ for $1\le i<j$.
\begin{enumerate}
\item[(1)] If $b>0$, there is an effectively computable integer
$D=D(m)>b(m+1)$ such that, for every
$0<c<\kappa(m)=(3\log_q D-\log_q b)/(4(\log_q D)^2)$,
\[
 \sum_{\substack{P\ \mathrm{new\ at}\ j\\ \deg P>cj^2}}\deg P
 \sim Dq^j\qquad(j\longrightarrow\infty).
\]
For all sufficiently large $j$ every prime in this sum divides
$\num(BC_{n_j})$ to the first power.
\item[(2)] If $b=0$, then for all sufficiently large $j$ no prime of
degree at least $L+j$ divides $\num(BC_{n_j})$.
\end{enumerate}
\end{theorem}

The inequality $n_j<q^{\deg P}-1$ is equivalent to $\deg P\ge L+j$.
When $b>0$, Lemma~\ref{bc:simple} gives
\[
 \sum_{\substack{P\mid\num(BC_{n_j})\\ \deg P\ge L+j}}\deg P
       =Dq^j+O_{q,m}(q^{j/2}).
\]
Thus for $0<c<\kappa(m)$ the proportion of this sum contributed
by new primes of degree greater than $cj^2$ tends to one.
Their total degree is asymptotic to $Dn_j/(m+1)$. Since $\log_q n_j=j+O_m(1)$,
the norm of each such prime eventually exceeds any fixed power of
$n_j$.

The complement of $n_j$ with respect to $q^{L+j}$ is $1+q^jg$.
The nonzero digits of $g$ are all shifted by $j$ places, while
the units digit stays fixed. Thus, leaving the argument of
$\cB_s$ corresponding to the units digit free, we obtain
\[
 B_{1+q^jg}(X,X^{q^{L+j}})=\mathcal F_m(X^{q^j},X)
\]
with a single polynomial $\mathcal F_m(X,T)$ independent of $j$
(see \eqref{bc:extra} and \eqref{bc:indexeval}). Put $N_*=q^L+g$. By
\eqref{bc:width} and Proposition~\ref{bc:node} we have
$\deg_T\mathcal F_m=M(N_*)-1=b$. If $b=0$, all prime divisors of
degree at least $L+j$ divide the fixed polynomial $\mathcal F_m(X,0)$.
Suppose $b>0$. The first $b$ pole orders in Theorem~\ref{polygons}(2)
give those of the roots of $\mathcal F_m$ in $T$, namely
$2q^L-\lambda_i(N_*)$ for $1\le i\le b$. Let $F$ be the primitive
part of $\mathcal F_m$ with respect to $T$. Then $D=\deg_X F$.

The quadratic bound comes from iterating the correspondence
$F=0$. Let $\alpha$ be a root of $F(X^{q^j},X)$ of degree $d$.
After $k$ iterations the Frobenius exponent at $\alpha$ is $kj$
modulo $d$. The lattice $v\equiv kj\pmod d$ has determinant $d$,
so for large $d$ Minkowski's theorem gives $k>0$ and $v$ with
$k,|v|\ll_{q,m}\sqrt d$. Taking $h=(1-\eta)j$ with $0<\eta<1$,
we obtain at most $2q^h$ roots of each degree $d$ in the range
$h<d\le\kappa(m)h^2$ (Lemma~\ref{bc:iterate}).

For each $q$ there are infinitely many $m$ with $b>0$. For instance,
$m=(q-1)q^u$ gives $g=q^u-1$ and $b=u-1$ for $u\ge2$.
Taking $u=2$ gives infinitely many primes $P$ for which
$v_P(BC_n)=1$ and $V_P(q^{\deg P}-n)\ne0$ for some multiple
$n$ of $q-1$ with $1<n<q^{\deg P}-1$. Indeed, $cj^2>L+j$
for all large $j$ and each prime is new at most once.

Over $\F_2$ the choices $m=3$ and $m=4$ illustrate the two
alternatives. Both give $L=3$. For $m=3$ we have $b=0$ and
$n_j=2^{j+2}-1$, so Carlitz's formula applies. For $m=4$ we
have $b=1$ and $n_j=5\cdot2^j-1$. The sequence of indices begins
with $9,19,39$, so we recover the example in Taelman's table at $j=1$. The sum in
Theorem~\ref{intro:newprimes}(1) is asymptotic to $6\cdot2^j$,
and the sets of prime divisors of degree at least $j+3$ are
pairwise disjoint (Example~\ref{bc:binary}).
Recall that the fixed complement
$682$ over $\F_4$ gave just six primes. Taking $m=4^5-682=342$
gives $b=1$ and $n_j=343\cdot4^j-1$. The sum
in Theorem~\ref{intro:newprimes}(1) is now asymptotic to $496\cdot4^j$
(Example~\ref{bc:342}).

\subsubsection*{Sparse complements.}
For a fixed conductor degree $d$, we estimate the number of distinct
primes of degree $d$ that occur as $N$ varies with a bounded number
of nonzero digits in arbitrary positions. Even with three nonzero digits
$N$ can be of order $q^d$. For instance, if $d\ge3$ and
$N=1+(q-1)(q^{d-2}+q^{d-1})$, the hypothesis $d\ge2N$ of
\cite[Theorem~B]{ANT} fails. Here $q^d-N=q^{d-2}-1$, so Carlitz's
formula still gives $\mathcal T_d(N)=\varnothing$.

Over $\F_4$, however, four nonzero digits suffice to give
exponentially many primes. For $d=2k+1\ge5$ prime, the single
complement
\[
 N=1+2\cdot4^{k-1}+3\cdot4^k+4^{d-1}
\]
gives $d\,|\mathcal T_d(N)|=4(2^d-2)$ by Theorem~\ref{bc:four}.
Over $\F_4$ both complements have digit sum seven. In the
second example let $H$ be the subgroup of $\F_{4^d}^\times$
of elements of norm one over $\F_{2^d}$. The roots of degree $d$
form the union of the four sets $(a+H)\setminus\F_4$,
$a\in\F_4$ (see \eqref{bc:tests}). These sets are disjoint and
each has $(2^d+1)-3$ elements.

For a fixed monic $a\in A$, Angl\`es, Pellarin and Tavares Ribeiro
\cite[Definition~9.4 and Proposition~9.6]{APT} proved that
$H_\chi[a]=0$ for almost all Dirichlet characters $\chi$ of a
given type $s>1$. Here $H_\chi$ is the $\chi$-component of the
class module after extension of the field of constants. Their
notion of `almost all' refers to a nonempty Zariski open set of
$s$-tuples of evaluation points, which may depend on $a$.
In our example the seven evaluation points take only four distinct
values. Moreover, the prime $P$ at which we reduce the class
module is itself the conductor. We count $P$ once if any of
the components $V_P(N)$ under consideration is nonzero.

Write $t(N)$ for the number of nonzero base-$q$ digits of $N$.
For $d\ge2$ and $t\ge1$ put
\[
 \mathcal U_t(d)=
 \bigcup_{\substack{1<N<q^d,\ t(N)\le t\\N\equiv1\pmod{q-1}}}
 \mathcal T_d(N).
\]
For fixed $t$ a rotation of the digits gives a first bound
valid for every $d$. By Lemma~\ref{bc:bridge} we may suppose
$s=\ell_q(N)\ge q$. Mark $0$ and the positions of the nonzero
digits of $N$ on $\ZZ/d\ZZ$. A gap of length at least $d/(t+1)$
allows us to translate all the marks by some $h$, $0\le h<d$,
into the interval $[0,dt/(t+1)]$. Write $N'$ for the integer
obtained by this rotation of the digits. For $\alpha\in\F_{q^d}$
we have
\[
 B_N(\alpha,\alpha)^{q^h}=B_{N'}(\alpha,\alpha^{q^h}).
\]
Here $q^h$ need not exceed $N'$. Theorem~\ref{orbit} with
$\theta=X^{q^h}$ and $j=-fh$ gives $B_{N'}(X,X^{q^h})\ne0$.
Its degree is $O_{q,t}(q^{dt/(t+1)})$, since each argument of
$\cB_s$ has degree at most $q^{dt/(t+1)}$ and $s\le(q-1)t$.
Each prime in $\mathcal T_d(N)$ contributes $d$ distinct roots.
Summing over the $O_{q,t}(d^t)$ possible $N$ gives
\[
 d\,|\mathcal U_t(d)|\ll_{q,t}d^t q^{(1-1/(t+1))d}.
\]
Thus for fixed $t$ the proportion tends to zero. Can one obtain
an exponent independent of $t$? Write $\pi(d)$ for the least
prime divisor of $d$.

\begin{theorem}\label{intro:sparse}
Fix $q=p^f$. As $\pi(d)\to\infty$, for $t=o(\log\pi(d))$ one has
\[
 d\,|\mathcal U_t(d)|\le q^{(1-1/f)d+o(d)}.
\]
For $q=4$ and each odd $d\ge5$, three explicit complements with four
nonzero digits give $(6\cdot2^d+O(2^{d/2}))/d$ distinct primes in
$\mathcal U_4(d)$. Thus over $\F_4$,
\[
 \lim_{\substack{d\to\infty\\ d\ \mathrm{prime}}}
 \frac{\log_4(d\,|\mathcal U_4(d)|)}{d}=\frac12.
\]
\end{theorem}

Since the number of primes of degree $d$ is asymptotic to $q^d/d$,
the proportion in Theorem~\ref{intro:sparse} is at most
$q^{-d/f+o(d)}$. For fixed $t$ the exponent improves on the one
obtained by rotation when $f<t+1$. Over a prime field the number of such primes is
subexponential in $d$. For $q=4$ and $t=4$, the exponent in the
upper bound for $d\,|\mathcal U_4(d)|$ drops from $4/5$ to $1/2$. In fact, for $t\ge4$ with
$t=o(\log\pi(d))$ we have $d\,|\mathcal U_t(d)|=4^{d/2+o(d)}$
as $\pi(d)\to\infty$, since $d$ is eventually odd and
$\mathcal U_4(d)\subseteq\mathcal U_t(d)$.

The exponent $1-1/f$ arises from a codimension estimate in
the proof of Proposition~\ref{bc:one}.
We approximate $i/d$ for
the nonzero digit positions $i$ by
rationals with a common denominator $K<\pi(d)$. Put
$g_K=\gcd(K,fd)=\gcd(K,f)\le f$. At each point to be counted,
we examine the terms of least weight in the local expansion of a
suitable Hasse derivative in $K$ variables. The indices $a,a'$ of
any two variables occurring in these terms satisfy $K\mid fd(a-a')$,
so all such indices are congruent modulo $K/g_K$. We can therefore
choose $K/g_K$ cyclic translates whose initial forms involve pairwise
disjoint sets of variables. This gives local codimension at least
$K/g_K$, and hence full codimension when $f=1$. Thus at most $K-K/g_K$ of the
Frobenius equations, each of degree at most $q^{d/K+1}$, enter
the product of degrees in B\'ezout's bound. Their contribution
is at most $q^{(1-1/g_K)d+O(K)}$, and the remaining factors
contribute $q^{o(d)}$.

The subexponential bound can fail when $\pi(d)$ is bounded.
Over $\F_2$, take $d=2k$ with $k$ an odd prime and $N=2^k+3$.
The factor $X^{2^k}+X+1$ of $B_N(X,X)$ has $2^k-2$ roots of
degree $d$, giving $d\,|\mathcal U_3(d)|\ge 2^{d/2}-2$
(Remark~10.2).

Over $\F_4$ the exponent $1/2$ is attained already for
characters of type seven. For $1<N<4^d$ with $N\equiv1\pmod3$
this is the least type for which $V_P(N)$ can be nonzero. Indeed,
Lemma~\ref{bc:bridge} excludes type one and $B_N=1$ for type four.
The four-digit example preceding Theorem~\ref{intro:sparse} has
type seven and gives the lower bound. For the upper bound we use
$t(N)\le\ell_4(N)$ and take $t=7$ in that theorem. Thus, as $d$
tends to infinity through primes,
\[
 d\,\left|\bigcup_{\substack{2\le N\le4^d-2\\\ell_4(N)=7}}
                \mathcal T_d(N)\right|=4^{d/2+o(d)}.
\]
Here $r=1$, so $B_N$ is linear in $Z$ and each of the corresponding
nonzero local components of the class module has length one
(Proposition~\ref{local-length}).

\subsubsection*{Cyclotomic class modules.}
To compare the two results in terms of $V_P(N)$, we must take
the complement with respect to $q^d$ for the actual degree $d$
of $P$. In Theorem~\ref{intro:newprimes}, for $d\ge L+j$ we have
\[
 q^d-n_j=1+q^jg+(q-1)\sum_{h=L+j}^{d-1}q^h.
\]
Hence $t(q^d-n_j)=1+t(g)+d-L-j$. In the range $d>cj^2$ the
proportion of nonzero digits tends to one uniformly in $d$,
whereas in Theorem~\ref{intro:sparse} it tends to zero. For
$d\ge L+j$ we have $1<n_i<q^d-1$ for every $1\le i\le j$, so the
Herbrand--Ribet--Taelman theorem applies to all these indices at
the same prime.

\begin{corollary}\label{intro:class}
In Theorem~\ref{intro:newprimes}, a prime $P$ of degree $d\ge L+j$
is new at $j$ precisely when $V_P(q^d-n_j)\ne0$ and
$V_P(q^d-n_i)=0$ for every $1\le i<j$. In Theorem~\ref{intro:sparse},
$\mathcal U_t(d)$ is the set of prime conductors of degree $d$ for which
$V_P(N)\ne0$ for some $2\le N\le q^d-2$ with $N\equiv1\pmod{q-1}$
and $t(N)\le t$.
\end{corollary}

The excluded endpoint $N=q^d-1$ satisfies $N\equiv1\pmod{q-1}$ only
for $q=2$, when $BC_1$ is a $P$-unit for $d\ge2$. For $2\le N\le q^d-2$ with $N\equiv1\pmod{q-1}$, let $\chi$
be the Teichm\"uller lift of the character defining $V_P(N)$.
Angl\`es and Taelman \cite[(15)]{AT15} express the length of the
$\chi$-component of the completed class module as
$v_P(B_{1,\chi^{-1}})$, where $B_{1,\chi^{-1}}$ is a generalized
Bernoulli--Carlitz number.
For $s\ge q$ and a root $\alpha$ of $P$, this length is the
order of $B_N(\alpha,Z)$ at $Z=\alpha$, whereas
$v_P(BC_{q^d-N})$ is the order of $B_N(X,X^{q^d})$ at
$X=\alpha$ (Lemma~\ref{bc:bridge} and
Proposition~\ref{local-length}). For each of the six conductors of
degree $110$ above these orders are one and two, respectively.

The difference can be arbitrarily large. Over $\F_4$, let
$d=2k+1$ be a sufficiently large prime and put
\[
 N=3\cdot4^{k-1}+4^k+2\cdot4^{d-2}+4^{d-1}.
\]
Then $d\,|\mathcal T_d(N)|=2^d+O(2^{d/2})$
by Theorem~\ref{bc:four}. For every $P$ in this set the local
component has length one, whereas $v_P(BC_{4^d-N})=4^{k-1}$.
Write $4^d-N=4^{k-1}n$ with $n$ odd. At this index $n$ we have
$v_P(BC_n)=1$, and Frobenius multiplies the order by $4^{k-1}$
(Section~\ref{bc:foursection}).

\subsection{Overview of the paper}
The proof of Theorem~\ref{polygons} starts from the determinant
formula of Section~\ref{det}. Section~\ref{group} deals with the polygon
at zero and proves Theorem~\ref{orbit}. Sections~\ref{paths}
and~\ref{heightlayers} treat the polygon at infinity.
In Section~\ref{local} we use the full polygon at infinity to
pass from roots in $Z$ to roots in $X$ and complete the classification
of exceptional zeros in Theorem~\ref{intro:zeros}.
Section~\ref{arith} treats specialization to a Frobenius graph.
Appendix~\ref{psc} extends the calculation to several graphs by
means of principal subresultants. In Section~\ref{conductors}
we compare Bernoulli--Carlitz valuations with local lengths
and prove Corollary~\ref{intro:class}.

The proofs of Theorems~\ref{intro:newprimes} and~\ref{intro:sparse}
are independent of Section~\ref{heightlayers}. For
Theorem~\ref{intro:newprimes}, the initial pole orders given by
Proposition~\ref{initial} suffice.
In Section~\ref{bc:prefix} we use the pole orders
$2q^L-\lambda_i(N_*)$ to bound the contribution of repeated
roots and of primes occurring at earlier indices.
In Section~\ref{bc:sparsesection}, Theorem~\ref{orbit} ensures
that grouping the Frobenius powers gives a nonzero polynomial
(see \eqref{bc:rotation}).
Hasse derivatives and B\'ezout's theorem give the upper bound
in Theorem~\ref{intro:sparse}. Over $\F_4$ we reduce the count
for three explicit complements to norm equations and Kloosterman sums.

\section{The class-module polynomial}\label{det}
\subsection*{Normalization and the class-module interpretation}
Recalling the definitions of $\cL_s(\mathbf t)$, $\omega(t)$ and
$\cB_s(\mathbf t,\theta)$ from \S\ref{sec:intro}, we fix the exact
normalization of $B_N$ and give two matrices for it.
For the theory of Drinfeld modules we refer to \cite{Drinfeld,Goss,Thakur}.
In the notation of Anderson and Thakur \cite{AT}, with
$\lambda_\theta^{q-1}=-\theta$ as in \S\ref{sec:intro}, the fundamental
period of the Carlitz module is
\[
 \wtp=\theta\lambda_\theta\prod_{n\ge1}(1-\theta^{1-q^n})^{-1},
\]
and for $s=q+(q-1)r$ the symmetric polynomial
\begin{equation}\label{normal}
 \cB_s(\mathbf t,\theta)=(-1)^{r+1}\frac{\cL_s(\mathbf t)\omega(t_1)\cdots\omega(t_s)}{\wtp}
\end{equation}
is monic of degree $r$ in $\theta$; see \cite{AP}, \cite[Lemma~7.6]{APT}
and \cite[Proposition~3.1]{ANT}.
The values of $\omega$ at roots of primes are related to Gauss--Thakur
sums \cite{AP15}. For the extension to special functions associated
to shtuka functions and twisted $L$-series, see \cite{ANTtw,ANTsp}.

On the Tate algebra $\mathbb T_s=K_\infty\langle t_1,\ldots,t_s\rangle$
let $\sigma$ fix the $t_j$ and raise the coefficients to the $q$th
power. Consider the rank-one Drinfeld $A[\mathbf t]$-module $\phi$
with $\phi_\theta=\theta+\bigl(\prod_j(t_j-\theta)\bigr)\sigma$.
Its class module is the quotient \cite[\S5.1]{APT}
\[
 H_\phi=\phi(\mathbb T_s)\big/
       \bigl(\exp_\phi(\mathbb T_s)+\phi(A[\mathbf t])\bigr),
\]
where $\phi$ on a ring denotes the additive group with the indicated
$A[\mathbf t]$-action. This module is free of rank $r$ over
$\Fq[\mathbf t]$, and $\cB_s$ generates its Fitting ideal over
$A[\mathbf t]$ \cite[Proposition~7.2 and Theorem~7.7]{APT}.
Equivalently, $\cB_s(\mathbf t,Z)$ is the characteristic polynomial
of the $\theta$-action on this free module \cite[Theorem~3.2]{ANT},
and $B_N(X,Z)=\cB_s(X^{q^{h_1}},\ldots,X^{q^{h_s}},Z)$ as in
\S\ref{sec:intro}.
Indeed $a(X^{q^h})=a(X)^{q^h}$, so $\cL_s$ specializes to $L_N$.
Pellarin's identity $\cL_1(t)\omega(t)/\wtp=(\theta-t)^{-1}$
\cite[Theorem~1]{Pellarin} gives
$L_N(0)=L_1(0)=\wtp/(\theta\lambda_\theta)$, since $a(0)^N=a(0)$.
As $s-1=(r+1)(q-1)$, \eqref{normal} gives $B_N(0,\theta)=\theta^r$
and hence \eqref{normalized}. For $s=q$ we have $B_N=1$.

\subsection*{Two orders of the basis}
Assume $r\ge1$. Define
\begin{equation}\label{HX}
 H_X(Y)=\prod_h(Y-X^{q^h})^{b_h}=\sum_{n=0}^s(-1)^n e_n(X)Y^{s-n},
\end{equation}
with $e_n=0$ outside $[0,s]$. Write $F(Y)=\sum_{a=0}^{q-1}Y^aF_a(Y^q)$
and set $\mathcal C(F)=F_{q-1}$. This selector is linear over the
coefficient ring: it acts only on the powers of $Y$.

\begin{proposition}\label{mat}
On the free $\Fp[X,Z]$-module of polynomials in $Y$ of degree less than $r$ the map
\[
 w\longmapsto (Z-Y)w+\mathcal C(H_Xw)
\]
is an endomorphism with determinant $B_N$. Its forward and reversed matrices are
\begin{align}
 \widetilde M_{ij}&=Z\ind_{i=j}-\ind_{j=i-1}+[Y^{qi-j}]H_X(Y),&&1\le i,j\le r,\label{forward}\\
 M_{ij}&=Z\ind_{j=i-1}-\ind_{j=i}+(-1)^{qi-j}e_{qi-j},&&1\le i\le r,\quad0\le j<r.\label{reverse}
\end{align}
Thus $B_N\in\Fp[X,Z]$, and
\begin{equation}\label{translation}
 B_N(X+c,Z+c)=B_N(X,Z)\qquad(c\in\Fq).
\end{equation}
\end{proposition}
\begin{proof}
Rename $\theta$ as $Y$, put $R=\Fq[\mathbf t]$ and let $\sigma$
send $Y$ to $Y^q$ over $R$. Set $\alpha=\prod_j(t_j-Y)$. By the
description of the exponential image in the proof of
\cite[Proposition~7.2]{APT} and the characteristic polynomial identity
of \cite[Theorem~3.2 and (3.2)]{ANT}, $\cB_s(\mathbf t,Z)$ is the
characteristic polynomial of $\phi_Y=Y+\alpha\sigma$ on
\[
 R((Y^{-1}))\big/(R[Y]+Y^{-r-1}R[[Y^{-1}]]).
\]
The classes of $Y^{-1},\ldots,Y^{-r}$ give a basis. At the boundary the terms of
degree $-r$ in $\phi_Y(Y^{-r-1})$ cancel because $s-q(r+1)=-r$ and $(-1)^s=-1$ in
$\Fq$. The summand $R[Y]$ is stable and this cancellation gives stability of the
other summand. After specialization $\alpha=-H_X$, whence
\[
 (Z-\phi_Y)Y^{-m}=ZY^{-m}-Y^{1-m}+H_X(Y)Y^{-qm}.
\]
The transposed matrix is \eqref{forward}. Reversing both orders, with $m=r+1-i$ and
$\ell=r-j$, gives $qm-\ell=s-(qi-j)$, proving \eqref{reverse}. In the
coefficient-selector model the coefficient of $Y^r$ in $\mathcal C(H_Xw)$ is
$[Y^{r-1}]w$ and there are no higher terms. This cancels the boundary term of
$-Yw$. Extracting $Y^{i-1}$ in the image of $Y^{j-1}$ gives \eqref{forward}.

On the specialized quotient the invertible substitution $Y\mapsto Y+c$
preserves both summands of the denominator and commutes with $\sigma$.
As $H_{X+c}(Y+c)=H_X(Y)$, it conjugates $(Z+c)-Y+H_{X+c}\sigma$
to $Z-Y+H_X\sigma$. This proves \eqref{translation}.
\end{proof}

\subsection*{Digit support and affine covariance}
Write $N=\sum_{\nu\ge0}\beta_\nu p^\nu$, $0\le\beta_\nu<p$. For
$u=\sum_\nu u_\nu p^\nu$ write $u\preceq_p N$ if $0\le u_\nu\le\beta_\nu$ for all
$\nu$, and put $\gamma(u)=\prod_\nu\binom{\beta_\nu}{u_\nu}\in\Fp^\times$ for such
$u$. Factoring the generating function, equivalently applying Lucas' congruence
\cite{Lucas}, gives
\begin{align*}
 \sum_{n=0}^s e_n(X)T^n&=\prod_h(1+X^{q^h}T)^{b_h}
 =\prod_\nu(1+X^{p^\nu}T^{p^{\nu\bmod f}})^{\beta_\nu}.
\end{align*}
Grouping selected digits into blocks of $f$ positions introduces no carries. Hence
\begin{equation}\label{support}
 e_n=\sum_{\substack{u\preceq_p N\\\ell_q(u)=n}}\gamma(u)X^u,\qquad B_N\in\Fp[X^{p^{v_p(N)}},Z].
\end{equation}
All exponents in the sum are distinct, so a minimum over the support of a single
entry requires no test for cancellation.
In a product contributing to $A_i$ in \eqref{reverse}, each digit
term has exponent congruent to $q u-v\equiv u-v\pmod{q-1}$ in row $u$
and column $v$. The constant shift has $u-v=0$, and the $r-i$ entries
$Z$ account for $r-i$ of the total index difference $r$. Every exponent
of $A_i$ is therefore congruent to $i$ modulo $q-1$. Together with
\eqref{translation} this gives
\begin{equation}\label{affine}
 B_N(aX+c,aZ+c)=a^r B_N(X,Z)\qquad(a\in\Fq^\times,\ c\in\Fq).
\end{equation}
We record the corresponding invariant ring for later use.

\begin{lemma}\label{invariants}
Let $Q$ be a power of $p$. A polynomial $U\in\Fp[X]$ is unchanged
by every translation $X\mapsto X+c$, $c\in\F_Q$, if and only if
$U\in\Fp[X^Q-X]$.
\end{lemma}
\begin{proof}
Divide $U$ by $X^Q-X$. If $U$ is invariant, uniqueness of division
over $\F_Q$ shows that the quotient and remainder are invariant.
The remainder takes its value at zero at all $Q$ points and has degree
less than $Q$, so it is constant. Induction on the degree gives the
assertion, and the converse follows from $c^Q=c$.
\end{proof}

\section{The finite Newton polygon}\label{group}
\subsection{Cyclic grouping and the minimum recursion}
For this construction allow any $N\ge0$. All list indices are read modulo $f$. Let
$\cD_a$ be the sorted list containing $\beta_\nu$ copies of $p^\nu$ for
$\nu\equiv a\pmod f$. Thus $n_a=|\cD_a|$ satisfies $\ell_q(N)=\sum_a p^a n_a$. Seek
finite lists $P_a$ of positive integers, of lengths $m_a$. At $a$ merge the direct
digits with the incoming list:
\begin{align}
 (x_{a,1},\ldots,x_{a,n_a+m_a})&=\sort(\cD_a\uplus P_a),\notag\\
 n_a+m_a&=pm_{a+1}+u_a,\qquad 0\le u_a<p.\label{division}
\end{align}
Here $\uplus$ denotes multiset union. Partition the merged list from the left into
blocks of $p$ entries. Send their sums to $a+1$ and keep the incomplete block:
\begin{align*}
 P_{a+1}&=\left(\sum_{j=1}^p x_{a,p(i-1)+j}\right)_{1\le i\le m_{a+1}},\\
 U_a&=(x_{a,pm_{a+1}+1},\ldots,x_{a,n_a+m_a}).
\end{align*}
The equation at $a=f-1$ is part of the rule.

\begin{lemma}\label{grouping}
The grouping exists and is unique. Each $P_a$ is strictly increasing, contains no
power of $p$, and has at most one entry in $(p^v,p^{v+1})$ for each $v\ge0$. All
entries of all $U_a$ sum to $N$. For $N>0$,
\[
 m_0=\left\lfloor\frac{\ell_q(N)-1}{q-1}\right\rfloor.
\]
If $s=q+(q-1)r$, then $m_0=r+1$, $U_0=(N)$, the other $U_a$ are empty, and $P_0$ ends in $N$.
\end{lemma}
\begin{proof}
Insert the nonzero digits in order of increasing exponent, all copies at once. The
remainders sum to the integer inserted so far: summing all list identities cancels
the block sums against the incoming lists. Suppose that $m=\beta_\nu$ copies of
$w=p^\nu$ arrive at $c=\nu\bmod f$. The old integer $N'$ is less than $w$, and
inductively every old entry is at most $N'$. If $h=|U_c|$ satisfies $h+m<p$, append
the copies and stop. Otherwise exactly one new block is formed, using all $h$ old
entries and $p-h$ new copies. Its sum $S$ satisfies $w<S\le N'+mw<pw$ since
$h\ge1$. The remainder at $c$ has $h+m-p\le p-2$ entries.

Append $S$ to the next incoming list. If its receiving remainder has fewer than
$p-1$ entries, stop after adjoining $S$ to it. Otherwise form a new sum with that
remainder and pass it on. Each old remainder is used at most once. Thus every new
sum is at most $N'+mw<pw$. Upon returning to $c$ the process must stop, including
when $f=1$. No earlier block changes, and each list receives at most one new sum in
$(w,pw)$.

For uniqueness, compute the prefixes of all $P_a$ up to an integer $B$ by induction
on $B$. A block of sum at most $B$ has all entries strictly below $B$ by
positivity. Its position and entries are therefore determined by the already known
merged prefixes below $B$. This gives all required sums and ultimately all
remainders. Finally \eqref{division} gives
\[
 \sum_a p^a u_a=\ell_q(N)-(q-1)m_0.
\]
For $N>0$ the left side is between $1$ and $q-1$. In the specified case it equals
$1$, so the only remainder is $N$ at position zero. Since $\ell_q(N)\ge q$, it is
not a direct digit. It must be the last entry of $P_0$.
\end{proof}

Return to $s=q+(q-1)r$ and write $P_0=(\rho_1,\ldots,\rho_{r+1})$.
We shall identify the first $r$ entries with the orders in
Theorem~\ref{polygons}(1). Just before exponent $v$ is processed the
integer inserted is $N\bmod p^v$. All subsequent additions to $P_0$
exceed $p^v$ and all earlier ones are smaller. Applying the lemma to
this prefix, with the empty list for zero, gives
\begin{equation}\label{trunc}
 \#\{i\le r+1:\rho_i<p^v\}=\max\left(0,\left\lfloor\frac{\ell_q(N\bmod p^v)-1}{q-1}\right\rfloor\right).
\end{equation}
Here the list includes the auxiliary entry $\rho_{r+1}=N$, which
contributes precisely when $N<p^v$.

We next express the prefix sums of the lists $P_a$ by a minimum recursion. Let $d_a(c)$ be the sum of the first $c$ entries of $\cD_a$, with
$d_a(c)=0$ for $c\le0$. Write $S_a^*(t)$ for the sum of the first
$t$ entries of $P_a$ and $f_i=S_0^*(i)$. By construction
\begin{equation}\label{one}
 S_{a+1}^*(t)=\min_{\substack{c+y=pt\\0\le c\le n_a,\ 0\le y\le m_a}}(d_a(c)+S_a^*(y))\quad(0\le t\le m_{a+1}).
\end{equation}
This minimum is unique: a tie at the cutoff can occur only among identical direct
digits, since incoming sums are distinct and not powers of $p$.

\begin{proposition}\label{rec}
For $1\le i\le m_0$,
\begin{equation}\label{recur}
 f_i=\min_{\substack{0\le j<i,\ u\preceq_pN\\\ell_q(u)=qi-j}}(f_j+u)=\min_{0\le j<i}(f_j+\ordX e_{qi-j}).
\end{equation}
The minimizing pair $(j,u)$ is unique, even if $j$ is allowed to
range over $0\le j\le m_0$.
\end{proposition}
\begin{proof}
Unroll \eqref{one} exactly $f$ times starting at $t_f=i$. This minimizes
$f_{t_0}+\sum_a d_a(c_a)$ under $t_a+c_a=pt_{a+1}$, $0\le t_a\le m_a$,
$0\le c_a\le n_a$. Each split is unique at the minimum. With $j=t_0$ elimination
gives $j+\sum_a p^a c_a=qi$. Conversely, given this equation and the bounds on
$j,c_a$ with $0\le j\le m_0$, the numbers
\[
 t_a=p^{-a}\left(j+\sum_{b<a}p^b c_b\right)
\]
are integral, and $t_{a+1}\le\lfloor(m_a+n_a)/p\rfloor=m_{a+1}$ inductively. Thus
no feasibility constraint is lost. For fixed counts $c_a$ the least $u\preceq_pN$
is the sum of the direct prefixes, unique as an integer, and its digit sum is
$\sum_a p^a c_a$. If $j>i$, then $f_j>f_i$; if $j=i$ then $\ell_q(u)=(q-1)i>0$.
Neither is optimal. Apply \eqref{support}.
\end{proof}

\begin{corollary}[(Selections at arbitrary depth)]\label{depth}
At each depth $h\ge1$ supply $\beta_\nu$ items of price $p^\nu$ and size
$p^{\nu\bmod f}/q^h$ for every $\nu$. A finite selection of integral size $i\ge0$
exists exactly for $i\le m_0$. The minimum price is $f_i$, attained by a unique
array of counts.
\end{corollary}
\begin{proof}
A nonempty selection has size strictly below $s/(q-1)$ by the geometric series, so
the integral size is at most $m_0$. Remove depth one and multiply the remaining
sizes by $q$; the new size is the integer $j=qi-\ell_q(u)$ where $u$ is the price
at depth one. Induction on maximum depth and the unrestricted minimum in the proof
of Proposition~\ref{rec} give the lower bound. Equality forces the unique pair,
with $j<i$, and recursively the unique remaining counts. Conversely these pairs
terminate at zero and give a finite selection realizing equality. The empty case is
immediate.
\end{proof}

\subsection{Determinant vertices and the Frobenius orbit}
Write $\pred(i)$ for the minimizing $j$ and $w_i=f_i-f_{\pred(i)}$. For $0\le k\le r$ choose $\rho_k<\lambda<\rho_{k+1}$ with $\rho_0=0$. Give $X^uZ^v$ weight $u+\lambda v$ and put $\Delta_i=\sum_{a=1}^i\min(\rho_a,\lambda)$.

\begin{lemma}\label{unique}
In the expansion of $\det M$ into products of individual monomials there is
precisely one product of minimum weight. Its monomial is $X^{f_k}Z^{r-k}$.
\end{lemma}
\begin{proof}
Every monomial of $M_{ij}$ has weight at least $\Delta_i-\Delta_j$. For $j>i$ this
is negative; for $j=i$ only the constant $-1$ attains zero. For $j<i$ a digit term
satisfies $u\ge f_i-f_j\ge\Delta_i-\Delta_j$ by \eqref{recur}. The second
inequality is strict for $i>k$. For $i\le k$ equality throughout requires
$j=\pred(i)$ and $u=w_i$. The term $Z$ in column $i-1$ attains the bound precisely
for $i>k$.

The bounds sum over any permutation to $\Delta_r=f_k+(r-k)\lambda$. In descending
rows $r,\ldots,k+1$ the term $Z$ is forced since column $i$ is absent or occupied.
In the remaining rows $1,\ldots,k$, column $k$ is unavailable. Hence row $k$ must
take its predecessor, forcing successively
\[
 k=v_0>v_1>\cdots>v_m=0,\qquad v_{a+1}=\pred(v_a).
\]
At $k=0$ the chain is empty. The unused row and column sets now coincide; a
bijection of this set with $j\le i$ throughout is the identity. The constants are
therefore forced. The exponent telescopes to $f_k$.
\end{proof}

\begin{proof}[Proof of Theorem~\ref{polygons}\textup{(1)}]
The product in Lemma~\ref{unique} has nonzero coefficient by
\eqref{support}, and a smaller exponent in $A_k$ would contradict
the weight bound. Thus $F_k=\ordX A_k=f_k$ for $0\le k\le r$.
The successive differences are the first $r$ entries of $P_0$, with
the properties asserted in Lemma~\ref{grouping}. Put
$a_j=[X^{F_j}]A_j\ne0$. For $1\le i\le r$ the coefficient of $T^{r-j}$ in
\[
 X^{-F_i-(r-i)\rho_i} B_N(X,X^{\rho_i}T)
\]
has order $F_j-F_i+(i-j)\rho_i$, nonnegative with equality only for $j=i-1,i$.
Reduction modulo $X$ thus gives $T^{r-i}(a_{i-1}T+a_i)$. Its simple nonzero root
lifts by Hensel's lemma to a unit in $\Fp[[X]]$. The resulting $r$ roots have
different orders and exhaust the polynomial.
For a valued extension of $\Fp((X))$ and $z$ with
$\ordX z\notin\{\rho_1,\ldots,\rho_r\}$, subtraction in each linear factor gives
\begin{equation}\label{eval}
 \ordX B_N(X,z)=\sum_{i=1}^r\min(\ordX z,\rho_i).
\end{equation}
Taking $z=X^{p^j}$ in $\bigcup_{m\ge0}\Fp((X^{1/p^m}))$ proves
the claimed order formula, since $\rho_i\notin p^\ZZ$.
\end{proof}

\begin{remark}\label{primerho}
When $q=p$, the first block uses $p$ direct digits. Each sum lies after the
remaining copies of the last digit used and before the next larger direct digit.
There are at most $p-2$ remaining copies, so the next block uses this sum and $p-1$
further direct digits. Thus $\rho_i=d_0(1+(p-1)i)$, and $v_p(\rho_i)=v_p(N)$ since
the prefix includes all copies of the least digit.
\end{remark}

\begin{proof}[Proof of Theorem~\ref{orbit}]
For $r=0$ the polynomial is $1$. Otherwise, for any $j\in\ZZ$,
Theorem~\ref{polygons}(1) gives a finite order for
$B_N(X,X^{p^{-j}})$. This is a nonzero polynomial in $X^{1/p^m}$,
where $m=\max(0,j)$. Substitution of $X=\theta^{p^j}$ in that ring
is injective by transcendence, and gives the asserted nonvanishing.
\end{proof}

\begin{example}\label{finite682}
Take $q=4$ and $N=682$. Then $\cD_0$ is empty and
$\cD_1=(2,8,32,128,512)$. The first two pairs in layer one give
$10$ and $160$ in layer zero; their sum $170$ returns to layer one,
where it pairs with $512$. Thus $P_0=(10,160,682)$ and $P_1=(170)$.
The two orders are $10$ and $160$, and $F_2=170$.
\end{example}

\section{From principal minors to digit paths}\label{paths}
\subsection{Digit matrices, principal minors and digit paths}
Throughout this section we take $r\ge1$. By Lemma~\ref{grouping},
\begin{equation}\label{widths}
 m_f=m_0=r+1,\qquad n_a=pm_{a+1}-m_a+\ind_{a=0},\qquad M=\min_{0\le a<f}m_a\ge1.
\end{equation}
Indeed $pm_1=n_0+r>0$ and positivity propagates. Take $b=(-a)\bmod f$ in $[0,f-1]$.
Shifting the digit lists and summing \eqref{widths} with weights
$1,p,\ldots,p^{f-1}$ gives
\[
 \ell_q(p^bN)=\sum_{h=0}^{f-1}p^h n_{(a+h)\bmod f}=(q-1)m_a+p^b.
\]
Since $0\le p^b-1<q-1$, we have $m_a=\mu_b(N)$, including for
$q=2$. For $f\ge2$ this gives the same minimum as in the degree of
special polynomials \cite{Boeckle,Sheats}, \cite[Theorems~1.3 and~3.1]{Perkins}.
The compositions associated with the nonzero power sums are studied
in \cite{Gekeler}. Here the minimum is a bound on the sizes of
minors of a product of rectangular matrices.

Let $\delta_a(s)$ denote the $s$th entry of $\cD_a$, with $\delta_a(s)=0$ for
$s\le0$; we use $D_k$ without brackets for a polynomial degree. Each price occurs
at most $p-1$ times, and distinct prices in one list differ by factors of at least
$q$. Hence $\delta_a(s+p-1)\ge q\delta_a(s)$ whenever defined. With $d_a(v)=0$ for
$v\le0$ this gives
\begin{equation}\label{decay}
 d_a(v-(p-1))\le q^{-1}d_a(v),\qquad
 \sum_{l\ge1}d_a(v-(p-1)l)\le\frac{d_a(v)}{q-1}\qquad(v\le n_a).
\end{equation}

Write \eqref{forward} as $ZI-S+\mathsf H$, where
$S_{ij}=\ind_{j=i-1}$ and $\mathsf H_{ij}=[Y^{qi-j}]H_X(Y)$. We have
\[
 H_X(Y)=(-1)^s X^N\prod_{a=0}^{f-1}\prod_{v\in\cD_a}(1-X^{-v}Y^{p^a}).
\]
For $1\le j\le m_a$, $1\le i\le m_{a+1}$ define
\[
 H^{(a)}_{ij}=[T^{pi-j}]\prod_{v\in\cD_a}(1-X^{-v}T).
\]
With $E$ the coordinate inclusion of the first $r$ indices into $r+1$ indices,
\begin{equation}\label{product}
 \mathsf H=(-1)^sX^N E^{\mathsf T} H^{(f-1)}\cdots H^{(0)}E.
\end{equation}
Indeed $j+\sum_a p^a c_a=qi$ is equivalent to successive integral steps
$x_{a+1}=(x_a+c_a)/p$ from $j$ to $i$. Positivity is automatic. At the first step
$r+n_0=pm_1$; at subsequent steps $m_a+n_a=pm_{a+1}$. No intermediate index is lost.
The product defining $H^{(a)}$ is the finite version of
\cite[(24)]{KMU}, with $\pi=X^{-1}$ and the digits in residue class
$a$. In place of the infinite sequences used in \cite[\S\S6.1--6.3]{KMU}
we have zero entries whenever $pi-j$ is outside $[0,n_a]$. At an
empty layer, for example, $H^{(a)}_{ij}=\ind_{j=pi}$, so the input
index is forced by the output index. The matrix $S$ imposes a further
condition on the endpoints of the paths through this product.

\begin{definition}\label{admissible}
For $1\le k\le r$, a member of $\cP_k$ is an integer array $\xx=(x_{j,a})$ with
$m\ge1$ rows and layers $0\le a\le f$ satisfying
\begin{align}
 0\le c_{j,a}:=px_{j,a+1}-x_{j,a}&\le n_a \quad(0\le a<f),\label{step}\\
 1\le x_{1,a}<\cdots<x_{m,a}&\le m_a\quad(0\le a\le f),\notag\\
 x_{j-1,0}<x_{j,f}\le x_{j,0}&\le r,\qquad \sum_{j=1}^m(x_{j,0}-x_{j,f}+1)=k,\label{interval}
\end{align}
where $x_{0,0}=0$. These conditions give $m\le\min(k,M)$. Define
\begin{equation}\label{weight}
 \cost(\xx)=\sum_{j=1}^m\sum_{a=0}^{f-1}d_a(c_{j,a}),\qquad W(\xx)=mN-\cost(\xx).
\end{equation}
Thus row $j$ runs from the right endpoint $x_{j,0}$ of the interval
$[x_{j,f},x_{j,0}]$ to its left endpoint $x_{j,f}$. At step $a$
it selects the first $c_{j,a}$ digits of $\cD_a$. Different rows
may use the same digits. For a single row $x$ we write
$c_a(x)=px_{a+1}-x_a$. We also use $\cP_0=\{\varnothing\}$ and
$W(\varnothing)=0$.
\end{definition}
Telescoping a row on any interval of layers gives
\begin{equation}\label{tel}
 \sum_{h=a}^{b-1}p^{h-a}c_{j,h}=p^{b-a}x_{j,b}-x_{j,a}.
\end{equation}
Since each digit in $\cD_a$ is $p^a$ modulo $q-1$, summation over
the rows gives $W(\xx)\equiv k\pmod{q-1}$, in agreement with
\eqref{affine}.

\begin{theorem}\label{pathmax}
For each $1\le k\le r$ there is a unique maximizing family in $\cP_k$,
and its weight is $D_k=\deg_X A_k$.
\end{theorem}

We first reduce the theorem to uniqueness. For prime fields the
maximizer follows directly from the digit order. For $f\ge2$ we
first treat $k<M$, then cut the paths at a layer of width $M$.
This gives the answer for $M=1$ and reduces the remaining cases to
the minimization in \S\ref{heightlayers}.

\begin{proposition}\label{reduction}
The set $\cP_k$ is nonempty and $D_k\le\max_{\cP_k}W$. Equality holds if the maximum is unique.
\end{proposition}
\begin{proof}
Choose $r-k$ diagonal $Z$'s. In the remaining principal minor, first specify the
shift edges $j\mapsto j+1$. These partition the chosen indices into disjoint
intervals, including isolated vertices. The remaining columns are the right
endpoints and the remaining rows the left endpoints. Conversely the intervals
determine the principal indices and all shift edges. Up to a sign the remaining
determinant is the minor of $\mathsf H$ on these endpoints. Cauchy--Binet in
\eqref{product} gives a sum over strictly increasing intermediate columns of
indices, each summand a product of layer minors times $((-1)^sX^N)^m$.

For $0\le c=pi-j\le n_a$ the highest exponent in $H^{(a)}_{ij}$ is $-d_a(c)$. Its
coefficient is nonzero: a tie at the cutoff contributes, up to sign, a binomial
coefficient with upper argument at most $p-1$. An infeasible entry is zero. In any
feasible matching, suppose $j<j'$ is matched to $i>i'$. Uncrossing replaces the two
counts $pi-j,pi'-j'$ by $pi'-j,pi-j'$, both strictly between the old extremes. The
cost saved is
\[
 \sum_{u=1}^{j'-j}\bigl(\delta_a(pi-j'+u)-\delta_a(pi'-j'+u)\bigr)>0,
\]
since the indices differ by $p(i-i')\ge p$. Thus whenever a feasible permutation
exists the increasing matching is feasible and uniquely optimal. The degree of the
product for that choice of indices is precisely $W(\xx)$ with a nonzero leading
coefficient. Theorem~\ref{polygons}(1) gives $A_k\ne0$, hence a feasible family
exists. Uniqueness of a maximizing family prevents cancellation between products.
\end{proof}

\subsection{Prime fields and the width constraint}
For a prime field the digit order also underlies the computations
of Wan \cite{Wan} and Diaz-Vargas \cite{DV} for the Goss zeta function.
If $q=p$, the family of $k$ singleton paths at $1,\ldots,k$ has cost
$C_k=\sum_{j=1}^k d_0((p-1)j)$. With $a_s$ the largest direct digit, \eqref{decay}
and the termwise bound $\delta_0(u)\le \delta_0(u+p-1)/p$ yield
\[
 C_k\le\frac p{p-1}d_0(s-p)\le\frac{N-a_s}{p-1}<N.
\]
Thus no family of fewer than $k$ rows maximizes. Among $k$ singleton paths the cost
is strictly increasing in each position, giving uniqueness. Consequently
\begin{equation}\label{prime}
 D_k=kN-C_k,\qquad \lambda_k=N-d_0((p-1)k),\qquad \rho_k=d_0(1+(p-1)k).
\end{equation}
The last formula is Remark~\ref{primerho}. The $\lambda_k$ decrease strictly and
lie between $a_s$ and $N<pa_s$ since $d_0(s-p)\le(N-a_s)/p<N-a_s$. This proves
\eqref{strict} in the prime case.

Assume now that $f\ge2$. A bound for the cost of a trial family
restricts the number of rows in any maximizing family. At and beyond
the threshold $M$ it also fixes an entire column.

\begin{lemma}\label{pin}
If $k<M$, every maximizing family consists of $k$ singleton intervals. If
$M\le k\le r$, put $\tau=\max\{a<f:m_a=M\}$. Then $1\le \tau<f$, and every
maximizing family has $m\in\{M-1,M\}$ and $x_{j,\tau}=j$ for all its rows.
\end{lemma}
\begin{proof}
For $k<M$ use the cyclic bounds $B_a=m_a-1$ and set
\[
 x_{j,a}=\min_{0\le u<f}p^u(B_{(a+u)\bmod f}-(k-j)),\qquad x_{j,f}=x_{j,0}\quad(1\le j\le k).
\]
The columns increase strictly and $x_{j,a}\ge j$. Adding $u=f$ does not affect the
minimum, so $x_{j,a}=\min(px_{j,a+1},B_a-(k-j))$. Thus either $c_{j,a}=0$ or, by
\eqref{widths},
\[
 c_{j,a}\le n_a-(p-1)(k-j+1)-\ind_{a=0}.
\]
This proves feasibility and gives cost at most $N/(q-1)<N$ by \eqref{decay}. Any
family with fewer than $k$ paths has weight at most $(k-1)N$, proving the first
assertion.

Suppose $k\ge M$. Then $m_0=r+1>M$, so $1\le \tau<f$. Set $B_0=r$, $B_a=m_a$ for
$1\le a\le \tau$, and $B_a=m_a-1$ for $\tau<a\le f$. We construct $M$ paths. Start
at $x_{j,\tau}=j$ and set $x_{j,a}=\min(px_{j,a+1},B_a-(M-j))$ backwards to zero.
These columns increase strictly, have entries at least $j$, and $x_{M,a}=B_a$ since
$pB_{a+1}-B_a=n_a$ for $a<\tau$. In particular $x_{M,0}=r$. Choose $x_{j,f}$
between $x_{j-1,0}+1$ and $x_{j,0}$ so the lengths sum to $k$: the attainable sums
fill $[M,r]$. Apply the same backwards recursion down from $f$ to $\tau+1$. The
step out of $\tau$ has nonnegative count since $x_{j,\tau+1}\ge j$. For all steps
direct substitution gives
\[
 c_{j,a}\le\max(0,n_a-(p-1)(M-j)-\eta_a),\qquad
 \eta_a=\begin{cases}0&a<\tau,\\p&a=\tau,\\p-1&a>\tau.\end{cases}
\]
Put $L=\sum_{a<\tau}d_a(n_a)$. The last row on the left costs $L$. The other
contributions total at most $N/(q-1)$ by \eqref{decay}. The weight therefore
exceeds $(M-1)N-L\ge(M-2)N$. If there were $M-1$ paths with last coordinate $M$ at
$\tau$, the upper step bounds would force the last row backwards to $m_a$ for
$1\le a<\tau$ and to $r$ at zero. This costs at least $L$, contradicting the strict
bound. The remaining possibilities force $x_{j,\tau}=j$ by ordering.
\end{proof}

\subsection{Price estimates and initial slopes}\label{prices}
Put $T_a(c)=\sum_{l\ge0}d_a(c-(p-1)l)$. By \eqref{decay},
$T_a(c)\le qd_a(c)/(q-1)$. The following strict version is useful because the same
digits may occur in several rows.

\begin{lemma}\label{price}
Let $W=p^v$, $a_0=v\bmod f$, and choose prefixes of lengths $0\le c_a\le n_a$.
\begin{enumerate}
\item If all selected prices are below $W$ and at least one of $W/p^i$,
$1\le i\le f$, occurs at most $p-2$ times, then $\sum_a T_a(c_a)<W$.
\item If prices in layers other than $a_0$ are below $W$ and those in layer $a_0$
are at most $W$, with at most $p-2$ copies of $W$, then
\[
 \sum_{a\ne a_0}T_a(c_a)+T_{a_0}(c_{a_0}-(p-1))<W.
\]
\end{enumerate}
\end{lemma}
\begin{proof}
In the first case finiteness and the missing copy give
$\sum_a d_a(c_a)<(p-1)\sum_{l\ge1}W/p^l-W/p^i\le(q-1)W/q$. In the second shorten
the indicated prefix by $p-1$ entries or to zero. This removes all copies of $W$
and at least one copy of $W/q$ if present. Use the first assertion.
\end{proof}

On a subinterval $[a,b]$ we consider families of paths satisfying
\eqref{step}, positivity and strict column ordering, with common
upper bounds on each column, without prescribing the total interval
length in \eqref{interval}. We sum costs only over the steps in
the interval. A cyclic family has $x_{i,f}=x_{i,0}$. For a cut at
$1\le\tau<f$, a left family on
$[0,\tau]$ ends at $x_{i,\tau}=i$, and a right family on $[\tau,b]$ starts at
$x_{i,\tau}=i$. We use the coordinatewise order, with $x<y$ meaning
$x\le y$ and $x\ne y$, and denote meet and join by $\wedge$ and
$\vee$. Write $z_+=\max(z,0)$.

\begin{lemma}\label{submod}
For two families of the same type, size, column bounds and endpoint conditions,
meet and join are feasible and
\[
 \cost(\xx\wedge\yy)+\cost(\xx\vee\yy)\le\cost(\xx)+\cost(\yy).
\]
The same holds for single paths. Minimizing over any subset of coordinates
preserves this inequality on the projected domain of a family closed under meet and
join.
\end{lemma}
\begin{proof}
At one step only incomparable pairs $(u,v),(u',v')$ matter. If $u<u'$ and $v>v'$,
the counts $pv'-u,pv-u'$ are between $pv'-u'$ and $pv-u$ with unchanged sum.
Convexity of $d_a$ proves the claim at this step. Column order is preserved by both
operations. For the last assertion apply the inequality to lifts attaining the two
minima.
\end{proof}

Suppose we replace the last row $x'$ of a $j$-row family by a
feasible row $x\le x'$ with $x_a\ge j$ and the required endpoints.
For $i<j$ put $b_{i,a}=\min(x^{\mathrm{old}}_{i,a},x_a-(j-i))$.
In a left family start with $x^{\mathrm{new}}_{i,\tau}=i$.
In a right family prescribe strictly increasing positive terminal
coordinates $y_i\le b_{i,b}$ for $i<j$; the old terminals satisfy
this condition when the last terminal is unchanged. Recurse backwards by
\begin{equation}\label{cap}
 x^{\mathrm{new}}_{i,a}=\min(b_{i,a},px^{\mathrm{new}}_{i,a+1}).
\end{equation}
In the cyclic case take
$x^{\mathrm{new}}_{i,a}=\min_{0\le h<f}p^h b_{i,(a+h)\bmod f}$,
which satisfies \eqref{cap} since adjoining $h=f$ does not change the
minimum.

\begin{lemma}\label{capping}
The new family is feasible. The cost increase of the preceding rows at step $a$ is
at most $T_a(c_a(x)-(p-1))$ if $x_a<x'_a$, and at most zero otherwise.
\end{lemma}
\begin{proof}
The minima preserve strict order and the lower bound $i$ in row $i$;
no entry increases. In a right family the initial column is unchanged
because each entry already equals its lower bound. The new count is
nonnegative. It can increase only if
$x^{\mathrm{new}}_{i,a}=x_a-l<x^{\mathrm{old}}_{i,a}$, $l=j-i$:
the other choice in \eqref{cap} gives count zero. This requires
$x_a<x'_a$, and in this case
\[
 c^{\mathrm{new}}_{i,a}\le p(x_{a+1}-l)-(x_a-l)=c_a(x)-(p-1)l.
\]
This proves the upper bound on counts and, by summation over $l$, the cost assertion.
\end{proof}

\begin{proposition}[(Successive row minimization)]\label{single}
Fix the number of rows and common column bounds $B_a\le m_a$.
Consider either cyclic families with $B_f=B_0\le r$, or right
families with a prescribed terminal column. If a feasible family
exists, the minimum-cost family is unique. It is obtained as follows.
Starting with the last row and proceeding upwards, minimize the cost
of row $i$ subject to its own step and endpoint conditions, the bounds
$i\le x_{i,a}\le B_a$ and, when the next row has already been chosen,
$x_{i,a}\le x_{i+1,a}-1$.
\end{proposition}
\begin{proof}
The cost of a single row has base-$p$ digits bounded by those of $N$,
so one reads off all the counts from the cost. These counts recover
the row by forward recursion in the right case and by
$(q-1)x_a=\sum_{h=0}^{f-1}p^h c_{(a+h)\bmod f}$ in the cyclic case.
Thus distinct rows have distinct costs.

Let $x'$ be the last row of an optimal family, and let $x$ be the
least-cost single row with the stated bounds. If $x\not\le x'$, then
$x\wedge x'$ costs more than $x$, so Lemma~\ref{submod} implies that
$x\vee x'$ costs less than $x'$. It stays above the preceding rows,
a contradiction. Thus $\delta=x'-x\ge0$.

Suppose $\delta\ne0$. Let $W$ be the largest price added in passing from $x$ to
$x'$, in layer $a_0$. Every deleted price is smaller than $W$: the largest base-$p$
digit position whose multiplicity changes decides the comparison. We claim that if
$\delta_a>0$ and $c_a(x)=c_a(x')>0$, every selected price there is below $W$.
Otherwise the last price $D$ is greater than $W$ since the layer is not $a_0$. Set
$\epsilon_a=1$ and propagate backwards by
\[
 u_i=(p\delta_{i+1}-\delta_i)_+,\qquad \epsilon_i=(p\epsilon_{i+1}-u_i)_+.
\]
For a right path stop at $\tau$ and set $\epsilon_i=0$ after $a$. For a cycle
propagate $f-1$ steps. The estimate
\[
 0\le\epsilon_{a-h}\le(\delta_{a-h}-p^h(\delta_a-1))_+
\]
follows by induction: if the preceding upper bound is zero the next term vanishes;
otherwise substitute it and use $p\delta_{i+1}-u_i\le\delta_i$. Hence
$\epsilon_\tau=0$ in the right case. In the cyclic case $\delta_a=p\delta_{a+1}>0$
implies $\delta_a-1\ge\delta_{a+1}$, so $\epsilon_{a+1}=0$. At propagated steps the
count increment is $\min(p\epsilon_{i+1},u_i)$. The row $x+\epsilon$ thus stays
between the coordinate bounds, removes $D$ at step $a$, and adds only a submultiset
of the added prices. All these prices are below $D$ and together sum to less than
$D$ by the digit multiplicity bound. This contradicts minimality of $x$.

Replace $x'$ by $x$ and apply Lemma~\ref{capping}, keeping the right terminals
fixed. Write $\widehat c_a=c_a(x)$ at steps with $\delta_a>0$ and zero elsewhere.
At layers other than $a_0$ the corresponding prefixes are below $W$ by the claim
for unchanged counts and by the definition of $W$ for changed counts. At $a_0$ they
have at most $p-2$ copies of $W$, since another is added. We save at least $W$
before restoring deleted prices. Such restorations occur only when $\delta_a>0$ and
$a\ne a_0$. Including the preceding rows, the cost change is bounded above by
\[
 -W+\sum_{a\ne a_0}T_a(\widehat c_a)+T_{a_0}(\widehat c_{a_0}-(p-1))<0
\]
by Lemma~\ref{price}. This is impossible. The last row is therefore forced. The
residual family is nonempty and has common bounds reduced to the minimum of the old
bounds and the fixed row minus one. Induction proves the assertion.
\end{proof}

The following formulas include the prime field case. We use them again
when one of the variables in the determinant varies independently of
the others.

\begin{proposition}\label{initial}
For $1\le k<M$ let $C_k$ be the minimum cost of $k$ cyclic paths
with the bounds of Definition~\ref{admissible}, and set $C_0=0$.
The maximizing family in $\cP_k$ is unique and cyclic, and
\[
 D_k=kN-C_k,\qquad \lambda_k=N-C_k+C_{k-1}.
\]
In this range the $\lambda_k$ decrease strictly, exceed the largest
power of $q$ at most $N$ and satisfy \eqref{strict}.
\end{proposition}
\begin{proof}
For $f=1$ this is \eqref{prime}. Suppose $f\ge2$.
Lemma~\ref{pin} and Propositions~\ref{single} and \ref{reduction} give
$D_k=kN-C_k$. Let $w_k>0$ be the cost of the last row of this family; positivity
follows from \eqref{tel}. Dropping it shows $C_k-C_{k-1}\ge w_k$. Conversely, below
this row $x_k$ construct rows $j<k$ by
\[
 x_{j,a}=\min_{0\le u<f}p^u(x_{k,(a+u)\bmod f}-(k-j)).
\]
As in Lemma~\ref{capping}, counts are at most $(c_{k,a}-(p-1)(k-j))_+$. Thus
$C_{k-1}\le w_k/(q-1)<w_k$. It follows that $C_k-C_{k-1}>C_{k-1}-C_{k-2}$ for
$k\ge2$ and $\lambda_1<N$ when defined.

Let $W_0$ be the largest direct digit. The construction in Lemma~\ref{pin} gives
$C_k\le N/(q-1)$. If $W_0\in\cD_0$, the extra unit saved at step zero gives
$C_k\le(N-W_0)/(q-1)<N-W_0$. Otherwise $N-C_k>W_0/p$ since $1-1/(q-1)>1/p$. Thus
$\lambda_k\ge N-C_k$ exceeds the largest power of $q$ at most $N$. By the
congruence following \eqref{tel}, a positive power of $p$ congruent to $1$ modulo
$q-1$ would be a power of $q$ (reduce its exponent modulo $f$). This proves
\eqref{strict} for the initial range.
\end{proof}

\subsection{Cutting at the narrow layer and the width-one case}\label{cutsec}
Cutting at a layer of least width leaves the terminal coordinates on the
right free. We first determine how the minimum cost of a single right
path changes when its terminal coordinate increases.
Consider a single path on $[\tau,b]$, $\tau<b\le f$, starting at $x_\tau=j$ with
$j\le x_h\le B_h$ thereafter. Denote the minimum cost of a prefix ending at $x_a=y$
by $\Psi_a(y)$ on its feasible domain.

\begin{lemma}\label{groups}
The feasible terminal coordinates form an integer interval. The minimizing path for
each terminal coordinate is unique, and its coordinates and step counts are
nondecreasing functions of the terminal coordinate. For each consecutive pair
$y-1,y$ let $Z_y$ be the multiset of additional direct digits selected at $y$,
distinguishing copies by position. Then $|Z_y|\ge p$, the maxima $w(y)=\max Z_y$
increase strictly, and no copy of $w(y)$ was selected at $y-1$.
\end{lemma}
\begin{proof}
Start with $\Psi_\tau(j)=0$ on a singleton. At the next step
\begin{equation}\label{conv}
 \Psi_{a+1}(y)=\min_{x+c=py}\{\Psi_a(x)+d_a(c)\},\qquad 0\le c\le n_a,\quad j\le y\le B_{a+1}.
\end{equation}
For two convex sequences on integer intervals the successive differences of their
minimum convolution are obtained by merging the two ordered difference lists: a
split selects a prefix of each, and the smallest available differences give a
minimizing split. Sampling at multiples of $p$ preserves convexity, and imposing
the bounds leaves an interval. Both components of the split can be taken
nondecreasing. Uniqueness follows from the no-carry single-row argument of
Proposition~\ref{single}. Back substitution proves monotonicity. Subtracting
\eqref{tel} for consecutive terminals gives $p^{b-\tau}\le p^{b-\tau-1}|Z_y|$.

At one step the increments are blocks of $p$ consecutive prices, whose last price
exceeds all prices before the block. For the induction step the first differences
of $\Psi_a$ are sums of earlier increment groups. A group with largest price $d$
has sum in $[d,pd)$, by the bound on digit multiplicities. By induction these
intervals are disjoint and none contains a direct price of the new layer, since the
earlier exponents are in other residue classes. In the merged list the only ties
are therefore runs of at most $p-1$ direct prices. After the initial prefix needed
for the smallest terminal, each further increment takes $p$ terms. Its largest
digit comes from the last term and exceeds the largest digit of every term before
the block. If the last term is an earlier group, the induction hypothesis excludes
its largest digit also from the earlier initial path; if it is direct, its residue
class excludes it there. This proves both assertions.
\end{proof}

Suppose $M\le r$ and take $\tau$ as in Lemma~\ref{pin}; the relation
$m_a=\mu_{(-a)\bmod f}(N)$ identifies it with the index of
Theorem~\ref{polygons}(2). Set $R=r-M+1$, $G=r-k$. For $0\le G\le R$ restrict to
families with $m\in\{M-1,M\}$ and $x_{j,\tau}=j$, as in Lemma~\ref{pin}. We impose
this constraint also at $G=R$, where $k=M-1$. Allow the empty family for $M=1$,
$G=R$. When $m=M-1$, append the formal row $(r,m_1,\ldots,m_f)$. Its step counts
are $n_a$, its cost is $N$ and its interval length is zero. In either case the left
part of the last row is $(r,m_1,\ldots,m_\tau)$ by the upper step bounds. Its cost
is $L=\sum_{a<\tau}d_a(n_a)$.

What remains is a left family $\xx$ of $M-1$ rows on $[0,\tau]$ and a right family
$\yy$ of $M$ rows on $[\tau,f]$, with bounds $r$ at zero and $m_a$ elsewhere. Put
\[
 u_j=x_{j,0}-j\ (j<M),\quad v_j=y_{j,f}-j\ (j\le M),\quad u_0=0,\quad u_M=R.
\]
Here $u_0$ and $u_M$ are boundary values. Both height vectors
$U=(u_1,\ldots,u_{M-1})$ and $V=(v_1,\ldots,v_M)$ are
nondecreasing with entries in $[0,R]$.

\begin{lemma}\label{bijection}
Cutting gives a bijection with the indicated families satisfying
\begin{equation}\label{gap}
 u_{j-1}\le v_j\le u_j\quad(1\le j\le M),\qquad \sum_{j=1}^M(v_j-u_{j-1})=G.
\end{equation}
The weight is $MN-L-\cost(\xx)-\cost(\yy)$.
\end{lemma}
\begin{proof}
The inequalities for earlier rows are $y_{j,f}\le x_{j,0}<y_{j+1,f}$. The last
interval has length $R-v_M$. If $v_M=R$, the terminal is $m_f$, forcing the formal
right row by backwards use of \eqref{widths}. Earlier right paths cannot reach the
formal bound at any layer, since equality would propagate back to $\tau$. The
formal row imposes no ordering on the left. If $v_M<R$, then
$x_{M-1,0}<y_{M,f}\le r$ when $M>1$, so the fixed left row lies strictly above all
preceding ones: equality would force equality at zero. The successive gaps have
lengths $v_j-u_{j-1}$, counting the final unused positions when the row is formal.
Thus the total length is $r-G$. Gluing and dropping any formal row inverts the
construction; the cost identity follows.
\end{proof}

Every terminal column $Y=(y_1,\ldots,y_M)$ with
$1\le y_1<\cdots<y_M\le m_b$ is feasible for a right family on
$[\tau,b]$, $\tau<b\le f$. Indeed, set $z_{j,b}=y_j$ and
$z_{j,a}=\min(pz_{j,a+1},m_a-(M-j))$ backwards. The columns increase
strictly, with $z_{j,a}\ge j$ and $z_{j,\tau}=j$. The counts are
bounded by $(n_a-(p-1)(M-j))_+$. Write $\mathcal R_b(Y)$ for the minimum
right cost with terminal column $Y$, and
$\mathcal R(V)=\mathcal R_f((j+v_j)_{j=1}^M)$. The minimum is attained uniquely by
Proposition~\ref{single}. It increases strictly under a nontrivial
coordinatewise increase of $Y$: lower the terminals of a minimizing
family $y'$ and set $z_{i,a}=\min(y'_{i,a},pz_{i,a+1})$ backwards.
No count increases, and some count decreases by \eqref{tel}.

For nondecreasing vectors of equal sum write $V'\preceq V$ if $S_i(V')\ge S_i(V)$
for every $i$, where $S_i$ sums the first $i$ entries. Thus $V'$ is the more
balanced vector.

\begin{proposition}\label{major}
For $\tau<b\le f$, if $Y'\preceq Y$ and $Y'\ne Y$, then
$\mathcal R_b(Y')<\mathcal R_b(Y)$. In particular $\mathcal R(V')<\mathcal R(V)$ when $V'\preceq V$
and $V'\ne V$. In a minimizing right family the counts at each
step are nondecreasing down the rows.
\end{proposition}
\begin{proof}
For nondecreasing count vectors $c'\preceq c$ at a single step, set
$g_j=d_a(c'_j)-d_a(c'_j-1)$, taking $g_j=0$ at zero. Convexity and summation by
parts give
\[
 \sum_j(d_a(c_j)-d_a(c'_j))\ge\sum_{i<M}(g_{i+1}-g_i)(S_i(c')-S_i(c))\ge0.
\]
The first inequality is strict if some $|c_j-c'_j|\ge p$: the intervening
differences include $p$ consecutive direct prices which cannot all agree.

Induct on the terminal layer, using actual terminal coordinates rather than
heights; subtracting $(1,\ldots,M)$ preserves the partial-sum comparison. For one
step $c_j=py_j-j$ increases strictly and any changed count changes by a nonzero
multiple of $p$. Suppose the claims hold through layer $a$. For an optimum ending
at $Y$ at $a+1$, let $X$ be its penultimate column, $c_j=py_j-x_j$. If
$c_i>c_{i+1}$ then $x_{i+1}-x_i\ge p+1$. Replacing this pair by $x_i+1,x_{i+1}-1$
preserves strict order and decreases the optimal preceding cost strictly by
induction. The two counts become $c_i-1,c_{i+1}+1$, with nonincreasing total cost.
This contradiction proves the order of counts.

Now take $Y'\preceq Y$, $Y'\ne Y$. Start with $\widetilde X=X$,
$\widetilde c_j=py'_j-\widetilde x_j$, temporarily allowing infeasible counts.
Whenever $\widetilde c_i>\widetilde c_{i+1}$, increase $\widetilde x_i$ and
decrease $\widetilde x_{i+1}$ by one. As above strict order remains, and the sum of
squares of the column decreases. Throughout, $S_i(\widetilde c)\ge S_i(c)$:
initially this follows from $Y'\preceq Y$, and if equality held at an index about
to change, the adjacent inequalities would imply
$\widetilde c_i\le c_i\le c_{i+1}\le\widetilde c_{i+1}$. At termination
$\widetilde c\preceq c$ and $\widetilde X\preceq X$. In particular
$c_1\le\widetilde c_1\le\widetilde c_M\le c_M$, so the final step is feasible and
costs no more. If the column changed, the prefix costs strictly less by induction.
Otherwise some count changes by a nonzero multiple of $p$, yielding strict
improvement at the final step.
\end{proof}

\begin{corollary}\label{sort}
For fixed $U,G$ the unique optimal terminal heights are
\[
 V^*=\sort(U,G),\qquad v_i^*=\max(u_{i-1},\min(G,u_i)).
\]
\end{corollary}
\begin{proof}
The first $i$ gaps in \eqref{gap} sum to at most $\min(G,u_i)$. For the displayed
vector the gaps are $\min(G,u_j)-\min(G,u_{j-1})$, giving equality for every $i$.
Hence $V^*\preceq V$ and Proposition~\ref{major} applies.
\end{proof}

Let $\mathcal L$ be the set of feasible left families, including the empty left
family for $M=1$. Set
\begin{equation}\label{CG}
 C(G)=L+\min_{\xx\in\mathcal L}\bigl(\cost(\xx)+\mathcal R(\sort(U,G))\bigr),\qquad 0\le G\le R.
\end{equation}
The maximum weight under this constraint is $MN-C(G)$. The minimum is over a fixed
finite domain and each summand increases strictly with $G$, so $C$ increases strictly.

Before treating $M\ge2$ in \S\ref{heightlayers}, we settle the case $M=1$.

\begin{proposition}\label{widthonethm}
For $f\ge2$ with $M=1$, the maximizing family is unique for every
$k$ and the slopes satisfy \eqref{strict} and \eqref{tailbound}.
\end{proposition}
\begin{proof}
The left family is empty. The only variable is one right path from $1$ to $1+G$,
and every terminal from $1$ to $r+1$ is feasible. At $G=r$, this right path
completes the formal row, so that $C(r)=N$. Lemma~\ref{groups} shows that
$C(G)-C(G-1)$ is a digit sum with at least $p$ digits, each price occurring at
most $p-1$ times. It lies strictly between $w(1+G)$ and $pw(1+G)$, and these
intervals are ordered and disjoint.
Consequently the differences increase strictly, are greater than one and are not
powers of $p$. By uniqueness and Proposition~\ref{reduction}, $D_k=N-C(r-k)$ also
at $k=0$. The largest difference is less than $N$ since $C(r-1)>0$: a row of zero
cost would have $x_0=qx_f$, impossible here for the terminal $x_f=r$ and $x_0=r$.
The congruence follows from \eqref{tel}.
To check \eqref{tailbound}, set $G=r-k$ and let $w$ be the largest
price added in passing from $G$ to $G+1$. All digits added in the
earlier increments have prices below $w$ and together form a submultiset
of the digits of $N$, by Lemma~\ref{groups}. Thus
$\sum_{i>k}\lambda_i=C(G)-C(0)<w$. The new increment contains at
least $p$ digits, each at least $p^\tau$, giving
$\lambda_k\ge w+(p-1)p^\tau$.
\end{proof}

For $q=4$ and $N=682$ we have $M=\tau=1$. The terminal coordinates
$1,2,3$ require respectively $1,3,5$ digits of $\cD_1$, in the order
of Example~\ref{finite682}. Thus $C(0)=2$, $C(1)=42$ and $C(2)=682$.
The degrees are $640$ and $680$, and the pole orders are $640$ and $40$.

\section{The polygon beyond the width threshold}\label{heightlayers}
\subsection{The boundary correction}\label{boundary}
Throughout this section we assume $r\ge1$, $f\ge2$ and $M\le r$, so that
$1\le M\le r$; although Proposition~\ref{widthonethm} already settles
$M=1$, keeping this case with an empty left family allows the later
refinements (such as \S\ref{compression}) to cover all $1\le M\le r$
uniformly. We shall first prove that the minimum
in \eqref{CG} is unique, then compare the minimizers for $G$ and $G+1$.
The comparison gives lower bounds for the successive differences of
$C$. At $k=M$ one further term occurs: the condition $x_{j,\tau}=j$
in Lemma~\ref{pin} need no longer hold at $k=M-1$.

Write $\cD_a[s]=\delta_a(s)$ and $\widetilde{\mathcal R}(z)=\mathcal R(\sort z)$ for
$z\in\{0,\ldots,R\}^M$. In the notation of \S\ref{cutsec}, put
\[
 \Phi(\xx,G)=L+\cost(\xx)+\mathcal R(\sort(U,G)),\qquad
 C(G)=\min_{\xx\in\mathcal L}\Phi(\xx,G).
\]
When $G=R$, the sum of the gaps in \eqref{gap} attains its upper
bound $\sum_{j=1}^M(u_j-u_{j-1})=R$. Thus $v_j=u_j$ for each $j$,
the last row is formal and the other $M-1$ paths are cyclic.
Removing the formal row subtracts $N$ from the cost. Set
\[
 \begin{gathered}
 C_{\mathrm{pin}}=C(R)-N,\qquad E=C_{\mathrm{pin}}-C_{M-1},\\
 \Delta_G=C(G+1)-C(G)\quad(0\le G<R).
 \end{gathered}
\]
Here $C_{M-1}$ is the unrestricted cyclic minimum, so $E\ge0$.
We shall prove that
\begin{equation}\label{correct}
 \lambda_M=\Delta_{R-1}-E,\qquad
 \lambda_k=\Delta_{r-k}\quad(M<k\le r).
\end{equation}
The estimates for $\Delta_G$ separate the slopes and exclude powers
of $p$; at $M$ we must also account for $E$. Table~\ref{tab:tail-notation}
summarizes the notation used throughout this section; the symbols in the
last three rows are introduced in the subsections below and concern the
change from $G$ to $G+1$.
\begin{table}[ht]
\caption{Notation for the minimization beyond the width threshold.}\label{tab:tail-notation}
\centering
\begin{tabular}{@{}ll@{}}
\toprule
Symbol & Meaning\\
\midrule
$M,\tau$ & least width and last layer of that width\\
$R=r-M+1,\ G=r-k$ & number of slopes under consideration and total gap length\\
$U,V$ & left and right heights, with $V=\sort(U,G)$ at the minimum\\
$\mathcal R_b(Y),\ \mathcal R(V),\ \widetilde{\mathcal R}(z)$ & minimum right cost on $[\tau,b]$, on $[\tau,f]$, and before sorting\\
$\Phi(\xx,G),\ C(G)$ & cost for a given left family and its minimum\\
$C_{\mathrm{pin}},\ E$ & cyclic cost with $x_{j,\tau}=j$ and its excess over $C_{M-1}$\\
$\Delta_G,\ j_G$ & increment of $C$ and last position of $G$ in $V(G)$\\
$\sigma_G,\ w_G$ & sum and maximum of the digits added in right row $j_G$\\
$a_G,\ R_G$ & last layer with new coordinate $j_G$ and old cost from there\\
\bottomrule
\end{tabular}
\end{table}

\begin{example}\label{loss}
Take $q=16$, $N=572706271$. The lists are
\begin{align*}
 \cD_0&=(1,16,256),\qquad \cD_2=(4,64,1024,16384),\\
 \cD_1&=(2,131072,2097152,33554432,536870912),\\
 \cD_3&=(8,128,2048,32768).
\end{align*}
Here $(m_0,m_1,m_2,m_3)=(4,3,4,4)$, $r=M=3$ and $\tau=1$.
For $k=2$ the minimizing cyclic rows are $(1,1,1,1,1)$ and
$(3,3,2,3,3)$, whereas prescribing $(x_{1,1},x_{2,1})=(1,2)$
replaces the second row by $(2,2,2,2,2)$. To check the minima,
for each cyclic endpoint in $[1,3]$ take the intermediate triples
in $[1,3]\times[1,4]^2$ satisfying \eqref{step} and compare the
costs of the strictly ordered pairs, first without and then with
the prescribed column. This gives
\[
 C_{M-1}=19950,\qquad C_{\mathrm{pin}}=131310,\qquad E=111360.
\]
\end{example}

\subsection{Submodularity and extremal minimizers}
The minimum right cost is submodular on ordered terminal heights.
In \eqref{CG} the position of $G$ among the heights varies, so we
need the same inequality before sorting. The only additional case is
that of two equal heights.

\begin{proposition}\label{monotone}
The function $\widetilde{\mathcal R}$ is submodular. The minimizing left families in
\eqref{CG} have least and greatest elements, both nondecreasing
coordinatewise as $G$ increases. For $\xx,\xx'\in\mathcal L$ and
$0\le G\le G'\le R$,
\begin{equation}\label{joint}
 \Phi(\xx\wedge\xx',G)+\Phi(\xx\vee\xx',G')
 \le\Phi(\xx,G)+\Phi(\xx',G').
\end{equation}
\end{proposition}
\begin{proof}
On sorted vectors $\mathcal R$ is submodular by Lemma~\ref{submod} applied
to the minimum over the nonterminal coordinates. On the full product
of chains it suffices to check each elementary square. In terms of
the coordinate vectors $e_i$ this means that, for $i\ne j$,
\[
 \widetilde{\mathcal R}(z)+\widetilde{\mathcal R}(z+e_i+e_j)
 \le\widetilde{\mathcal R}(z+e_i)+\widetilde{\mathcal R}(z+e_j)
\]
whenever all four arguments belong to the domain. Summing first
along each coordinate and then over the coordinates of two disjoint
increments gives the general meet--join inequality. If the two
coordinates differ, the increments after sorting affect the last
positions of the two respective value classes, even for consecutive
values. Submodularity on sorted vectors applies.

If the two coordinates are equal, let $j$ now denote the last
position of their common value in $a=\sort z$. We have to show that
\begin{equation}\label{sameclass}
 \mathcal R(a)+\mathcal R(a+e_{j-1}+e_j)\le2\mathcal R(a+e_j).
\end{equation}
Take a minimizing right family for $a+e_j$. Its adjacent rows $P,Q$ at $j-1,j$ have
gaps $g_h=Q_h-P_h$ with $g_\tau=1$, $g_f=2$. Their count differences
$d_h^*=pg_{h+1}-g_h$ are nonnegative by Proposition~\ref{major}. Define
\[
 \eta_f=1,\qquad \eta_h=(p\eta_{h+1}-d_h^*)_+\quad(h=f-1,\ldots,\tau).
\]
Induction gives $0\le\eta_h\le g_h-1$: if $\eta_{h+1}\le g_{h+1}-1$ the next bound
is $(g_h-p)_+$. Thus $\eta_\tau=0$. In one copy replace $Q$ by $Q-\eta$, in another
replace $P$ by $P+\eta$. The two new families remain ordered, with the terminal
vectors on the left of \eqref{sameclass}. The count transferred at step $h$ is
$p\eta_{h+1}-\eta_h=\min(p\eta_{h+1},d_h^*)$, between zero and the old count
difference. Both counts stay feasible and convexity bounds their total cost by the
old sum. This proves \eqref{sameclass}.

It follows that the objective in \eqref{CG} is submodular jointly in the left
family and $G$: projection to $U$ subtracts fixed row indices and preserves both
lattice operations. The feasible domain is a finite lattice. At fixed $G$ meets and
joins of minimizers are minimizers, giving the two extremal elements. For $G<G'$
and minimizers $x,y$ at these parameters, submodularity and minimality show
$x\wedge y$ minimizes at $G$ and $x\vee y$ at $G'$. Taking least elements in both
places gives $x\le y$, and taking greatest elements does likewise.
\end{proof}

\subsection{Comparisons and uniqueness}
To prove uniqueness of the minimizer in \eqref{CG}, we compare two left
families by tracking the largest digit added either in their last differing
row or in the right row determined by its endpoint. We begin with a
comparison bound on the right side of the cut.
For a single right path with fixed initial coordinate and column bounds,
let $\mathcal E(y)$ be the multiset of digits selected by its minimizing
path with terminal coordinate $y$, distinguishing copies by position in
$\cD_a$. By Lemma~\ref{groups}, these multisets are nested, with
increment groups $Z_y=\mathcal E(y)\setminus\mathcal E(y-1)$.

\begin{lemma}\label{right-price-bound}
Fix $\tau<b\le f$ and nondecreasing vectors $V<V'$ in
$\{0,\dots,m_b-M\}^M$. Let $(y_{i,a})$ and $(y'_{i,a})$ be the minimizing
right families on $[\tau,b]$ with $y_{i,b}=i+v_i$ and $y'_{i,b}=i+v'_i$,
respectively. Put $j=\max\{i:v_i<v'_i\}$ and denote their $j$th rows
by $y$ and $y'$.
\begin{enumerate}
\item[\textup{(a)}] The two families agree in every row $i>j$, and
$y\le y'$, $c_a(y)\le c_a(y')$ $(\tau\le a<b)$.
\item[\textup{(b)}] Let $a_*=\max\{\tau\le a<b:y'_a=j\}$ be the last layer at which
$y'$ is at its lower bound. Then $y_a=y'_a$ for $\tau\le a\le a_*$.
\item[\textup{(c)}] With $\mathcal E$ as above for the common
column bounds of row $j$, put
$w=\max\bigl(\mathcal E(y'_b)\setminus\mathcal E(y_b)\bigr)$.
For $a_*\le a<b$, we have
\[
\cD_a[s]\le w\quad(1\le s\le c_a(y')),\qquad
\cD_a[s]< w\quad(1\le s\le c_a(y)).
\]
\end{enumerate}
\end{lemma}

\begin{proof}
By Proposition~\ref{single}, the common terminal coordinates
in rows $i>j$ determine the same rows in both families. Thus $y$ and $y'$
minimize the single-row cost under the same column bounds. Part (a)
follows from Lemma~\ref{groups}. Hence
$j\le y_{a_*}\le y'_{a_*}=j$. Both restrictions to $[\tau,a_*]$ minimize
the cost with these common endpoints, so uniqueness gives (b).

For (c), write $w=p^\nu$. By (a), the difference in cost is the
sum of the added digits. Each power of $p$ occurs at most $p-1$ times,
so
\[
\cost(y')-\cost(y)
\le (p-1)\sum_{\ell=0}^{\nu}p^\ell=pw-1.
\]
Fix $a_*\le a<b$ with $c_a(y')>0$. To compare the last digit used at
step $a$ with this difference, set
\[
z_b=y_b,\qquad
z_h=\min\{y'_h-\ind_{h>a},\,p z_{h+1}\}\qquad(b>h\ge \tau).
\]
Since $y'_h>j$ for $h>a$ and $z_b<y'_b$, we have
$j\le z_h\le y'_h$ for all $h$, with $z_h<y'_h$ for $h>a$.
Thus $z_\tau=j$, and
\[
c_h(z)=(p z_{h+1}-y'_h+\ind_{h>a})_+\le c_h(y'),
\]
with strict inequality at $h=a$ since $z_{a+1}<y'_{a+1}$ and
$c_a(y')>0$. Thus $z$ is feasible for the single-row problem defining
$y$, and
\[
\cD_a[c_a(y')]
\le \cost(y')-\cost(z)
\le \cost(y')-\cost(y)<pw.
\]
As $\cD_a[c_a(y')]$ is a power of $p$, it is at most $w$.
Finally, Lemma~\ref{groups} gives
$w=\max Z_{y'_b}\notin\mathcal E(y'_b-1)$, and
$\mathcal E(y_b)\subseteq\mathcal E(y'_b-1)$ by
Lemma~\ref{groups}. This gives the strict bound for $y$.
\end{proof}

If we raise one left endpoint height from $u<G$ to $u'>G$ while
preserving the order, then by Corollary~\ref{sort} two consecutive
right heights change from $(u,G)$ to $(G,u')$. To raise the first
of these two heights, we use the following construction.

\begin{lemma}\label{row-raise}
Let $x,y$ be two paths on $[a,b]$ satisfying the step bounds, with
$x_h<y_h$ for $a\le h\le b$ and $y_a=x_a+1$. For any integer
$z_b$ with $x_b\le z_b<y_b$, set
$z_h=\min\{y_h-1,pz_{h+1}\}$ $(b>h\ge a)$.
Then $z_a=x_a$, $x_h\le z_h<y_h$ for $a\le h\le b$, and
\[
0\le c_h(z)\le\bigl(c_h(y)-(p-1)\bigr)_+\qquad(a\le h<b).
\]
Thus $z$ satisfies the step bounds, and the costs on $[a,b]$ satisfy
\begin{equation}\label{row-raise-cost}
\cost_{[a,b]}(z)
\le\sum_{h=a}^{b-1}d_h\bigl(c_h(y)-(p-1)\bigr)
\le\frac1q\cost_{[a,b]}(y).
\end{equation}
\end{lemma}

\begin{proof}
Since $x_h\le y_h-1$ and $x_h\le px_{h+1}$, backward induction
gives $x_h\le z_h<y_h$, with $z_a=x_a$ as $y_a=x_a+1$. Since
\[
c_h(z)=(pz_{h+1}-y_h+1)_+
\le\bigl(c_h(y)-(p-1)\bigr)_+,
\]
summing the step costs and applying \eqref{decay} gives
\eqref{row-raise-cost}.
\end{proof}

We now turn to the comparison of two left families. Fix $G$ and suppose that $\xx<\xx'$ in $\mathcal L$. Let $n$ be
the last row in which they differ, write $x,x'$ for its two paths
and put $u=x_0-n\le u'=x'_0-n$. Let $V,V'$ be the optimal right
heights for $\xx,\xx'$ at $G$. If $u<u'$, write
$j=\max\{i:v_i<v'_i\}$, and let $y,y'$ be row $j$ of the corresponding
minimizing right families. Define $W$ to be the largest digit added
in $x\to x'$ or in $y\to y'$, omitting the right rows when $u=u'$,
and let $a_0$ be its layer. Such a digit exists: if $u=u'$, then
distinct left paths with the same endpoints must differ in their
counts, and \eqref{tel} forces an increase in some count. If $u<u'$,
some right count increases by \eqref{tel}.

\begin{lemma}\label{comparison}
Suppose $\xx$ minimizes $\Phi(\cdot,G)$.
\begin{enumerate}
\item For each left step one has
\begin{equation}\label{left-price}
x_a<x'_a,\quad 1\le s\le c_a(x)
\quad\Longrightarrow\quad \cD_a[s]\le W\qquad(0\le a<\tau),
\end{equation}
with strict inequality for $a\ne a_0$.
\item Restore $x$ in row $n$ of $\xx'$ and apply \eqref{cap} to the
preceding left rows, obtaining $\widehat\xx$. Then
\begin{equation}\label{reverse-saving}
\Phi(\widehat \xx,\Gamma)<\Phi(\xx',\Gamma)
\end{equation}
for $\Gamma=G$, and also for $\Gamma=G+1\le R$ if $a_0<\tau$ or $u'>G+1$.
\end{enumerate}
\end{lemma}
\begin{proof}
(i) In $\xx$, replace only $x$ by $x'$. This
preserves strict order since $x\le x'$ and the rows after $n$ agree.
If $u=u'$, the right heights are unchanged. If $u<u'$, Corollary~\ref{sort}
gives the following changes in the optimal right heights.
\[
\begin{array}{ll}
u<u'\le G & v_n\colon u\longmapsto u',\\
G\le u<u' & v_{n+1}\colon u\longmapsto u',\\
u<G<u' & (v_n,v_{n+1})\colon (u,G)\longmapsto(G,u').
\end{array}
\]

Let $V^{\mathrm{mid}}$ be the right heights for the modified
left family at $G$. Suppose first that $u<u'$. The last position $j$
where $V$ and $V'$ differ is
$n$ in the first case and $n+1$ in the other two. From $j$ onwards
$V^{\mathrm{mid}}$ agrees with $V'$, so by Proposition~\ref{single}
the minimizing right family for $V^{\mathrm{mid}}$ also has row $y'$
at $j$. Take $a_*$ as in Lemma~\ref{right-price-bound}.
In the minimizer for $V$, replace $y$ by $y'$. In the third case we
also raise the terminal height of row $j-1$ to $G$. By
Lemma~\ref{right-price-bound}(b), $y_{a_*}=y'_{a_*}=j$, so row $j-1$
has coordinate $j-1$ at layer $a_*$. We may therefore apply
Lemma~\ref{row-raise} to row $j-1$ and $y'$ on $[a_*,f]$ with
$z_f=y_f-1=(j-1)+G$. Since $y$ and $y'$ agree through $a_*$, the
resulting feasible family for $V^{\mathrm{mid}}$ shows that
$\mathcal R(V^{\mathrm{mid}})-\mathcal R(V)$ is at most
\[
\sum_{a=a_*}^{f-1}\bigl(d_a(c_a(y'))+d_a(c_a(y')-(p-1))\bigr)
\le\sum_{a=a_*}^{f-1}T_a(c_a(y')).
\]

Suppose $x_a<x'_a$ and $D=\cD_a[c_a(x)]>W$.
Then $c_a(x')\le c_a(x)$. Put $\delta_h=x'_h-x_h$, set $\epsilon_a=1$ and
$\epsilon_h=0$ for $h>a$, and propagate backwards by
\[
 \epsilon_h=\bigl(p\epsilon_{h+1}-
                    (p\delta_{h+1}-\delta_h)_+\bigr)_+.
\]
As in Proposition~\ref{single}, $0\le\epsilon_h\le\delta_h$.
Replacing $x$ by $x+\epsilon$ therefore preserves the ordering,
removes $D$ and adds only a subset of the digits added in $x\to x'$.
Since $x_0+\epsilon_0\le x'_0$, the vector of right heights obtained
by sorting lies between $V$ and $V^{\mathrm{mid}}$. The same upper
bound for the cost increase therefore applies by monotonicity of $\mathcal R$.
For $u=u'$ the two vectors coincide and this increase is zero.

Apply Lemma~\ref{price}(ii) with price $D$. Use the
prefixes of lengths $c_h(x')$ at left steps where the count increases,
and of lengths $c_h(y')$ for $a_*\le h<f$ when $u<u'$. All other
prefixes, including the one at step $a$, are empty. Every digit
in these prefixes is at most $W$ by the choice of $W$ and
Lemma~\ref{right-price-bound}(c). Thus the left additions and
the right adjustment together cost less than $D$, contradicting the
optimality of $\xx$. This proves \eqref{left-price}, with equality
possible only at step $a_0$ since the lists contain disjoint powers
of $p$.

(ii) Let $\tilde V,\widehat V$ be the right heights for $\xx',\widehat \xx$
at $\Gamma$. Since $\widehat \xx\le \xx'$, we have $\widehat V\le\tilde V$.
If $a_0<\tau$, restoring $x$ removes $W$ on the left, and the minimum
right cost cannot increase by the monotonicity of $\mathcal R$ in \S\ref{cutsec}.

Suppose $a_0\ge \tau$, so $u<u'$ and $W$ is added in $y\to y'$.
By Corollary~\ref{sort}, $\tilde v_i=\widehat v_i=v'_i$ for $i>j$,
$\tilde v_j=u'$ and $v_j\le\widehat v_j<u'$.
Indeed, for $\Gamma=G$ we have $\widehat v_j=v_j$ since all left
heights before $n$ in $\widehat \xx$ are at most $u$. For
$\Gamma=G+1$ we have $u'>G+1$ and $j=n+1$, so
$v_j=\max\{u,G\}$, $\widehat v_j=\max\{u,G+1\}<u'$.

By Proposition~\ref{single}, the minimizing right rows
after $j$ are unchanged, and row $j$ for $\tilde V$ is $y'$. Let
$\widehat y$ be row $j$ for $\widehat V$. Under the common column
bounds we have $y\le\widehat y\le y'$ with nondecreasing counts by
Lemma~\ref{groups}. By the same lemma,
$W$ is the maximum digit of the last increment group $Z_{y'_f}$
in $y\to y'$. Since $y_f\le\widehat y_f<y'_f$, it is also the maximum
digit added in $\widehat y\to y'$, so replacing $y'$ by $\widehat y$
removes $W$. We may apply \eqref{cap} to the preceding right rows
with terminal coordinates
$i+\widehat v_i$, since
\[
i+\widehat v_i\le\min\{i+\tilde v_i,\,\widehat y_f-(j-i)\}
\qquad(i<j).
\]

To bound the cost of these changes, put
\[
\widehat c_a=
\begin{cases}
c_a(x),&0\le a<\tau,\quad x_a<x'_a,\\
c_a(\widehat y),&\tau\le a<f,\quad a_0\ge \tau,\quad \widehat y_a<y'_a,\\
0,&\text{otherwise}.
\end{cases}
\]
By \eqref{left-price} on the left and Lemma~\ref{right-price-bound}(b)--(c)
applied to $\widehat V,\tilde V$ on the right, the first $\widehat c_a$
digits of $\cD_a$ are less than $W$ for $a\ne a_0$.
At $a_0$ they are at most $W$ and include at most $p-2$ copies of
$W$, since the replacement removes at least one copy.

Restoring $x$ adds digits only at steps with $c_a(x)>c_a(x')$,
so $x_a<x'_a$ and $a\ne a_0$. At each such step the additions cost
at most $d_a(\widehat c_a)$. Since $d_a(c)+T_a(c-(p-1))=T_a(c)$,
Lemmas~\ref{capping} and~\ref{price}(ii) give
\[
\Phi(\widehat \xx,\Gamma)-\Phi(\xx',\Gamma)
\le -W+\sum_{a\ne a_0}T_a(\widehat c_a)
 +T_{a_0}\bigl(\widehat c_{a_0}-(p-1)\bigr)<0.
\]
This proves \eqref{reverse-saving} for the indicated values of $\Gamma$.
\end{proof}

For fixed $G$, the right family is uniquely specified by the left
family at a minimum. To obtain uniqueness on the left, it suffices
to compare the two extremal minimizers in Proposition~\ref{monotone}.
We shall also need monotonicity of the paths on both sides of the cut.

\begin{proposition}\label{tailunique}
For each $0\le G\le R$, there is a unique pair
$(\xx(G),\yy(G))$ attaining $C(G)$.
For $0\le G\le G'\le R$, we have
$\xx(G)\le \xx(G')$,
$\yy(G)\le \yy(G')$.
\end{proposition}
\begin{proof}
If the extremal minimizers were distinct, Lemma~\ref{comparison}(ii) at
$\Gamma=G$ would strictly improve the greater one. The optimal right
heights and paths are unique by Corollary~\ref{sort} and
Proposition~\ref{single}. For $G\le G'$, Proposition~\ref{monotone}
now gives $\xx(G)\le\xx(G')$. By
Corollary~\ref{sort}, the optimal right heights are also nondecreasing.
Taking the coordinatewise minimum and maximum of the two right families
therefore preserves their respective terminal columns. Applying
Lemma~\ref{submod} and uniqueness in Proposition~\ref{single} gives
$\yy(G)\le \yy(G')$.
\end{proof}

For $M\le k\le r$, Lemmas~\ref{pin} and~\ref{bijection},
Corollary~\ref{sort} and Proposition~\ref{tailunique} give a unique
maximizing family. Proposition~\ref{reduction} therefore gives
\begin{equation}\label{taildegree}
D_k=MN-C(r-k)\qquad(M\le k\le r).
\end{equation}
Together with Proposition~\ref{initial} this proves
Theorem~\ref{pathmax}. At the preceding index we have
$D_{M-1}=(M-1)N-C_{M-1}=MN-C(R)+E$, also when $M=1$.
Taking differences proves \eqref{correct}.

\subsection{Successive changes of the optimum}
To compare $\Delta_G$ and $\Delta_{G+1}$ we first locate the rows
that can change when $G$ increases by one. Denote the rows of
$\xx(G)$ and $\yy(G)$ by $x_i(G)$ and
$y_i(G)$, respectively, and their endpoint height vectors by
\[
\begin{aligned}
 U(G)&=(u_1(G),\dots,u_{M-1}(G)),\\
 V(G)&=(v_1(G),\dots,v_M(G))=\sort(U(G),G).
\end{aligned}
\]
For $0\le G\le R-1$, let $j_G$ be the last position occupied by $G$ in
$V(G)$, so that
\[
j_G=\max\{j:v_j(G)=G\}=1+\#\{1\le i<M:u_i(G)\le G\}.
\]

\begin{lemma}\label{tailstep}
For $0\le G\le R-1$, the following assertions hold.
\begin{enumerate}
\item[\textup{(a)}] The rows from $j_G$ onwards on the left and those after $j_G$ on
the right remain fixed, that is,
\[
\begin{aligned}
x_i(G+1)&=x_i(G) &&(j_G\le i<M),\\
y_i(G+1)&=y_i(G) &&(j_G<i\le M).
\end{aligned}
\]
\item[\textup{(b)}] The terminal height of right row $j_G$ satisfies
$v_{j_G}(G)=G$, $v_{j_G}(G+1)=G+1$.
\item[\textup{(c)}] The indices $j_G$ satisfy $j_0\le j_1\le\cdots\le j_{R-1}$.
\item[\textup{(d)}] Suppose the left family changes, and let $n$ be the last index
with $x_n(G)\ne x_n(G+1)$. Then $u_n(G)<u_n(G+1)\le G+1$.
If $u_n(G+1)=G+1$, then $n=j_G-1$. In this case, write
$x=x_n(G)$, $x'=x_n(G+1)$ and let $w_G$ be the largest digit added
in passing from $y_{j_G}(G)$ to $y_{j_G}(G+1)$. Then
\[
\cD_a[s]<w_G
\qquad(0\le a<\tau,\ x_a<x'_a,\ 1\le s\le c_a(x)).
\]
\end{enumerate}
\end{lemma}

\begin{proof}
Write $j=j_G$, $\xx=\xx(G)$ and
$\xx'=\xx(G+1)$. By Proposition~\ref{tailunique},
$\xx\le \xx'$. We first prove (d). Suppose $\xx<\xx'$ and take $n$ as in (d).
Put $u=u_n(G)$ and $u'=u_n(G+1)$. Apply Lemma~\ref{comparison} to
$\xx,\xx'$ at $G$, with $W$ and $a_0$ as there. If $a_0<\tau$ or
$u'>G+1$, part (ii) with $\Gamma=G+1$ contradicts the
optimality of $\xx'$ at $G+1$. Thus $a_0\ge \tau$ and $u'\le G+1$.
Since $W$ is added on the right, we have $u<u'$.

If $u'=G+1$, then $u\le G$ and all left heights after $n$ are
unchanged and at least $G+1$. Hence $j=n+1$. By Corollary~\ref{sort},
inserting either $G$ or $G+1$ into $U(G+1)$ gives the same heights
from position $j$ onwards, with height $G+1$ at $j$. Thus the two
right rows compared at position $j$ are $y_j(G)$ and $y_j(G+1)$
by Proposition~\ref{single}. It follows that $W=w_G$, and
Lemma~\ref{comparison}(i) gives strict inequality at every left step. This proves (d).

By (d), if the left family changes, then $u_n(G)\le G$, so $n<j$.
Consequently all left rows from $j$ onwards stay fixed, and their
heights exceed $G$. All left heights before $j$ at $G+1$ are at most
$G+1$, again by (d) and the ordering. Thus Corollary~\ref{sort} gives
$v_j(G+1)=G+1$, $v_i(G+1)=v_i(G)$ $(i>j)$.
By Proposition~\ref{single}, all right rows after $j$ stay
fixed. This proves (a) and (b). Finally, $v_{j_G}(G+1)=G+1$
implies $j_G\le j_{G+1}$ for $G<R-1$, proving (c).
\end{proof}

\begin{corollary}\label{tailcount}
For $M\le k\le r$, the number $m$ of paths in the unique maximizing
collection in $\cP_k$ is independent of $k$ and is given by
\[
m=
\begin{cases}
M,&j_{R-1}=M,\\
M-1,&j_{R-1}<M.
\end{cases}
\]
\end{corollary}

\begin{proof}
By Lemma~\ref{bijection}, row $M$ is formal precisely when
$v_M(G)=R$. Let $0\le G<R-1$. If $j_G<M$, then
$v_M(G+1)=v_M(G)$ by Lemma~\ref{tailstep}(a). If $j_G=M$,
then $v_M(G)=G$ and $v_M(G+1)=G+1\le R-1$ by part (b) of the same
lemma. Thus row $M$ is either formal throughout $0\le G\le R-1$ or has positive
interval length throughout this range. At $G=R-1$, the last occurrence of $R-1$
in $V(R-1)$ is at $j_{R-1}$, so $v_M(R-1)=R$ if and only if $j_{R-1}<M$.
\end{proof}

\subsection{Strict separation of the slopes}
Fix $0\le G\le R-1$. With the notation of Lemma~\ref{tailstep}, put
$j=j_G$, $y=y_j(G)$, $y'=y_j(G+1)$.
By parts (a) and (b) of that lemma, the two paths have the same
column bounds and satisfy $y_f=j+G$ and $y'_f=j+G+1$. Thus the digits
added in passing from $y$ to $y'$ form the increment group
\[
\mathcal Z^{(G)}
=\biguplus_{a=\tau}^{f-1}\ \biguplus_{c_a(y)<s\le c_a(y')}
\{\cD_a[s]\}
\]
of Lemma~\ref{groups}. Denote its sum and largest digit by
\[
\sigma_G=\sum_{d\in\mathcal Z^{(G)}}d
=\cost(y')-\cost(y),
\qquad w_G=\max\mathcal Z^{(G)}.
\]

Let $a_G$ be the last layer at which $y'$ equals $j$, and let
$R_G$ be the cost of $y$ from step $a_G$ onwards. Thus
\[
a_G=\max\{\tau\le a<f:y'_a=j\},\qquad
R_G=\sum_{a=a_G}^{f-1}d_a(c_a(y)).
\]
By Lemma~\ref{right-price-bound}(b), $y$ and $y'$ agree through
layer $a_G$, so $R_G+\sigma_G$ is the cost of $y'$ on $[a_G,f]$.

\begin{proposition}\label{incrementbounds}
For $0\le G<R$ we have
\begin{equation}\label{increment-upper}
 \Delta_G\le\sigma_G,\qquad
 R_G\ge\sum_{h=0}^{G-1}\sigma_h.
\end{equation}
Consequently
\begin{equation}\label{cumulative-bound}
\sum_{h=0}^{G}\Delta_h\le\sum_{h=0}^{G}\sigma_h
\le R_G+\sigma_G\le N-L.
\end{equation}
\end{proposition}
\begin{proof}
Keep the left family at $G$ and replace only $y$ by $y'$ on the right. By
Corollary~\ref{sort}, increasing the last occurrence of $G$ in $V(G)$
by one gives $\sort(U(G),G+1)$. The replacement is feasible by
Proposition~\ref{tailunique} and Lemma~\ref{tailstep}(a).
It costs $\sigma_G$, giving the first inequality.
For $G<R-1$, we claim that
$a_{G+1}\le a_G$, $R_G+\sigma_G\le R_{G+1}$.
Indeed, $j_G\le j_{G+1}$ by Lemma~\ref{tailstep}(c). At layer
$a_{G+1}$, row $j_{G+1}$ is at its lower bound in the right family at $G+2$.
By strict column ordering, row $j_G$ is also at its lower bound there, and
by monotonicity it does so at $G+1$ as well. This proves the first
inequality. Comparing rows $j_G$ and $j_{G+1}$ at $G+1$ by
Proposition~\ref{major} gives
\[
\begin{aligned}
R_G+\sigma_G
&=\sum_{a=a_G}^{f-1}d_a\bigl(c_a(y_{j_G}(G+1))\bigr)\\
&\le\sum_{a=a_{G+1}}^{f-1}d_a\bigl(c_a(y_{j_{G+1}}(G+1))\bigr)
=R_{G+1}.
\end{aligned}
\]
Iteration gives the second inequality in \eqref{increment-upper}.
The last bound in \eqref{cumulative-bound} follows since a single
right path uses at most $n_a$ digits of $\cD_a$ at each step $\tau\le a<f$.
\end{proof}

For a lower bound we shall restore $y$ in row $j$ of the minimizing
right family at $G+1$. This may require a change on the left.
By Lemma~\ref{tailstep}(b) and \eqref{gap},
$u_{j-1}(G+1)\le G+1$ when $j>1$. If $j>1$ and equality holds, put
\[
\begin{gathered}
 n=j-1,\quad x=x_n(G),\quad x'=x_n(G+1),\\
 u=u_n(G)\le G,\quad u'=u_n(G+1)=G+1.
\end{gathered}
\]
In this case we also restore $x$ in left row $n$. The cost of the
digits restored in that row is
\[
 E_G=\sum_{a=0}^{\tau-1}\bigl(d_a(c_a(x))-d_a(c_a(x'))\bigr)_+.
\]
Otherwise we leave the left family unchanged and set $E_G=0$.
To bound the cost of adjusting the preceding rows, put
\[
\widehat c_a=
\begin{cases}
c_a(x),&0\le a<\tau,\quad\text{if $x$ is restored and }x_a<x'_a,\\
c_a(y),&a_G\le a<f,\\
0,&\text{otherwise}.
\end{cases}
\]
Write $K_G=\sum_{a=0}^{f-1}T_a\bigl(\widehat c_a-(p-1)\bigr)$.

\begin{proposition}\label{strictincrements}
For $0\le G<R$ one has
\begin{equation}\label{reverse-cost}
\Delta_G\ge\sigma_G-E_G-K_G,\qquad
E_G+R_G+K_G\le\sum_{a=0}^{f-1}T_a(\widehat c_a)<w_G.
\end{equation}
Consequently
\[
 \Delta_G> R_G+\sigma_G-w_G
 \ge\sum_{h=0}^{G-1}\Delta_h+(p-1)p^\tau,
\]
so $1<\Delta_0<\cdots<\Delta_{R-1}$.
\end{proposition}
\begin{proof}
When $x$ is restored, apply \eqref{cap} to the preceding left rows.
In either case let $\widehat U$ be the resulting left heights and
put $\widehat V=\sort(\widehat U,G)$. The heights before position $j$
in $\widehat U$ are at most $G$, and those from $j$ onwards are
unchanged and greater than $G$ by Lemma~\ref{tailstep}(a).
Thus $\widehat v_j=G$ and $\widehat v_i=v_i(G+1)$ for $i>j$.
Since $\widehat V\le V(G+1)$, we have
$i+\widehat v_i\le\min\{i+v_i(G+1),\,y_f-(j-i)\}$ for $i<j$.
We may therefore restore $y$ in row $j$ and apply \eqref{cap} to
the preceding right rows with terminal coordinates $i+\widehat v_i$.

Restoring $y$ saves exactly $\sigma_G$. As $y$ and $y'$ agree
through $a_G$, Lemma~\ref{capping} bounds the total increase for
preceding rows on both sides by $K_G$. The resulting pair at $G$
costs at most $C(G+1)-\sigma_G+E_G+K_G$, giving the first bound
in \eqref{reverse-cost}. The second follows from
$d_a(c)+T_a(c-(p-1))=T_a(c)$, since $c_a(x)>c_a(x')$ implies
$x_a<x'_a$ whenever $x$ is restored.

If $x$ is restored, $n=j-1$ is the last changed left row by
Lemma~\ref{tailstep}(a), and $u'=G+1$. Thus part (d) of that lemma
on the left and Lemma~\ref{right-price-bound}(c) on the right show
that all digits in the prefixes of lengths $\widehat c_a$ are
strictly less than $w_G$. By
Lemma~\ref{groups}, $|\mathcal Z^{(G)}|\ge p$. Since at most
$p-1$ copies of $w_G$ occur, some digit added at a step $a\ge a_G$
is strictly less than $w_G$. Let $w_G/p^h$ be the largest power of $p$
below $w_G$ whose exponent is congruent to $a$ modulo $f$, where
$1\le h\le f$. The first $c_a(y)$ entries of $\cD_a$ contain
at most $p-2$ copies of $w_G/p^h$, since a later entry is still below
$w_G$. Lemma~\ref{price}(i) now gives
\[
E_G+R_G+K_G\le\sum_{a=0}^{f-1}T_a(\widehat c_a)<w_G.
\]
Every digit of $\mathcal Z^{(G)}$ is at least $p^\tau$. Hence
\[
\Delta_G>R_G+\sigma_G-w_G
\ge\sum_{h=0}^{G-1}\Delta_h+(p-1)p^\tau,
\]
where the last comparison uses \eqref{increment-upper}.
\end{proof}

\begin{proposition}\label{tailslopes}
The slopes satisfy
\begin{equation}\label{all-slopes-strict}
N>\lambda_1>\cdots>\lambda_r>1,
\qquad \lambda_k\equiv1\pmod{q-1}
\end{equation}
and the inequality \eqref{tailbound}. If $E>0$, then
$\lambda_M$ exceeds every power of $q$ at most $N$, and
\begin{equation}\label{join-lower}
\lambda_M\ge N-\frac{N}{q-1},\qquad \lambda_M\notin p^{\ZZ}.
\end{equation}
\end{proposition}
\begin{proof}
For $k>M$, Proposition~\ref{strictincrements} and
\eqref{correct} give
$\lambda_k>\sum_{i=k+1}^r\lambda_i+(p-1)p^\tau$.
The same holds for $k=M$ if $C_{M-1}=C_{\mathrm{pin}}$.
Suppose $C_{M-1}<C_{\mathrm{pin}}$. Then $M>1$, and the
minimizer at $k=M-1$ satisfies $x_{M-1,\tau}=M$, since otherwise strict
ordering would force $x_{i,\tau}=i$ for all $i<M$. As in the proof of
Lemma~\ref{pin}, the left part of the last row is
$(r,m_1,\dots,m_\tau)$, of cost $L$. Hence $C_{M-1}\ge L$.
The construction for $k=M$ in the same proof gives
$C(R-1)\le L+N/(q-1)$. Since $C(0)\ge L$ and $q\ge4$, we obtain
\[
\begin{aligned}
\lambda_M&=N-C(R-1)+C_{M-1}\ge N-\frac{N}{q-1}>1,\\
\sum_{i=M+1}^r\lambda_i&=C(R-1)-C(0)\le\frac{N}{q-1}<\lambda_M.
\end{aligned}
\]
Since $r\ge M>1$, we have $N\ge\ell_q(N)=q+(q-1)r\ge3q-2$.
Thus, using $q\ge4$ and $\tau<f$, we obtain
\[
\lambda_M-\sum_{i=M+1}^{r}\lambda_i
\ge\frac{q-3}{q-1}N\ge\frac N3>q-1>(p-1)p^\tau.
\]

To bound $\lambda_M$ from above, consider the two cases of
Corollary~\ref{tailcount}. If $j_{R-1}<M$, then $M>1$ and row
$M$ is formal at $G=R-1$, so $C(R-1)\ge N$. By the initial-range estimate in
Proposition~\ref{initial},
\[
\lambda_M\le C_{M-1}\le\frac{N}{q-1}
<N-\frac{N}{q-1}\le\lambda_{M-1}.
\]

If $j_{R-1}=M$, the $M$ paths at $k=M$ are cyclic, since their
intervals have total length $M$. Let $W$ be the cost of the last
path, which starts and ends at $r$. By Lemma~\ref{tailstep}(b),
this path becomes the formal row of cost $N$ at $G=R$. Its left
part is unchanged, so \eqref{increment-upper} gives
$\lambda_M\le\Delta_{R-1}\le\sigma_{R-1}=N-W$.
Using the last path to bound the preceding $M-1$ cyclic rows as in
the proof of Proposition~\ref{initial}, we get
$C_{M-1}\le W/(q-1)<W$. Thus $\lambda_M<N$ and, if $M>1$,
$\lambda_{M-1}\ge N-C_{M-1}>\lambda_M$. Together with Proposition~\ref{initial} and
$D_k\equiv k\pmod{q-1}$ from the congruence following \eqref{tel}, we get \eqref{all-slopes-strict}.

Finally, suppose $C_{M-1}<C_{\mathrm{pin}}$ and let
$W_0$ be the largest digit in $\bigcup_a\cD_a$. Since
$N<pW_0$ and $q\ge p^2$, $L\le C_{M-1}\le\frac{N}{q-1}<W_0$.
Thus $W_0\notin\cD_0$, so every power of $q$ below $pW_0$
is at most $W_0/p$. The lower bound for $\lambda_M$ proved above
gives $\lambda_M\ge N-N/(q-1)>W_0/p$. Hence $\lambda_M\notin q^{\ZZ}$.
By \eqref{all-slopes-strict}, any slope which is a power of $p$ must be a power of $q$,
so $\lambda_M\notin p^{\ZZ}$.
\end{proof}

\subsection{Excluding Frobenius powers}
By Proposition~\ref{tailslopes} and \eqref{correct},
it remains to exclude powers of $q$ among the $\Delta_G$. For each
$0\le G\le R-1$, write $w_G=p^iP$, $\tau\le i<f$, $P\in q^{\ZZ}$.
Here $i$ is the step at which $w_G$ is added. By
Lemma~\ref{right-price-bound}(c), all digits contributing to
$R_G+\sigma_G$ are at most $w_G$. As each power of $p$ occurs at
most $p-1$ times in a single path, \eqref{cumulative-bound} gives
\[
\sum_{h=0}^G\Delta_h\le R_G+\sigma_G<pw_G\le qP.
\]
The lower bound requires two arguments. When $\tau\ge2$ we compare
the digits restored on the left with $w_G$. For $\tau=1$ we use the
least digit whose multiplicity changes on the right.

Suppose first that $\tau\ge2$. The possible left digits immediately below $w_G=p^iP$ in their
respective layers are $P,pP,\ldots,p^{\tau-1}P$. An improvement
of the pair at $G$ would be possible if all these digits had to be
restored at once.

\begin{lemma}\label{tge2}
Suppose $\tau\ge2$. For $0\le G\le R-1$, let $P$ be as above. Then
$P<\Delta_G<qP$.
\end{lemma}

\begin{proof}
It remains to prove the lower bound. In the notation of
\eqref{reverse-cost}, the first $\widehat c_a$ digits of each
$\cD_a$ are strictly less than $w_G$. By \eqref{decay},
\[
K_G\le\frac{1}{q-1}\sum_{a=0}^{f-1}d_a(\widehat c_a)
<\frac{w_G}{q-1}.
\]
For $0\le a<\tau$, every digit restored at step $a$ is at most $p^aP$,
since it is less than $w_G=p^iP$ and $a<\tau\le i$.

We claim that for some $0\le a<\tau$ no copy of $p^aP$ is restored.
Otherwise $x$ is restored in the comparison of Proposition~\ref{strictincrements}, and
$c_a(x)-c_a(x')\ge1$ for every $0\le a<\tau$. Since $x_\tau=x'_\tau=n$,
\eqref{tel} gives
\[
u'-u=\sum_{a=0}^{\tau-1}p^a\bigl(c_a(x)-c_a(x')\bigr)
\ge 1+p+\cdots+p^{\tau-1}>1.
\]
Thus $u<G$ since $u'=G+1$.

In the minimizing pair at $G$, increase $x_0$ by one, keeping
$x_1,\dots,x_\tau$ fixed. The next left height, if present, is greater
than $G$, and reducing $c_0(x)$ by one saves its last digit $P$.
By Corollary~\ref{sort}, only the height of right row $n=j-1$ increases,
from $u$ to $u+1\le G$. At layer $a_G$, rows $n$ and $j$ have
coordinates $n$ and $j$, and $n+u+1<y_f$. Apply Lemma~\ref{row-raise} to
$y_n(G)$ and $y$ on $[a_G,f]$ with $z_f=n+u+1$. By
\eqref{row-raise-cost}, the increase in the right cost is at most
$\frac{R_G}{q}<\frac{w_G}{q}\le\frac{P}{p}<P$.
This contradicts optimality at $G$ and proves the claim.

At step $a$, the possible restored digits are $p^aP/q^h$ with
$h\ge0$, each occurring at most $p-1$ times. By the claim, we may
omit at least one term of size $\ge P$ when summing these geometric
bounds. Hence
\begin{equation}\label{charge-t2}
E_G<\sum_{a=0}^{\tau-1}(p-1)\frac{q}{q-1}p^aP-P
=\frac{q}{q-1}(p^\tau-1)P-P.
\end{equation}
Combining \eqref{reverse-cost} and \eqref{charge-t2}, we obtain
\[
\Delta_G>\sigma_G-w_G+P+
\frac{(q-2)p^i-q(p^\tau-1)}{q-1}P
\ge \sigma_G-w_G+P>P,
\]
since $(q-2)p^i-q(p^\tau-1)\ge q-2p^\tau\ge0$ and $\sigma_G>w_G$.
\end{proof}

When $\tau=1$, the bound $u'-u\ge1+p+\cdots+p^{\tau-1}$ in the proof of
Lemma~\ref{tge2} reduces to $u'-u\ge1$ and no longer forces $u<G$.
To handle this remaining case, we examine the $p$-adic valuation of
differences of minimum right costs. We first study the effect of lowering
one terminal coordinate by one. The argument applies to every $\tau$ and
every prefix $[\tau,b]$. Recall from \S\ref{cutsec} that $\mathcal R_b(Y)$
is the minimum right cost with terminal column $Y=(y_1,\dots,y_M)$,
$1\le y_1<\cdots<y_M\le m_b$, and column bounds $m_a$.
The minimizing family is unique by Proposition~\ref{single}.

\begin{lemma}\label{prefix-saving}
Suppose that $Y-\mathbf e_l$ also satisfies the above inequalities,
where $\mathbf e_l$ is the $l$th standard basis vector. Let $z$ and $y$ denote the paths in
row $l$ of the minimizing families for $Y-\mathbf e_l$ and $Y$,
respectively. Put
\[
a_*=\max\{\tau\le a<b:y_a=l\},\qquad
W=\max_{\substack{\tau\le a<b\\c_a(z)<s\le c_a(y)}}\cD_a[s].
\]
Then every digit used by $y$ at steps $a_*\le a<b$ is at most $W$, and
\begin{equation}\label{prefix-save}
\mathcal R_b(Y)-\mathcal R_b(Y-\mathbf e_l)>W-\frac{W}{q-1}>\frac{W}{p}.
\end{equation}
In particular, if $\mathcal R_b(Y)-\mathcal R_b(Y-\mathbf e_l)\le d$ for a digit
$d\in\cD_h$ with $h\notin[\tau,b)$, then $W<d$.
\end{lemma}

\begin{proof}
By Lemma~\ref{right-price-bound}(a)--(c), $z$ and $y$ agree
through layer $a_*$, and for $a_*\le a<b$,
\[
\cD_a[s]\le W\quad(1\le s\le c_a(y)),\qquad
\cD_a[s]<W\quad(1\le s\le c_a(z)).
\]
In the minimizer for $Y$, replacing $y$ by $z$ saves at least $W$.
Apply \eqref{cap} to the preceding rows, keeping their terminal
coordinates fixed.
By Lemma~\ref{capping} and \eqref{decay}, the increase
in their total cost is at most
\[
\sum_{a=a_*}^{b-1}T_a\bigl(c_a(z)-(p-1)\bigr)
\le\frac{1}{q-1}\sum_{a=a_*}^{b-1}d_a(c_a(z))<\frac{W}{q-1}.
\]
This gives \eqref{prefix-save} since $q-1>p$. In the last assertion,
$W\ne d$ because the two digits occur in different lists. Thus $W>d$
would imply $W\ge pd$, contrary to \eqref{prefix-save}.
\end{proof}

We now compare two terminal columns by considering the smallest
digit whose multiplicity changes in some row of the minimizing
right family.

\begin{lemma}\label{right-cost-valuation}
Let $\tau<b\le f$, and let $Y<Y'$ be two strictly increasing
terminal columns of length $M$ with entries in $\{1,\dots,m_b\}$.
Let $c_{i,a},c'_{i,a}$ be the step counts in the respective
minimizing right families, and put
\[
D=\min\left\{\cD_a[s]\ \middle|\
\begin{array}{c}
1\le i\le M,\quad \tau\le a<b,\\
\min(c_{i,a},c'_{i,a})<s\le\max(c_{i,a},c'_{i,a})
\end{array}\right\}.
\]
Then $D$ is added in exactly one row and is never deleted. In
particular,
\[
v_p\bigl(\mathcal R_b(Y')-\mathcal R_b(Y)\bigr)=v_p(D),\qquad
v_p(D)\bmod f\in\{\tau,\dots,b-1\}.
\]
\end{lemma}

\begin{proof}
Denote the two minimizing families by $y,y'$. Their coordinatewise
minimum and maximum have terminal columns $Y,Y'$, respectively.
Applying Lemma~\ref{submod} to the family with free terminal
column and using uniqueness gives $y\le y'$. Since
$Y\ne Y'$, at least one count changes by \eqref{tel}, so
$D$ is well defined. We use the monotonicity of the counts down
each column, proved in Proposition~\ref{major} for every terminal
layer $b$.

\emph{Step 1. No copy of $D$ is deleted.} We first show that for
$\tau<a<b$,
\begin{equation}\label{next-digit}
y'_{i,a}>y_{i,a},\quad c'_{i,a}<n_a
\quad\Longrightarrow\quad
\cD_a[c'_{i,a}+1]>D.
\end{equation}
Suppose instead that $d=\cD_a[c'_{i,a}+1]\le D$. Put
$l=\min\{h:1\le h\le i,\ y'_{i,a}-y'_{h,a}=i-h\}$.
Since $y_{i,a}-y_{l,a}\ge i-l$, we have $y'_{l,a}>y_{l,a}\ge l$.
By the choice of $l$, lowering $y'_{l,a}$ by one preserves strict
order in column $a$. Since $c'_{l,a}\le c'_{i,a}<n_a$, the step-$a$
count $c'_{l,a}+1$ remains feasible and the cost at step $a$ increases
by at most $d$.

The prefix of $y'$ on $[\tau,a]$ minimizes the cost for its terminal
column. Lowering $y'_{l,a}$ by one and minimizing again on $[\tau,a]$
therefore saves at most $d$ by optimality of $y'$ on $[\tau,b]$.
As $d\in\cD_a$, Lemma~\ref{prefix-saving} gives $W<d$.
Let $a_*$ be the last layer before $a$ at which $y'_{l,a_*}=l$.
Then $y_{l,a_*}=l$ as well, and \eqref{tel} gives
\[
\sum_{h=a_*}^{a-1}p^{h-a_*}(c'_{l,h}-c_{l,h})
=p^{a-a_*}(y'_{l,a}-y_{l,a})>0.
\]
Thus some digit is added in row $l$ at a step $a_*\le h<a$.
By Lemma~\ref{prefix-saving} it is at most $W<d\le D$, a
contradiction. This proves \eqref{next-digit}.

No digit is deleted at step $\tau$, since $y'_{i,\tau}=y_{i,\tau}=i$ and
$y'_{i,\tau+1}\ge y_{i,\tau+1}$. If $D$ were deleted at a step $a>\tau$, then
$c'_{i,a}<c_{i,a}$ and $y'_{i,a+1}\ge y_{i,a+1}$ would imply
$y'_{i,a}>y_{i,a}$, whereas $\cD_a[c'_{i,a}+1]\le D$.
This contradicts \eqref{next-digit}.

\emph{Step 2. Only one row adds $D$.} Let $a$ be the step
with $D\in\cD_a$. Suppose at least two rows add $D$ and
let $i$ be the first such row. By minimality
of $D$, the next digit in $\cD_a$ is $D$ for row $i$ and
for some later row of $y$. Since the counts are nondecreasing in
the row index, for $l=i+1$ we have
$\cD_a[c_{i,a}+1]=\cD_a[c_{l,a}+1]=D$.
As $D$ occurs at most $p-1$ times, $0\le c_{l,a}-c_{i,a}\le p-2$.
Put $g_s=y_{l,s}-y_{i,s}$. Then
$g_a=pg_{a+1}-(c_{l,a}-c_{i,a})\ge2$.
Thus $a>\tau$. Since $c_{l,a}+1\le n_a$ and $\cD_a[c_{l,a}+1]=D$, we may
lower $y_{l,a}$ by one at a cost of $D$ at step $a$. By optimality of $y$, the
saving on $[\tau,a]$ is at most
$D$. Lemma~\ref{prefix-saving} shows that every digit used by
row $l$ from the last layer before $a$ with coordinate $l$ through step
$a-1$ is less than $D$.

Let $s_0=\max\{\tau\le s<a:g_s=1\}$. This set contains $\tau$ and
the last layer before $a$ at which row $l$ has coordinate $l$.
Since $c_{l,s_0}-c_{i,s_0}=pg_{s_0+1}-1>0$, we have
$\cD_{s_0}[c_{i,s_0}+1]\le\cD_{s_0}[c_{l,s_0}]<D$.
By minimality of $D$, $c'_{i,s_0}=c_{i,s_0}$. Hence
$y'_{i,s_0}=y_{i,s_0}$ by \eqref{next-digit} if $s_0>\tau$, and
by the initial condition if $s_0=\tau$.

Take $h=\min\{s:s_0<s\le a,\ c'_{i,s}>c_{i,s}\}$, which exists
since row $i$ adds $D$ at step $a$. As $y\le y'$ and
$c'_{i,s}\le c_{i,s}$ for $s_0\le s<h$, the step relations give
$y'_{i,s}=y_{i,s}$ for $s_0\le s\le h$. Now $g_{s_0}=1$ and
$g_h\ge2$. Apply Lemma~\ref{row-raise} to rows $y'_i$ and
$y_l$ on $[s_0,h]$ with $z_h=y'_{i,h}+1$. We obtain
\[
z_{s_0}=y'_{i,s_0},\qquad
y'_{i,s}\le z_s<y_{l,s}\le y'_{l,s}\qquad(s_0\le s\le h).
\]
By \eqref{row-raise-cost},
\[
\cost_{[s_0,h]}(z)
\le\frac1q\sum_{s=s_0}^{h-1}d_s(c_{l,s})<\frac Dq,
\]
since the digits in this sum are less than $D$ and each occurs at
most $p-1$ times. Replacing this segment of row $i$ in $y'$ by $z$
reduces $c'_{i,h}$ by one. Since $c'_{i,h}>c_{i,h}$, the digit
removed at step $h$ is at least $D$. This contradicts optimality
of $y'$.

Let $s_D$ be the number of copies of $D$ added in this row.
Then $1\le s_D\le p-1$. All other digits whose multiplicities change
are divisible by $pD$, so $\mathcal R_b(Y')-\mathcal R_b(Y)\equiv s_DD\pmod{pD}$.
Hence $v_p(\mathcal R_b(Y')-\mathcal R_b(Y))=v_p(D)\equiv a\pmod f$, with
$\tau\le a<b$.
\end{proof}

Suppose that $\tau=1$. Each left path now has a single step, so increasing its initial
coordinate only removes digits. We show that each digit removed
on the left is larger than the smallest digit that changes on the
right. Hence the difference of the total costs has the same valuation
as the difference of the right costs.

\begin{lemma}\label{tone}
Suppose $\tau=1$. For all $0\le G<G'\le R$, we have
$v_p\bigl(C(G')-C(G)\bigr)\not\equiv0\pmod f$.
In particular, $v_p(\Delta_G)\not\equiv0\pmod f$ for $0\le G\le R-1$.
\end{lemma}

\begin{proof}
Write $U,V$ and $U',V'$ for the endpoint heights at $G,G'$,
respectively. By Proposition~\ref{tailunique} and
Corollary~\ref{sort}, $U\le U'$ and $V\le V'$. Since
$\sum_i v'_i-\sum_i v_i=G'-G+\sum_i(u'_i-u_i)>0$, we have $V<V'$.
Apply Lemma~\ref{right-cost-valuation} with $b=f$ to the terminal
columns $(i+v_i)_i$ and $(i+v'_i)_i$, and let $D$ be as in that lemma.
Then $v_p\bigl(\mathcal R(V')-\mathcal R(V)\bigr)=v_p(D)\not\equiv0\pmod f$.

Since $\tau=1$, the left counts satisfy
\[
c'_{i,0}=(p-1)i-u'_i\le(p-1)i-u_i=c_{i,0}\qquad(1\le i<M).
\]
Suppose a digit $d\le D$ is deleted in row $i$ on the left.
Put $h=u'_i>u_i$ and $l=\min\{m:u'_m=h\}$. Then
$u_l\le u_i<h$ and $c'_{l,0}\le c'_{i,0}<c_{i,0}\le n_0$.
Lowering $u'_l$ by one preserves the order and increases the left
cost by $\cD_0[c'_{l,0}+1]\le d$. By Corollary~\ref{sort},
this lowers the first occurrence of $h$ in $V'$ by one, say at
position $l'$. Since $u_l<h=u'_l$, $U\le U'$ and $G<G'$, we have
$\#\{m:v_m<h\}>\#\{m:v'_m<h\}=l'-1$.
Thus $v_{l'}<v'_{l'}$.

By optimality at $G'$, the saving on the right is at most $d$.
Since $d\in\cD_0$, Lemma~\ref{prefix-saving} with $b=f$
gives $W<d$. Let $a_*$ be the last layer before $f$ at which
$y_{l'}(G')$ has coordinate $l'$. By monotonicity, $y_{l'}(G)$ also
has coordinate $l'$ there. Applying \eqref{tel} on $[a_*,f]$
and using $v_{l'}<v'_{l'}$ gives an added digit in row $l'$.
By Lemma~\ref{prefix-saving} it is at most $W<d\le D$, a
contradiction.

Every digit deleted on the left is therefore divisible by $pD$.
Since $L$ is fixed, we obtain
$C(G')-C(G)\equiv \mathcal R(V')-\mathcal R(V)\pmod{pD}$.
Thus $v_p(C(G')-C(G))=v_p(D)\not\equiv0\pmod f$.
\end{proof}

We now combine Lemmas~\ref{tge2} and~\ref{tone} to treat consecutive
sums of the slopes from $M$ onwards and complete the proof of Theorem~\ref{polygons}\textup{(2)}.
Except when the sum starts at $M$ and $E>0$, a consecutive sum
of these slopes is a difference of two values of $C$. In the exceptional
case the lower bound in Proposition~\ref{tailslopes} applies directly.

\begin{corollary}\label{tailsums}
For $M\le k\le\ell\le r$, we have
$D_\ell-D_{k-1}=\sum_{i=k}^{\ell}\lambda_i\notin q^{\ZZ}$.
\end{corollary}

\begin{proof}
If $k>M$, or if $k=M$ and $C_{M-1}=C_{\mathrm{pin}}$,
then \eqref{correct} gives
\[
\sum_{i=k}^{\ell}\lambda_i
=\sum_{h=r-\ell}^{r-k}\Delta_h=C(r-k+1)-C(r-\ell).
\]
For $\tau=1$, the assertion follows from Lemma~\ref{tone}.
For $\tau\ge2$, put $G=r-k$. By Lemma~\ref{tge2} and the upper
bound preceding it,
\[
P<\Delta_G\le\sum_{i=k}^{\ell}\lambda_i
\le\sum_{h=0}^G\Delta_h\le R_G+\sigma_G<qP.
\]

If $k=M$ and $C_{M-1}<C_{\mathrm{pin}}$, then by
\eqref{correct} and \eqref{cumulative-bound},
\[
\lambda_M\le\sum_{i=M}^{\ell}\lambda_i
\le\sum_{h=0}^{R-1}\Delta_h\le N-L\le N.
\]
By Proposition~\ref{tailslopes}, $\lambda_M$
exceeds every power of $q$ at most $N$. This proves the assertion.
\end{proof}

\begin{proof}[Completion of the proof of Theorem~\ref{polygons}\textup{(2)}]
Proposition~\ref{initial} gives \eqref{strict} before the width
threshold, including the case of a prime field. When $M\le r$,
Proposition~\ref{tailslopes} gives \eqref{tailbound} and the strict
inequalities and congruences in \eqref{strict}. Taking $k=\ell$ in
Corollary~\ref{tailsums} excludes powers of $q$. A power of $p$
congruent to $1$ modulo $q-1$ must be a power of $q$.

Put $Y=1/X$. Substitute $Z=Y^{-\lambda_i}T$ in $B_N$ and multiply by
$Y^{D_i+(r-i)\lambda_i}$. The strict inequalities show that only
the adjacent coefficients $i-1,i$ remain at order zero. The reduction
is a power of $T$ times a linear polynomial with nonzero constant and
leading coefficients. Its simple nonzero root lifts to a unit in
$\Fp[[Y]]$, giving a root $\zeta_i$ in $\Fp((1/X))$ of pole order
$\lambda_i$. These $r$ roots exhaust $B_N$ as a polynomial in $Z$.
\end{proof}

\subsection{A refinement for two active layers}\label{compression}
Suppose only layer zero and one other layer can contain digits.
The optimal families of Proposition~\ref{tailunique} can then be
described by a cut at each integer height. This description gives
the lowest nonzero base-$p$ digit position of every slope from $M$
onwards.

\begin{theorem}\label{twolayers}
Suppose $1\le M\le r$ and that, for some $1\le a<f$, every nonzero
base-$p$ digit of $N$ occurs at an exponent congruent to $0$ or $a$
modulo $f$. Then $a=\tau$ and
\begin{equation}\label{twoval}
 \begin{gathered}
  v_p(\lambda_M)>\cdots>v_p(\lambda_r),\qquad
  v_p(\lambda_i)\equiv \tau\pmod f\quad(M\le i\le r),\\
  v_p(D_\ell-D_{k-1})=v_p(\lambda_\ell)\qquad(M\le k\le\ell\le r).
 \end{gathered}
\end{equation}
\end{theorem}
\begin{proof}
At each empty step $h\ne0$ we have $m_h=pm_{h+1}$ and
$x_h=px_{h+1}$. Hence $m_h=p^{a-h}m_a$ for $1\le h\le a$ and
$m_h=p^{f-h}(r+1)$ for $a<h\le f$. As $M<r+1$, the unique minimum
occurs at $a=\tau$. Put $P=p^\tau$, $B=p^{f-\tau}$, so $PB=q$. A row with
coordinates $(x,z,y)=(x_0,x_\tau,x_f)$ has counts
\[
 c_0=Pz-x,\quad c_\tau=By-z,\qquad n_0=PM-r,\quad n_\tau=B(r+1)-M.
\]
The two step bounds and the ordered columns for $x,z,y$ suffice:
all omitted coordinates are fixed positive multiples of $z$ or $y$,
with their upper bounds multiplied by the same factors.

We first show $E=0$. This is immediate for $M=1$. For $M>1$, if the
last row of the optimal cyclic family at $k=M-1$ has $z=M$, then
$Pz-x\le n_0$ forces it to be $(r,M,r)$, of counts $n_0,Br-M$.
In the single-row problem of Proposition~\ref{single} consider instead
$(w,M-1,w)$ with
$w=\min(P(M-1),r-1)\ge M-1$. Its counts are
$(n_0-(P-1))_+$ and $0\le Bw-(M-1)\le Br-M-(B-1)$, so it costs
strictly less. The middle column is therefore $(1,\ldots,M-1)$.
In fact the trial rows $(w_i,i,w_i)$ with $w_i=\min(Pi,r-M+i)$,
$i<M$, have counts at most $(n_0-(P-1)(M-i))_+$ and
$n_\tau-B-(B-1)(M-i)$. Since $P,B\ge p$ and $Br-M>0$, \eqref{decay}
gives $C_{M-1}\le (L+d_\tau(n_\tau-B))/(q-1)<L+d_\tau(n_\tau-B)$.

For $0\le G\le R$ the left and right counts in \eqref{CG} are
$(P-1)i-u_i$ and $(B-1)i+Bv_i$, respectively, with $V=\sort(U,G)$.
The feasible $U$ are exactly the nondecreasing integer vectors with
\[
 l_i=\max(0,(P-1)i-n_0)\le u_i\le b_i^*=\min(R,(P-1)i)
 \quad(1\le i<M).
\]
Indeed the inequalities express the first step and endpoint bounds;
the right counts are at most $(B-1)M+BR=n_\tau$. For $1\le h\le R$
set $s_h=M-\#\{i<M:u_i\ge h\}$. These cuts are nondecreasing and
belong to the intervals
\[
 I_h=[a_h,b'_h]\cap\ZZ,\quad
 a_h=M-\#\{i<M:b_i^*\ge h\},\quad b'_h=M-\#\{i<M:l_i\ge h\}.
\]
Conversely such cuts give $u_i=\#\{h:s_h\le i\}$. Define
\begin{align*}
 T_{h,i}&=\sum_{v=(B-1)i+B(h-1)+1}^{(B-1)i+Bh}\cD_\tau[v]
                     &&(1\le i\le M),\\
 P_{h,i}&=\cD_0[(P-1)i-h+1] &&(a_h\le i<b'_h),\\
 Q_h^e(s)&=\sum_{i=s+1-e}^M T_{h,i}-\sum_{i=s}^{b'_h-1}P_{h,i}
                     &&(s\in I_h,\ e=0,1).
\end{align*}
The indices for $P_{h,i}$ lie in $[1,n_0]$ since $l_i<h\le b_i^*$.
Relative to the left heights $l_i$, level $h$ saves the digits
$P_{h,i}$ for $s_h\le i<b'_h$. Exactly $M-s_h$ entries of $U$
reach this level, so $M-s_h+\ind_{h\le G}$ entries of $V$ do.
Counting right blocks from height zero therefore gives
\begin{equation}\label{levels}
 C(G)=K+\min_{\substack{s_h\in I_h\\s_1\le\cdots\le s_R}}
               \sum_{h=1}^R Q_h^{\ind_{h\le G}}(s_h),
\end{equation}
where $K=L+\sum_{i<M}d_0((P-1)i-l_i)+\sum_{i\le M}d_\tau((B-1)i)$.

For $s<s'$ in $I_h$, the difference $Q_h^e(s)-Q_h^e(s')$ is a sum of
consecutive right blocks minus a sum of left digits at distinct
positions. The largest prices on the two sides have different exponents
modulo $f$. If the larger is on the right, it exceeds the entire left
sum by the digit multiplicity bound. Otherwise let $W$ be the largest
left price. The largest possible right price below $W$ is $W/B$.
Consecutive blocks overlap in one position. Their corresponding
indices differ by $B-1\ge p-1$, so \eqref{decay} bounds the entire
sum by $q/(q-1)$ times the sum of the prefix ending at the last
block. This prefix has at most $p-1$ copies of each $W/(Bq^i)$,
$i\ge0$. The sum of the blocks is therefore at most
\[
 \frac q{q-1}\frac{(p-1)W}{B(1-q^{-1})}<W,
\]
since $q\ge p^2$, $B\ge p$ and $p^3<(p-1)(p+1)^2$.

Let $s_h^e$ minimize $Q_h^e$ on $I_h$. The minimum is unique by
the preceding comparison. Since $Q_h^1(s)-Q_h^0(s)=T_{h,s}$ increases
strictly with $s$ (the shift is $B-1\ge p-1$), $s_h^1\le s_h^0$.
Also $s_h^0\le s_{h+1}^1$ for $h<R$.
Indeed, for $s-1,s\in I_h\cap I_{h+1}$ we have
\begin{align*}
 Q_{h+1}^1(s-1)-Q_{h+1}^1(s)
 &=T_{h+1,s-1}-P_{h+1,s-1}\\
 &\ge T_{h,s}-P_{h,s-1}=Q_h^0(s-1)-Q_h^0(s),
\end{align*}
as the right block shifts one place to the right and the left index
one place to the left. If $s_{h+1}^1<s_h^0$, the intervening interval
lies in both domains because their endpoints are nondecreasing.
Summing would give $Q_{h+1}^1(s_{h+1}^1)>Q_{h+1}^1(s_h^0)$.

Thus the separate minima are compatible in \eqref{levels}, and
only the term at height $h$ changes from $G=h-1$ to $G=h$.
Put $j=s_h^1$, $i=s_h^0$. Since $E=0$, \eqref{correct} gives
\[
 \lambda_{r-h+1}=Q_h^1(j)-Q_h^0(i)
 =T_{h,j}+\sum_{v=j}^{i-1}\bigl(T_{h,v+1}-P_{h,v}\bigr).
\]
Testing each minimum at the other cut bounds this slope between
$T_{h,j}$ and $T_{h,i}$. At $h=R$ this gives
$\lambda_M\le T_{R,M}=d_\tau(n_\tau)-d_\tau(n_\tau-B)<N-C_{M-1}$.

Let $w=\cD_\tau[(B-1)j+B(h-1)+1]$.
The first block contains between one and $p-1$ copies of $w$ and
ends with a larger digit, since $B\ge p$. Every later block starts
at or beyond that last position. If $j<i$, then
$Q_h^1(j)<Q_h^1(j+1)$ gives $P_{h,j}>T_{h,j}$ and the subsequent
left prices are at least as large. All terms except the copies of
$w$ are therefore divisible by $pw$. Hence
$v_p(\lambda_{r-h+1})=v_p(w)\equiv \tau\pmod f$. As $h$ increases by
one, the starting index increases by at least $B$ by the inequalities
between cuts. Since $B\ge p$, the valuations increase strictly with
$h$. Thus $\lambda_\ell$ is the unique summand of least valuation in
$\sum_{i=k}^\ell\lambda_i$ whenever $M\le k\le\ell\le r$.
\end{proof}

\begin{corollary}\label{quadratic}
For $q=p^2$ and $1\le M\le r$, the valuations $v_p(\lambda_i)$ for
$M\le i\le r$ are odd and strictly decreasing.
\end{corollary}
\begin{proof}
The only possible layers are $0$ and $1$, so Theorem~\ref{twolayers}
applies with $\tau=1$.
\end{proof}

For $q=4$, $N=682$ the two blocks are $8+32$ and $128+512$.
Thus $v_2(\lambda_1)=7$ and $v_2(\lambda_2)=3$. For an example
with two rows at the narrow layer, take $p=2$, $f=3$, $\tau=1$ and
$N=1+2\sum_{i=0}^{13}8^i$. Here $s=29$, $r=3$ and
$(m_0,m_1,m_2)=(4,2,8)$. The sole free left height is $u_1\in\{0,1\}$.
At height one the only left saving is one, smaller than either right
block, so both minimizing cuts are two; at height two only this cut
is possible. With $\cD_1[v]=2\cdot8^{v-1}$ we obtain
\[
 \lambda_3=\sum_{v=7}^{10}\cD_1[v],\qquad
 \lambda_2=\sum_{v=11}^{14}\cD_1[v],
\]
of valuations $19$ and $31$. Finally
$\lambda_1=N-1-\sum_{v=1}^3\cD_1[v]$: with $z=1$, increasing the
endpoint from one to two would save one on the left but require four
additional right digits, and $z=2$ was excluded in proving $E=0$.

\section{Ramification and geometric multiplicities}\label{local}
\subsection{Projections, the discriminant and exceptional zeros}
View $B_N=0$ as a curve with coordinates $X,Z$. The branches above
$X=0$ and $X=\infty$ are given by Theorem~\ref{polygons}. We now
consider the projection to the $Z$-line. Assume first that $r\ge1$,
put $R_0=F_r$ and recall that $\Lambda=\deg_X B_N$. A local factor
means a monic irreducible factor in $X$ over the indicated complete
field. Since $D_i+r-i$ increases strictly, the leading $X$-term of
$A_r$ is the unique monomial of largest total degree in $B_N$.

\begin{theorem}\label{fact}
Let $k$ be any extension field of $\Fq$.
\begin{enumerate}
\item For $c\in\Fq$, over $k((Z-c))$ there are exactly $r$ factors whose roots
satisfy $v(X-c)>0$, with $v(Z-c)=1$. They occur once, have degrees and ramification
indices $\rho_1,\ldots,\rho_r$, and their roots satisfy $v(X-c)=1/\rho_i$. The
other factors have total degree $\Lambda-R_0$.
\item One has $\Lambda=D_r=\sum_i\lambda_i$. Over $k((1/Z))$ there are exactly $r$
factors, each occurring once, of degrees and ramification indices $\lambda_i$. With
$v(Z)=-1$ their roots satisfy $v(X)=-1/\lambda_i$.
\end{enumerate}
A uniformizer is $X-c$ for the $r$ factors with $v(X-c)>0$ in the first case,
and $1/X$ in the second, evaluated at a root. In both cases these factors remain
irreducible under any further extension of constants.
\end{theorem}
\begin{proof}
By \eqref{translation} take $c=0$. The negative-slope edges of the $X$-Newton
polygon connect $(F_{i-1},r-i+1)$ and $(F_i,r-i)$. Other monomials from
$A_i Z^{r-i}$ lie to the right at the same height, so cannot lower these edges; the
successive slopes $-1/\rho_i$ increase strictly, and no further negative slope is
possible after height zero. Exactly $\rho_i$ roots counted with multiplicity
therefore have valuation $1/\rho_i$.

The increasing degrees $D_i$ have last term $D_r$. At infinity the points
$(D_i,i-r)$ are vertices, because every point from coefficient $A_i$ lies on or to
their left at height $i-r$ and the successive slopes $1/\lambda_i$ increase
strictly. They start at horizontal coordinate zero and end at $\Lambda$. Exactly
$\lambda_i$ roots counted with multiplicity have valuation $-1/\lambda_i$.

In either case let $n$ be the horizontal length of an edge and $x$ one root. The
valuation denominator forces the ramification index of the extension generated by
$x$ to be at least $n$. It is at most the degree of the minimal polynomial. All
roots of that polynomial have the same valuation by completeness, so the degree is
at most $n$. Equality holds throughout and exhausts the edge. The denominator
argument works over every constant field extension, without separability. The
indicated elements have valuation $1/n$.
\end{proof}

For the projection to the $X$-line, write $\xi_i$ and $\zeta_i$
for the $Z$-roots at zero and infinity with order $\rho_i$ and
pole order $\lambda_i$, respectively. Pairwise differences of these
roots give the orders of the discriminant.

\begin{corollary}[(Discriminant in the second variable)]\label{disc}
Put $\mathfrak d(X)=\Disc_Z B_N(X,Z)$, with the discriminant of a monic linear
polynomial equal to one. Then
\[
 \ord_{X-c}\mathfrak d=2\sum_{i=1}^r(r-i)\rho_i\quad(c\in\Fq),\qquad \mathfrak d\in\Fp[X^q-X].
\]
Its degree is $2\sum_i(r-i)\lambda_i$, so
$\sum_i(r-i)\lambda_i\ge q\sum_i(r-i)\rho_i$.
\end{corollary}
\begin{proof}
Use the product of squared differences of roots. For $i<j$ the finite order of
$\xi_i-\xi_j$ is $\rho_i$ and the pole order of $\zeta_i-\zeta_j$ is $\lambda_i$.
Translation in $Z$ preserves the discriminant, and \eqref{translation} gives
invariance in $X$; Lemma~\ref{invariants} then gives $\mathfrak d\in\Fp[X^q-X]$.
The final inequality sums the orders at the $q$ rational points.
\end{proof}

\begin{proposition}\label{zeros}
For $s\ge q$ the exceptional zeros of $L_N$ are precisely the roots of
$B_N(X,\theta)$ with the same multiplicities. The multiplicity at $\theta^{q^j}$ is
\[
 \sum_{h\ge0,\ h+j\ge0} b_hq^h\qquad(j\in\ZZ).
\]
\end{proposition}
\begin{proof}
By \eqref{normal}, or \cite[(5.7)]{ANT},
\[
 L_N(X)=(-1)^{r+1}\wtp B_N(X,\theta)\prod_h\omega(X^{q^h})^{-b_h}.
\]
The reciprocal of $\omega$ has simple zeros at $\theta^{q^n}$, $n\ge0$, and no
others. After substitution these have multiplicity $q^h$ at $\theta^{q^{n-h}}$. The
product gives the stated sum, supported precisely on $S_N$. Theorem~\ref{orbit}
excludes any polynomial contribution there.
Taking $Z=\theta$ in Theorem~\ref{fact}(ii) now proves
Theorem~\ref{intro:zeros}(1) for $r\ge1$, with the comparison of
counts given by \eqref{tailbound}. For $r=0$ the polynomial is $1$.
\end{proof}

\subsection{The Hasse filtration}
The ramification index of a local factor need not be its inseparable
degree. We recover the latter from the sequence of monic gcds
in \eqref{gcd}, using the convention $\partial_X^{[n]}P=[T^n]P(X+T,Z)$.
For $r=0$ all the gcds equal $1$; in what follows $r\ge1$.

\begin{theorem}\label{hasse}
Each $G_j$ lies in $\Fp[X,Z]$, and
$G_j=1$ for $j>\min\{\max_i v_p(\rho_i),\max_i v_p(\lambda_i)\}$.
The number of distinct exceptional zeros of multiplicity exactly $p^j$ is
\begin{equation}\label{globalcount}
 (\deg_XG_j-\deg_XG_{j+1})/p^j.
\end{equation}
If $v_p(\rho_i)=v_p(N)$ for every $i$, all multiplicities are
$p^{v_p(N)}$. This holds for $q=p$.

Write $G_j=\sum_{a=0}^{r_j}A_{j,a}Z^{r_j-a}$ with $A_{j,0}=1$. If $\varepsilon_i$
is the inseparable degree of the factor of degree $\lambda_i$ in
Theorem~\ref{fact}, then
\begin{equation}\label{Ej}
 \{\deg A_{j,a}-\deg A_{j,a-1}:1\le a\le r_j\}
 =\{\lambda_i:p^j\mid\varepsilon_i\}.
\end{equation}
There are $\lambda_i/\varepsilon_i$ distinct exceptional zeros of
valuation $-1/\lambda_i$, each of multiplicity $\varepsilon_i$.
\end{theorem}
\begin{proof}
Factor $B_N$ into irreducibles $P$ over $\Fp[X,Z]$. They occur once and are monic
in $Z$ after normalization by Theorem~\ref{polygons}(1). None is purely in $X$ by
monicity; none is purely in $Z$ since $B_N(0,Z)=Z^r$ and $A_r\ne0$. Put
$e(P)=\max\{e:P\in\Fp[X^{p^e},Z]\}$. Over $\Fp(Z)$, $P$ is irreducible in $X$ by
Gauss's lemma. Writing $P=Q(X^{p^{e(P)}},Z)$ gives an irreducible $Q$ with nonzero
first derivative in its first variable. Its geometric roots are simple, so those of
$P$ have multiplicity $p^{e(P)}$. The isomorphism $\Fp(Z)\simeq\Fp(\theta)$
preserves this assertion and the coprimality of distinct factors.

We claim $G_j=\prod_{e(P)\ge j}P$. This holds for $j=0$. If $P\mid G_{j-1}$ and
$n=p^{j-1}$, induction gives $\partial_X^{[a]}P=0$ for $0<a<n$. The Hasse product
rule yields
\[
 \partial_X^{[n]}B_N\equiv(B_N/P)\partial_X^{[n]}P\pmod P.
\]
The factor $B_N/P$ is prime to $P$, and the derivative of $P$ is
zero or has smaller $Z$-degree by monicity. On powers of $X^n$ the
indicated derivative is ordinary differentiation in $X^n$; hence it
vanishes precisely for $e(P)\ge j$. This proves the product formula
for the monic gcd, including its polynomiality. The factors with
$e(P)=j$ account for $\deg_X G_j-\deg_X G_{j+1}$ roots counted
with multiplicity, proving \eqref{globalcount}.

By \eqref{support} and \eqref{gcd} we have $e(P)\ge v_p(N)$. Each $Z$-root $\xi_i$
of $P$ is separable over $\Fp((X^{p^{e(P)}}))$ since $P$ has distinct $Z$-roots,
but lies in a purely inseparable extension of that field. Thus it lies in the
smaller field and $p^{e(P)}\mid\rho_i$. This proves the finite bound and the
uniform multiplicity assertion using Remark~\ref{primerho}.

At infinity, Theorem~\ref{polygons}(2) and the same reasoning give
$p^{e(P)}\mid\lambda_i$ on the branches of $P$. To match the projections, if $P$
contains a subset of the $Z$-roots of pole orders $\lambda_i$, its coefficients are
elementary symmetric functions of these roots. Each has a unique largest product,
so the successive differences of the $X$-degrees of its coefficients are just
this subset in descending order. The
reciprocal-slope argument of Theorem~\ref{fact} applied to $P$ gives exactly the
corresponding $X$-factors. Since those factors occur once, their geometric
multiplicities are the unchanged multiplicities $p^{e(P)}$. Applying the elementary
symmetric argument to $G_j$ proves \eqref{Ej}. Counting and the two divisibilities
give the remaining assertions and prove Theorem~\ref{intro:zeros}(2).
\end{proof}

\begin{corollary}\label{insep-multiset}
In the notation of Theorem~\ref{hasse}, let $\delta_i$ be the inseparable
degree of the unique local factor in Theorem~\ref{fact}\textup{(i)} whose
roots satisfy $v(X-c)=1/\rho_i$ (independent of $c\in\Fq$). Then, for every
$j\ge0$,
\[
 \{\ordX A_{j,a}-\ordX A_{j,a-1}:1\le a\le r_j\}
 =\{\rho_i:p^j\mid\delta_i\}
\]
and
\[
 \#\{i:\delta_i=p^j\}=r_j-r_{j+1}=\#\{i:\varepsilon_i=p^j\}.
\]
\end{corollary}
\begin{proof}
By \eqref{translation} take $c=0$. In the proof of Theorem~\ref{hasse},
each irreducible factor $P$ of $B_N$ in $\Fp[X,Z]$ has $Z$-roots $\xi_i$
whose orders $\rho_i$ are strictly increasing, so the successive differences
of the $X$-orders of the coefficients of $P$ are precisely these $\rho_i$.
Applying the reciprocal-slope argument of Theorem~\ref{fact}\textup{(i)}
to $P$ gives the corresponding local $X$-factors at $Z=0$, each
occurring once and having inseparable degree $p^{e(P)}$. Applying the
same elementary symmetric argument to $G_j=\prod_{e(P)\ge j}P$ yields
the first identity. Comparing cardinalities with \eqref{Ej} gives
$\#\{i:p^j\mid\delta_i\}=r_j=\#\{i:p^j\mid\varepsilon_i\}$; subtracting
the equalities for $j+1$ proves the second.
\end{proof}

\subsection{Examples and the limits of the Newton polygons}\label{limits}
For $q=4,N=682$ the finite orders are $10,160$ from $P_0=(10,160,682)$,
$P_1=(170)$. By \eqref{reverse}, $B_{682}(X,Z)=F(X^2,Z)$ with
$F(Y,Z)=Z^2+a(Y)Z+b(Y)$ and
\begin{equation}\label{polys682}
 \begin{aligned}
 a(Y)&=Y^5+Y^{17}+Y^{20}+Y^{65}+Y^{68}+Y^{80}+Y^{257}+Y^{260}+Y^{272}+Y^{320},\\
 b(Y)&=Y^{85}+Y^{277}+Y^{325}+Y^{337}+Y^{340}.
 \end{aligned}
\end{equation}
The $X$-polygon at $Z=\theta$ has vertices $(0,-2),(640,-1),(680,0)$. The formal derivatives are
\[
 a'=Y^4+Y^{16}+Y^{64}+Y^{256},\qquad b'=Y^{84}+Y^{276}+Y^{324}+Y^{336}.
\]
A common factor of $F$ and $F_Y$ cannot depend only on $Y$ by monicity. Over
$\mathbb F_2(Y)$ it would force $Z=b'/a'$ to be a root of $F$. This quotient has
pole order $80$, giving three pole orders $160,400,340$ in $F$; the largest occurs
once. Thus $F$ is separable in $Y$ over $\mathbb F_2(Z)$.

This agrees with the Newton polygon in \cite[p.~1023]{ANT}, whose
horizontal lengths $640$ and $40$ count zeros with multiplicity.
Since the substitution $Y=X^2$ is inseparable in characteristic two,
the numbers of geometrically distinct zeros of valuations $-1/640$
and $-1/40$ are $320$ and $20$, respectively, each of multiplicity
two. Corollary~7.9(2) of \cite{ANT} concerns roots in the second
variable, and Proposition~7.10(1) there concerns the multivariable
polynomial before specialization.

For $q=4$ and $N=43$ we get $B_{43}=Z+X^{10}+X^{34}+X^{40}$,
of inseparable degree two although $2\nmid43$. The local factor whose
roots specialize to $X=0$ at $Z=0$ has degree $10$; the remaining
factors have total degree $30$. To see that even the two polygons
together do not specify the inseparable degrees, consider
\begin{align*}
 B_{91}&=Z+X^{10}+X^{19}+X^{25}+X^{67}+X^{73}+X^{82}+X^{88},\\
 B_{94}&=Z+X^{10}+X^{22}+X^{28}+X^{70}+X^{76}+X^{82}+X^{88}.
\end{align*}
Both polynomials have finite order $10$ and pole order $88$. The
exponents of $X$ give inseparable degrees one and two, respectively.
For a discussion of divisors of zeros of zeta functions over curves,
see Pellarin \cite{PF} and the appendix by Ferraro there.

\section{Frobenius specializations}\label{arith}
\subsection*{Orders, degrees and the affine quotient}
Consider the graph $Z=X^{p^a}$. For $a\ge0$ this amounts to taking
the resultant
$S_0(B_N,Z-X^{p^a})=(-1)^r B_N(X,X^{p^a})$ in $Z$. Appendix~\ref{psc}
gives the corresponding formulas for all principal subresultants
against products of such linear polynomials. We give the single-graph
calculation directly from the roots.

\begin{corollary}\label{split}
For every $a\in\ZZ$ one has, allowing fractional orders and degrees,
\begin{equation}\label{degreeeval}
 \ordX B_N(X,X^{p^a})=\sum_{i=1}^r\min(\rho_i,p^a),\qquad
 \deg_X B_N(X,X^{p^a})=\sum_{i=1}^r\max(\lambda_i,p^a).
\end{equation}
If $a\ge0$, let $Q=p^{\gcd(f,a)}$ and let $b$ denote the first sum.
There is a unique $U\in\Fp[T]$ with $U(0)\ne0$ such that
\[
 B_N(X,X^{p^a})=(X^Q-X)^b U\bigl((X^Q-X)^{Q-1}\bigr).
\]
\end{corollary}
\begin{proof}
For $r=0$ both sums are empty. Otherwise the order is given by
Theorem~\ref{polygons}(1), and the degree follows on factoring over
$\Fp((1/X))$: the two terms in each $X^{p^a}-\zeta_i$ have different
pole orders. When $a\ge0$, each $c\in\F_Q$ belongs to $\Fq$ and
satisfies $c^{p^a}=c$. By \eqref{affine} and Lemma~\ref{invariants}
the specialization is a polynomial in $T=X^Q-X$. It vanishes to
order $b$ at zero, since $T$ has a simple zero there. Under dilation
by $u\in\F_Q^\times$ the polynomial scales by $u^r$ and $T$ by $u$.
Since $Q-1$ divides both $q-1$ and $p^a-1$, we have $b\equiv r\pmod{Q-1}$, so
all exponents of $T$ are congruent to $b$ modulo $Q-1$, proving
the factorization and uniqueness.
\end{proof}

We shall use the case $a=0$ for prime conductors. The same affine
action occurs in Gekeler's study of regularity of small primes
\cite{Gekeler90}, which treats both Bernoulli--Goss and
Bernoulli--Carlitz numbers.

\subsection*{Bernoulli--Carlitz numbers and complements}
With the factorial and exponential of Carlitz \cite{Carlitz} as in
\S\ref{sec:intro}, write
\begin{equation}\label{genBC}
 \frac{u}{e_C(u)}=\sum_{m\ge0}\mathfrak b_m u^m,\qquad
 \mathfrak b_m=\frac{BC_m}{\Pi(m)},\qquad \mathfrak b_0=1.
\end{equation}
We use $\Pi(m)$ for the factorial denoted by $\Gamma_m$ in \cite{HK}.
For the arithmetic of these numbers see \cite{Goss,Thakur}; the
denominators of $BC_m\Pi(m-1)/\Pi(m)$ occur in the study of torsion
in the motivic cohomology of Carlitz twists \cite{GM}.

Only powers with exponent divisible by $q-1$ occur in $e_C(u)/u$ and hence in its
reciprocal. Fix $m>0$ divisible by $q-1$. Choose $d$ with $q^d>m$ such that
\begin{equation}\label{adcomp}
 N=q^d-m,\qquad s=\ell_q(N)\ge q.
\end{equation}
This is possible since $N=(q^d-1)-(m-1)$ gives $s=d(q-1)-\ell_q(m-1)$ by digit
complementation. In particular one can require $r\ge1$. All $h_i$ in \eqref{digits}
are less than $d$. Set
\[
 \Pi_{N,d}=\prod_{i=1}^{s}\ \prod_{\substack{0\le n<d\\n\ne h_i}}
 (\theta^{q^{h_i}}-\theta^{q^n}),\qquad
 J_{N,d}=\prod_{h=0}^{d-1}\prod_{h<n<d}(\theta^{q^h}-\theta^{q^n})^{b_h}.
\]
The terms with $n<h_i$ account for $\Pi(N)$ exactly, so $\Pi_{N,d}=\Pi(N)J_{N,d}$.
In this notation \cite[Proposition~4.3(1)]{ANT} gives
\begin{equation}\label{special}
 \mathfrak b_m=(-1)^r\Pi(N)\frac{B_N(\theta,\theta^{q^d})}{\Pi_{N,d}}
 =(-1)^r\frac{B_N(\theta,\theta^{q^d})}{J_{N,d}}.
\end{equation}
The digit-sum condition matters here. For example, for $q=2$, $d=2$,
$m=2$ we have $N=2$, $s=1$ and $J_{2,2}=1$, whereas \eqref{genBC}
gives $\mathfrak b_2=1/(\theta^2-\theta)^2$. Increasing $d$ gives
an admissible complement.

\subsection*{Rational places and leading units}
For a rational function $V\ne0$ and $c\in\Fq$ put $v_c=\ord_{\theta-c}$ and
\[
 \operatorname{in}_c V=\left.((\theta-c)^{-v_c(V)}V)\right|_{\theta=c}.
\]
In the case $r=0$ read $F_0=0$, $A_0=1$. Let $\kappa_i=[X^{F_i}]A_i$ for $0\le i\le r$.

\begin{theorem}\label{rationalorder}
For every choice \eqref{adcomp} and every $c\in\Fq$,
\begin{align}
 v_c(\mathfrak b_m)&=F_r-\sum_{h=0}^{d-1}(d-1-h)b_h q^h,\label{bcorder}\\
 \operatorname{in}_c\mathfrak b_m&=(-1)^r\kappa_r.\label{bcunit}
\end{align}
Both expressions are independent of $d$. The order of $BC_m$ is
obtained by adding $(m-\ell_q(m))/(q-1)$ to \eqref{bcorder}.
\end{theorem}
\begin{proof}
Write $x=\theta-c$. Translation changes the numerator of the last quotient in
\eqref{special} to $B_N(x,x^{q^d})$. Since $q^d>N>\rho_i$ for $1\le i\le r$, its
term $A_i(x)x^{(r-i)q^d}$ has order $F_i+(r-i)q^d$, strictly decreasing in $i$. The
initial term is $\kappa_r x^{F_r}$. For $r=0$ the numerator is one. Every factor of
$J_{N,d}$ has the form $x^{q^h}-x^{q^n}$ with $n>h$, of order $q^h$ and initial
coefficient one. This proves \eqref{bcorder} and \eqref{bcunit}, including the
independence assertion since the left sides only depend on $m$ and $c$. Finally
$v_c(\mathfrak D_h)=\sum_{n<h}q^n=(q^h-1)/(q-1)$; applying the factorial definition
to the digits of $m$ gives the correction.
\end{proof}

The unit can be computed without constructing the polynomial. For $i>0$ write
$j=\pred(i)$ and $u=F_i-F_j$ as in Proposition~\ref{rec}. Write
$N=\sum_\nu\beta_\nu p^\nu$, $u=\sum_\nu u_\nu p^\nu$. Then
\begin{equation}\label{unitrec}
 \kappa_0=1,\qquad
 \kappa_i=(-1)^{qi-j}\left(\prod_\nu\binom{\beta_\nu}{u_\nu}\right)\kappa_j.
\end{equation}
Indeed in the unique minimizing product of \eqref{reverse}, the part from rows
$j+1,\ldots,i$ maps the last row to column $j$ and the others to their own labels.
Relative to the ordered columns $j,\ldots,i-1$ this is a cycle of length $i-j$. Its
sign cancels the $i-j-1$ factors $-1$; the last entry supplies the signed Lucas
coefficient shown. This leaves the predecessor product for $j$.

\begin{corollary}[(Changing the complement)]\label{change}
Let $N'=q^{d+1}-m$. Write $F_i(N)$ and $\kappa_i(N)$ to indicate the dependence on $N$. Then
\[
 F_{r+1}(N')=F_r(N)+N,\qquad \kappa_{r+1}(N')=-\kappa_r(N).
\]
The specializations satisfy
\[
 B_{N'}(\theta,\theta^{q^{d+1}})
 =-B_N(\theta,\theta^{q^d})\prod_{h<d}(\theta^{q^h}-\theta^{q^d})^{b_h}.
\]
\end{corollary}
\begin{proof}
The new digit at position $d$ is $q-1$, so $r$ increases by one. The sum subtracted
in \eqref{bcorder} increases by $\sum_{h<d}b_hq^h=N$. Compare \eqref{bcorder} and
\eqref{bcunit} for the two representations. Taking the quotient of the two
expressions \eqref{special} gives the last identity, since the new top digit
contributes no factors to $J_{N',d+1}$.
\end{proof}

\begin{example}
For $q=4$, $m=342$ and $d=5$ we have $N=682$. Here $F_r=170$, and the correction in
\eqref{bcorder} is $8+24+64+128=224$. Thus $v_c(\mathfrak b_{342})=-54$ at every
rational finite place. The initial coefficient is one by \eqref{polys682}. Since
$\ell_4(342)=6$, the unnormalized order is $-54+112=58$. Replacing $d$ by six adds
$682$ to both the finite order of the numerator and the correction.
\end{example}

\begin{remark}[(Convolution and Eisenstein series)]\label{hk}
Suppose $p$ is odd, $j\ge1$, $w=(q-1)/2$ and $\alpha\beta=\wtp^2$
with $\alpha/\wtp\notin K_\infty$. For $z=\alpha,\beta$ put
\[
 \mathcal R_j(z)=z^{-w(j-1)-(q-2)}\sum_{a\in A_+}
 \frac{a^{-(q-1)j-(q-2)}}{e_C(za)}.
\]
Both $z/\wtp$ lie outside the closed field $K_\infty$, so
$\operatorname{dist}(za,\wtp A)\ge c_z|a|$ for some $c_z>0$.
Subtracting a nearest point of $\ker e_C=\wtp A$ (bounded subsets
are finite) gives an argument $u$ for which every factor
$1-u/(\wtp b)$, $0\ne b\in A$, in the product for $e_C(u)$ has absolute
value at least one, so $|e_C(za)|\ge c_z|a|$ and the series converges.
Set $E_0=1$ and take $E_k=\mathfrak b_{(q-1)k}$
from \eqref{special} with a common sufficiently large $d$ for
$1\le k\le j+1$. The identity of Hu and Kim
\cite[Theorem~1.2, (1.11)]{HK} becomes
\begin{equation}\label{ram}
 \mathcal R_j(\alpha)+\mathcal R_j(\beta)=
 \sum_{k=0}^{j+1} E_kE_{j+1-k}\,\alpha^{wk}\beta^{w(j+1-k)}.
\end{equation}
Thus the rational orders of the two factors of each coefficient add
and their leading units multiply, by Theorem~\ref{rationalorder}.
For $m>0$ divisible by $q-1$ and $z\in\Cinf\setminus K_\infty$, write
$G_m(z)=\sum_{(a,b)\in A^2\setminus\{(0,0)\}}(az+b)^{-m}$.
The normalized Drinfeld Eisenstein series
$\mathcal E_m(z)=-\wtp^{-m}G_m(z)$ has constant term
$\wtp^{-m}\sum_{a\in A_+}a^{-m}=\mathfrak b_m$ in its $A$-expansion
by \cite[(2.6), (1.10)]{HK}. The order and leading unit of this constant term
at every rational finite place are therefore \eqref{bcorder} and \eqref{bcunit}.
\end{remark}

\section{Prime conductors and cyclotomic class modules}\label{conductors}
\subsection{Local orders and the Herbrand--Ribet--Taelman criterion}\label{bc:local}
We use the same symbol $P$ for a prime in $A$ and the polynomial
obtained by replacing $\theta$ with $X$. Write $v_P=\ord_P$ and
let $\Abar$ be an algebraic closure of $\Fq$. In applying
\eqref{special}, the length $e$ of a complement may be smaller than
the degree $d$ of $P$.

\begin{lemma}\label{bc:bridge}
Let $P\in A$ be monic irreducible of degree $d$ with a root $\alpha\in\Abar$. Let $n=q^e-N$, where
\[
 2\le e\le d,\qquad 1<N<q^e,\qquad N\equiv1\pmod{q-1}.
\]
If $\ell_q(N)\ge q$, then
\begin{equation}\label{bc:eval}
 v_P(BC_n)=v_P(\mathfrak b_n)=\ord_P B_N(X,X^{q^e}).
\end{equation}
If in addition $e=d$, then
\begin{equation}\label{bc:diag}
 P\mid\num(BC_n)\quad\Longleftrightarrow\quad
 B_N(\alpha,\alpha)=0.
\end{equation}
If $\ell_q(N)=1$, then $v_P(BC_n)=0$.
\end{lemma}
\begin{proof}
Suppose $\ell_q(N)\ge q$ and take the complement of length $e$ in \eqref{special}.
Every difference in $J_{N,e}$ or $\Pi(n)$ has the form $\theta^{q^u}-\theta^{q^v}$
with $0<|u-v|<d$. It is a $P$-unit since $\alpha$ has degree $d$. This proves
\eqref{bc:eval}, and $\alpha^{q^d}=\alpha$ gives \eqref{bc:diag}; see also
\cite[Proposition~4.3(2)]{ANT}.

If $N=q^a$, then $1\le a<e$. The complement of length $e+1$ is $q^a+(q-1)q^e$, of
digit sum $q$. Its polynomial is one and \eqref{special} gives
\[
 \mathfrak b_n=\prod_{a<h\le e}(\theta^{q^a}-\theta^{q^h})^{-1}.
\]
Here $h-a\le e-a<d$, so the same argument applies.
\end{proof}

For $e=d$, separability of $P$ identifies $v_P$ with the order
at any root $\alpha$. Thus when $\ell_q(N)\ge q$,
\begin{equation}\label{bc:graphorder}
 v_P(BC_{q^d-N})
 =\ord_{z=0}B_N(\alpha+z,\alpha+z^{q^d}).
\end{equation}
Reduction to the diagonal in \eqref{bc:diag} tests for a positive
order. The order itself is taken along the graph, and can differ
from $\ord_P B_N(X,X)$.

\subsection*{The Herbrand--Ribet--Taelman criterion}
Keep the notation of Corollary~\ref{intro:class}. The module $H_P$
is finite by \cite[Proposition~5]{Taelman}. Identify $k_P=A/P$
with $\Fq(\alpha)$ by sending the residue class of $\theta$ to
$\alpha$. We use the coefficient field $k_P\subset\widehat A_P$
of the completed local ring and the Teichm\"uller character
$\vartheta_P(\sigma_a)=a(\alpha)$. For a character $\chi$ with
values in $k_P^\times$ put
\[
 e_\chi=\frac{1}{q^d-1}\sum_{\sigma\in\Delta_P}\chi(\sigma)\sigma^{-1},
 \qquad H_{P,\chi}=e_\chi(H_P\otimes_A\widehat A_P).
\]
Since $q^d-1$ is a unit, $H_{P,\vartheta_P^N}/PH_{P,\vartheta_P^N}$
identifies with $V_P(N)$. Nakayama's lemma gives equivalence of their
nonvanishing.

For $1<n<q^d-1$ divisible by $q-1$, Taelman's theorem
\cite[Theorems~1 and~6]{HRT} tests divisibility of $BC_n$ by $P$
on the $\vartheta_P^{n-1}$-part of flat cohomology with coefficients
in the Cartier dual of $C[P]$. Duality gives the inverse character
$\vartheta_P^{1-n}=\vartheta_P^{q^d-n}$ on the class module.
This is also the criterion of Angl\`es and Taelman
\cite[Theorems~A and~C, \S8]{AT15}, and the prime-conductor case
of \cite[Theorem~9.16]{APT}. The complementary range $q-1\nmid n$ occurs in
Taelman's Kummer--Vandiver question \cite[Question~1]{HRT}, to which Angl\`es
and Taelman \cite{ATKV} constructed counterexamples. For equivariant
class number formulas for Drinfeld modules over more general Galois
extensions see \cite{dFMM}.

\begin{proposition}\label{local-length}
Let $2\le N\le q^d-2$, $N\equiv1\pmod{q-1}$ and $\chi=\vartheta_P^N$.
Then
\begin{equation}\label{occurrence}
 P\mid\num(BC_{q^d-N})\quad\Longleftrightarrow\quad
 V_P(N)\ne0\quad\Longleftrightarrow\quad H_{P,\chi}\ne0.
\end{equation}
For $\ell_q(N)\ge q$ one has
\begin{equation}\label{length}
 \length_{\widehat A_P}H_{P,\chi}=\ord_{Z-\alpha}B_N(\alpha,Z).
\end{equation}
If $r=1$, every nonzero $H_{P,\chi}$ has length one.
\end{proposition}
\begin{proof}
Take $n=q^d-N$ in the criterion just recalled. For the length,
write $A\otimes_{\Fq}k_P=k_P[Z]$, with $Z$ representing the action
of $\theta$. The character $\chi$ has type $s=\ell_q(N)$, and its
evaluation sends the $s$ variables to the $\alpha^{q^{h_i}}$ of
\eqref{digits}. For $s>q$, Lemma~9.1, Proposition~9.2 and
Corollary~9.3 of \cite{APT} give
\[
 \Fitt_{k_P[Z]}\bigl(e_\chi(H_P\otimes_{\Fq}k_P)\bigr)
       =B_N(\alpha,Z)\,k_P[Z].
\]
For $s=q$ the generic class module is zero by
\cite[Proposition~7.2]{APT}, so the same formula follows by
specialization with $B_N=1$. Completion at $Z-\alpha$ identifies
$k_P[[Z-\alpha]]$ with $\widehat A_P$ by $Z\mapsto\theta$,
since $P$ is separable and $\theta-\alpha$ is a uniformizer. The
completed summand is $H_{P,\chi}$. Fitting ideals commute with this
base change, and the valuation of the Fitting ideal of a finite
length module over a discrete valuation ring is its length. This
proves \eqref{length}. For $r=1$ the polynomial is linear in $Z$.
\end{proof}

\begin{proof}[Proof of Corollary~\ref{intro:class}]
For $d=\deg P\ge L+j$ and $1\le i\le j$ we have
$1<n_i<q^d-1$, since $m+1<q^L$ and $n_i=q^i(m+1)-1$.
Apply \eqref{occurrence} to each $N=q^d-n_i$. For the sparse
complements take the union in \eqref{occurrence}. The only possible
extra endpoint is $N=q^d-1$ for $q=2$; in this case
$BC_1=1/(\theta^2-\theta)$ by \eqref{genBC}, a unit for $d\ge2$.
\end{proof}

\subsection{Fixed complements and the example \texorpdfstring{$N=682$}{N = 682}}
For fixed $N$, all the primes of \eqref{bc:diag} divide the same
diagonal polynomial. If $r=0$ this polynomial is $1$ and all the sets
$\mathcal T_d(N)$ with $q^d>N$ are empty. For $r\ge1$ we remove the
factors supported on $\Fq$ and bound the total degree of the remaining
primes.

\begin{corollary}\label{fixed}
Let $s=q+(q-1)r$ with $r\ge1$. There is a unique $R_N\in\Fp[T]$
with $R_N(0)\ne0$ such that
\[
 B_N(X,X)=(X^q-X)^r R_N\bigl((X^q-X)^{q-1}\bigr),\qquad
 \deg R_N=\frac{\Lambda-qr}{q(q-1)}.
\]
With $\mathcal T_d(N)$ as in the introduction,
\begin{equation}\label{residualbound}
 \sum_{\substack{d\ge2\\q^d>N}}d\,|\mathcal T_d(N)|\le\Lambda-qr.
\end{equation}
For each $d\ge2$ with $q^d>N$ and $\mathcal T_d(N)\ne\varnothing$,
\[
 d\le \gcd(d,q(q-1))\,\frac{\Lambda-qr}{q(q-1)}.
\]
In particular $d\le\deg R_N$ when $d$ is prime to $q(q-1)$.
\end{corollary}
\begin{proof}
Apply Corollary~\ref{split} with $a=0$, so that $Q=q$. Since every
$\rho_i>1$ and every $\lambda_i>1$, the identities \eqref{degreeeval}
give $b=\ordX B_N(X,X)=r$ and $\deg_X B_N(X,X)=\Lambda$. Taking $R_N=U$
yields the unique factorization, and comparing degrees gives the asserted
degree of $R_N$.

Finally, each root $\alpha$ of a prime counted in \eqref{residualbound}
is outside $\Fq$ and satisfies $B_N(\alpha,\alpha)=0$ by
Lemma~\ref{bc:bridge}. These primes are distinct and separable, so
their total degree is bounded by the degree $\Lambda-qr$ of
$R_N((X^q-X)^{q-1})$. Put $\beta=(\alpha^q-\alpha)^{q-1}\ne0$.
The conjugates of $\alpha$ over $\Fq(\beta)$ are among the
$a\alpha+c$ with $a\in\Fq^\times$ and $c\in\Fq$: equality of the
$(q-1)$st powers first gives the scalar $a$, and the kernel of
$X^q-X$ then gives $c$. These expressions are distinct since
$\alpha\notin\Fq$. Thus the Galois group of this finite field
extension embeds in the affine group of order $q(q-1)$, by assigning
to each automorphism the inverse of its corresponding affine map.
Its order also divides $d$, whence
\[
 \frac{d}{\gcd(d,q(q-1))}\le [\Fq(\beta):\Fq]\le\deg R_N,
\]
the last inequality following from $R_N(\beta)=0$.
\end{proof}

For $q=4$ and $N=682$, Theorem~B of \cite{ANT} gives $d<2046$
for a contributing prime. Here $\Lambda=680$, $r=2$, so
Corollary~\ref{fixed} gives total degree at most $672$ and
$d\le56$ when $\gcd(d,12)=1$. We can find all the contributing
degrees by working over $\F_2$.

\begin{example}\label{sixprimes}
With $a,b$ as in \eqref{polys682}, polynomial division gives
\[
 W(X)=\frac{X^2+Xa(X^2)+b(X^2)}{(X^4+X)(X^{16}+X)}
       \in\F_2[X],\qquad \deg W=660.
\]
The denominator contains $X^4+X$ twice and each of the six quadratic
primes over $\F_4$ once. None contributes for $4^d>682$, that is,
$d\ge5$. The following identities certify the factor degrees of $W$.
Starting with $w_0=X$, take $w_{h+1}$ to be the remainder of $w_h^4$
on division by $W$. Successive squaring and the Euclidean algorithm
in $\F_2[X]$ give
\[
 w_{110}=X,\qquad \gcd(W,w_h-X)=1\quad(h=10,22,55).
\]
Thus $W$ divides the separable polynomial $X^{4^{110}}-X$.
Every proper divisor of $110$ divides one of $10,22,55$, so all
irreducible factors over $\F_4$ have degree $110$. There are
$660/110=6$ of them. By \eqref{bc:diag},
\[
 |\mathcal T_d(682)|=
 \begin{cases}
  6 & d=110,\\
  0 & d\ge5,\ d\ne110.
 \end{cases}
\]
For the two local orders the further Euclidean tests are
\[
 \gcd(W,a(X^2))=\gcd(W,Xa'(X^2)+b'(X^2))=1.
\]
At a root $\alpha$ the first gives $\partial_ZB_{682}(\alpha,\alpha)
=a(\alpha^2)\ne0$. In characteristic two,
\[
 B_{682}(\alpha+z,\alpha+z^{4^{110}})
 \equiv \bigl(\alpha a'(\alpha^2)+b'(\alpha^2)\bigr)z^2
 \pmod{z^4},
\]
and the coefficient is nonzero by the second test. Equations
\eqref{bc:graphorder} and \eqref{length} give, for each of the six primes,
\[
 v_P(BC_{4^{110}-682})=2,\qquad
 \length_{\widehat A_P}H_{P,\vartheta_P^{682}}=1.
\]
\end{example}

Keeping $N$ fixed gives only finitely many conductors. Starting with
$342=4^5-682$, one can instead append digits to $342$ and let the
complement vary. This leads to the sequences of \S\ref{bc:prefix}.
In \S\ref{bc:sparsesection} we vary the positions of a bounded or
slowly growing number of nonzero digits in the complement for a
given conductor degree.

\section{New prime divisors along a fixed sequence}\label{bc:prefix}

\subsection{The determinant in an additional variable and the primitive polynomial}
Fix a positive integer $m$ divisible by $q-1$. Put
\begin{equation}\label{bc:indices}
 \begin{gathered}
 L=1+\lfloor\log_q(m+1)\rfloor,\quad Q_0=q^L,\quad
 g=Q_0-1-m=\sum_{h=0}^{L-1}g_hq^h,\\
 n_j=q^j(m+1)-1,\qquad N_j=q^{L+j}-n_j=1+q^jg\quad(j\ge1).
 \end{gathered}
\end{equation}
Here $0\le g_h<q$, $0<g<Q_0-1$ and $q-1\mid g$. The digit sum of $N_j$ is
$s=1+\ell_q(g)=q+(q-1)r$, independently of $j$. Let $\mathbf t_g(X)$ consist of
$g_h$ copies of $X^{q^h}$ for $0\le h<L$. In the notation of Section~\ref{det} put
\begin{equation}\label{bc:extra}
 \mathcal F_m(X,T)=\cB_s(\mathbf t_g(X),T,X^{Q_0})
       =\sum_{i=0}^r U_i(X)T^i.
\end{equation}
The last argument of $\cB_s$ is the variable $Z$ of \eqref{coeff}. Thus
\begin{equation}\label{bc:indexeval}
 B_{N_j}(X,X^{q^{L+j}})=\mathcal F_m(X^{q^j},X).
\end{equation}
The inequality $0<n_j<q^d-1$ is equivalent to $d\ge L+j$. In this range
Lemma~\ref{bc:bridge} with $e=L+j$ gives
\[
 v_P(BC_{n_j})=\ord_P\mathcal F_m(X^{q^j},X)\qquad(\deg P=d).
\]

To compute the degrees of the $U_i$ we put the extra digit at position $L$. Thus
\[
 N_*=Q_0+g,\qquad \ell_q(N_*)=s,\qquad
 M(N_*)=\min_{0\le a<f}m_a(N_*).
\]

For $0\le a<f$ the coefficient in position $L$ of $p^ag$ is at
most $p^a-1$. Adding $p^a q^L$ gives no carry, since $2p^a-1<q$.
Thus $\ell_q(p^aN_*)=p^a+\ell_q(p^ag)$, and $\ell_q(p^ag)$ is a
multiple of $q-1$. It follows that
\begin{equation}\label{bc:width}
 M(N_*)-1=\frac{\min_{0\le a<f}\ell_q(p^ag)}{q-1}-1=b
\end{equation}
as in Theorem~\ref{intro:newprimes}. We write $A_i(X;N_*)$ for
the coefficients of $B_{N_*}$, with degrees $D_i(N_*)$ and
successive differences $\lambda_i(N_*)$.

\begin{proposition}\label{bc:node}
Put $b=M(N_*)-1$. The polynomial $\mathcal F_m$ in \eqref{bc:extra} has degree $b$ in $T$ and
\begin{equation}\label{bc:nodecoef}
 \deg_X U_i=(r-2i)Q_0+D_i(N_*)\qquad(0\le i\le b).
\end{equation}
If $b>0$, put $\omega_i=2Q_0-\lambda_i(N_*)$ for $1\le i\le b$. Then
\begin{equation}\label{bc:nodepoles}
 \begin{gathered}
 q^{L-1}\le m+1<\omega_1<\cdots<\omega_b<Q_0,\\
 \omega_i\equiv1\pmod{q-1},\qquad \omega_i\notin p^\ZZ,
 \end{gathered}
\end{equation}
and the $b$ roots of $\mathcal F_m$ in $T$ are simple and lie in $\Fp((1/X))$, with
pole orders $\omega_1,\ldots,\omega_b$.
\end{proposition}
\begin{proof}
For $r=0$ the determinant is one. In this case $m_0(N_*)=1$ and the digit $Q_0$ in
layer zero gives $m_1(N_*)\ge1$ by \eqref{division}. Positivity propagates by
Lemma~\ref{grouping}, so $b=0$.

Assume $r\ge1$. Form the lists $\cD_a$ of Section~\ref{group} for $g$, with lengths
$n_a(g)$ and prefix sums $d_a$. The lists for $N_*$ have just one further entry,
namely $Q_0$ in layer zero. With $R_a=m_a(N_*)-1$, \eqref{widths} gives
\begin{equation}\label{bc:caps}
 R_0=R_f=r,\qquad b=\min_{0\le a<f}R_a,\qquad
 n_a(g)=pR_{a+1}-R_a+p-1.
\end{equation}

Write $G(Y)=\prod_h(Y-X^{q^h})^{g_h}$ and $G_u=[Y^u]G(Y)$. Before substituting for $Z$ write
\[
 \cB_s(\mathbf t_g(X),T,Z)=\sum_{h=0}^r V_h(X,T)Z^{r-h}.
\]
By Proposition~\ref{mat} and its proof, with $H_X(Y)=(Y-T)G(Y)$ the matrix is
\[
 \bigl(Z\ind_{u=v}-\ind_{v=u-1}
                  +G_{qu-v-1}-T G_{qu-v}\bigr)_{1\le u,v\le r}.
\]
The matrix $(G_{qu-v})$ has rank at most $b$. Indeed, as in \eqref{product}, up to
the factor $(-1)^{\ell_q(g)}X^g$ this matrix is the product, in order of
application $a=0,\ldots,f-1$, of the matrices
\[
 \left(\lbrack W^{pu-v}\rbrack\prod_{w\in\cD_a}(1-X^{-w}W)\right)_{
                 1\le u\le R_{a+1},\ 1\le v\le R_a}.
\]
Starting with $x_0=v\le r$, every integral step satisfies
\[
 px_{a+1}=x_a+c_a\le R_a+n_a(g)=pR_{a+1}+p-1,
\]
so $x_{a+1}\le R_{a+1}$. This proves the rank bound, hence
$\deg_T\mathcal F_m\le b$ by multilinearity in the columns. Each term of $V_h$ uses
$h$ entries of the matrix with $Z=0$. Thus
\begin{equation}\label{bc:crude}
 \deg_T V_h\le h,\qquad \deg_X V_h\le hg,\qquad
 V_h(X,X^{Q_0})=A_h(X;N_*),
\end{equation}
where the last identity uses the extra digit at position $L$.

We need a bound on the cyclic costs for $N_*$. For $0\le i\le b$ put
$C_i=iN_*-D_i(N_*)$. By Proposition~\ref{initial}, $C_i$ is the minimum cost of $i$
cyclic rows, since $i<M(N_*)$. We claim that
\begin{equation}\label{bc:small}
 0\le C_i< m+1.
\end{equation}
For $i>0$ use the cyclic rows
\[
 x_{u,a}=\min_{0\le v<f}p^v\bigl(R_{a+v}-(i-u)\bigr)
                    \qquad(1\le u\le i),
\]
with subscripts modulo $f$. The columns increase strictly and $x_{u,a}\ge u$.
Adjoining $v=f$ leaves the minimum unchanged. Thus $x_{u,a}$ is the smaller of
$R_a-(i-u)$ and $px_{u,a+1}$. The step count is either zero or at most
$n_a(g)-(p-1)(i-u+1)$ by \eqref{bc:caps}. These rows use only the lists for $g$.
Summing \eqref{decay} gives
\[
 C_i\le g\sum_{v=1}^i q^{-v}
    <\frac{g}{q-1}\le q^{L-1}\le m+1,
\]
as $g=Q_0-(m+1)$. This proves \eqref{bc:small}, also for $i=0$.

For $h=i>0$ the terms of $V_i(X,X^{Q_0})$ coming from powers of $T$ below $i$ have
degree at most $ig+(i-1)Q_0$. By \eqref{bc:small} this is less than
$D_i(N_*)=i(g+Q_0)-C_i$. Hence, including the immediate case $i=0$,
\[
 \deg_X[T^i]V_i=ig-C_i,\qquad
 U_i=\sum_{h=i}^r X^{(r-h)Q_0}[T^i]V_h.
\]
The term with $h=i$ has degree $(r-i)Q_0+ig-C_i$. For $h>i$ the bound in
\eqref{bc:crude} gives degree at most $(r-h)Q_0+hg$. The difference is at least
\[
 (h-i)(Q_0-g)-C_i=(h-i)(m+1)-C_i>0.
\]
This proves \eqref{bc:nodecoef} and $U_b\ne0$.

Suppose $b>0$. The successive drops in \eqref{bc:nodecoef} are
\[
 \omega_i=2Q_0-\lambda_i(N_*)=m+1+C_i-C_{i-1}.
\]
They increase strictly by Proposition~\ref{initial}. Since $\lambda_1(N_*)<N_*$,
the first exceeds $m+1$. For the upper bound, $C_i\le g\sum_{v=1}^i q^{-v}<g$ and
$C_{i-1}\ge0$. The congruence follows from \eqref{strict}. A power of $p$ congruent
to one modulo $q-1$ is a power of $q$, and the interval in \eqref{bc:nodepoles}
contains none. At $T=X^{\omega_i}z$ the two highest terms after removal of the
common power of $X$ reduce to $z^{i-1}(a_i+a'_iz)$ with $a_ia'_i\ne0$. Hensel's
lemma lifts the nonzero simple root. The $b$ distinct orders account for all roots.
\end{proof}

Let $C(X)$ be the monic gcd of $U_0(X),\ldots,U_b(X)$ in $\Fp[X]$ and write
\begin{equation}\label{bc:prim}
 \begin{gathered}
 \mathcal F_m(X,T)=C(X)F(X,T),\qquad D=\deg_X F=rQ_0-\deg C,\\
 H_j(X)=F(X^{q^j},X)\qquad(j\ge0).
 \end{gathered}
\end{equation}
Proposition~\ref{bc:node} gives $\deg H_j=Dq^j$ even at $j=0$:
the coefficient degrees drop by $\omega_i>1$ when the exponent
of $T$ increases by one. If $b=0$, the polynomial $F$ is a nonzero
constant. By \eqref{bc:indexeval}, every prime divisor of
$\num(BC_{n_j})$ of degree at least $L+j$ must then divide
$C(X)^{q^j}$. There are none once $L+j>\deg C$. This proves
Theorem~\ref{intro:newprimes}(2).

Suppose henceforth that $b>0$. Comparing the two extreme coefficients of $F$ gives
\[
 D\ge\sum_{i=1}^b\omega_i>b(m+1).
\]
For $j\ge1$ let $\cP_j(m)$ be the set of monic irreducible $P\in A$ such that
$\deg P\ge L+j$ and $P\mid\num(BC_{n_j})$. Put
\[
 \cP_j^*(m)=\cP_j(m)\setminus\bigcup_{1\le i<j}\cP_i(m).
\]
Since $L+i<L+j$ for $i<j$, this removes every prime in $\cP_j(m)$ dividing the
numerator of some $BC_{n_i}$ with $1\le i<j$.

\begin{lemma}\label{bc:simple}
Suppose $b>0$. For all sufficiently large $j$, every
$P\in\cP_j(m)$ satisfies $v_P(BC_{n_j})=1$. As $j\to\infty$,
\begin{align}
 \sum_{P\in\cP_j(m)}\deg P
    &=Dq^j+O_{q,m}(q^{j/2}),\label{bc:mass}\\
 \sum_{P\in\cP_j(m)\setminus\cP_j^*(m)}\deg P
    &=O_{q,m}(q^{j/2}).\label{bc:old}
\end{align}
\end{lemma}
\begin{proof}
By Proposition~\ref{bc:node},
\[
 R(X)=\operatorname{Res}_T(F,\partial_TF)\ne0,\qquad
 \deg R\le(2b-1)D.
\]
For any $\xi\in\Abar$, $F(\xi^{q^j},T)$ is nonzero by the choice of $C$. At $X=\xi+z$ one has
\[
 H_j(\xi+z)\equiv F(\xi^{q^j},\xi+z)\pmod{z^{q^j}}.
\]
Once $q^j>b$, each root has multiplicity at most $b$. At a multiple
root $\xi$, both $F(\xi^{q^j},T)$ and its derivative in $T$ vanish
at $T=\xi$. Hence $R(\xi^{q^j})=R(\xi)^{q^j}=0$. The excess of
the total multiplicity over the number of distinct roots is at most
$(b-1)\deg R$, so $H_j$ has $Dq^j+O_{q,m}(1)$ distinct roots. Since
$\mathcal F_m(X^{q^j},X)=C(X)^{q^j}H_j(X)$, for
$L+j>\max(\deg C,\deg R)$ all prime divisors of degree at least
$L+j$ in \eqref{bc:indexeval} come from $H_j$ and are simple.

Count roots over $\Abar$, so that a prime of degree $d$ contributes $d$ roots. If
$d\le j$, a root of $H_j$ of degree $d$ is a root of $H_{j\bmod d}$. The remainder
is at most $j/2$, and the sum of the degrees of $H_i$ for $0\le i\le j/2$ is
$O_{q,m}(q^{j/2})$. If $j<d<L+j$, raising the equation to the $q^{d-j}$th power gives
\[
 F(\xi,\xi^{q^{d-j}})=0.
\]
The $L-1$ polynomials $F(X,X^{q^u})$, $1\le u<L$, are nonzero by
\eqref{bc:nodepoles}. Their degrees are bounded in terms of $q,m$. This proves
\eqref{bc:mass}.

The same degree sum bounds the contribution of earlier terms with $1\le i\le j/2$,
since a prime of degree at least $L+j$ is prime to $C$ for large $j$. For $j/2<i<j$
put $k=j-i$. A common root $\xi$ gives a zero $Z=\xi^{q^i}$ of
\[
 \operatorname{Res}_T\bigl(F(Z,T),F(Z^{q^k},T)\bigr).
\]
This resultant is nonzero. At infinity the two sets of pole orders lie in the
disjoint intervals $(q^{L-1},q^L)$ and $(q^{k+L-1},q^{k+L})$. Its degree in $Z$ is
at most $bD(1+q^k)$. Frobenius is bijective on $\Abar$, so summing this bound over
$k\le j/2$ gives \eqref{bc:old}.
\end{proof}

\subsection{Iterated resultants and the degree sum}
Put
\begin{equation}\label{bc:kappa}
 a=\log_q D,\qquad a'=\log_q b,\qquad
 \kappa=\frac{3a-a'}{4a^2}.
\end{equation}
Thus $a>a'\ge0$. We first bound the number of roots of $H_j$ of a given degree.

\begin{lemma}\label{bc:iterate}
Let $j\ge1$ and $h>0$. For each integer $d$ with $h<d\le\kappa h^2$, the polynomial
$H_j(X)=F(X^{q^j},X)$ has at most $2q^h$ distinct roots of degree $d$ over $\Fq$.
\end{lemma}
\begin{proof}
Form the successive resultants
\[
 E_1(X,Y)=F(X,Y),\qquad
 E_{k+1}(X,Y)=\operatorname{Res}_Z(F(X,Z),E_k(Z,Y)).
\]
We have
\begin{equation}\label{bc:graphs}
 \begin{gathered}
 \deg_X E_k\le D^k,\qquad \deg_Y E_k\le b^k,\\
 E_k(X^{q^u},X)\,E_k(X,X^{q^u})\ne0
                \qquad(k\ge1,\ u\ge0).
 \end{gathered}
\end{equation}
The degree bounds follow by homogeneity of the resultant in each set of
coefficients. For the last assertion, give $X$ pole order one and extend the
valuation to an algebraic closure. If $x$ has positive pole order $w$, every
nonzero polynomial $a(x)\in\Fp[x]$ has pole order $w\deg a$, so the roots of
$F(x,Y)$ have pole orders $w\omega_i$ by Proposition~\ref{bc:node}. In particular
they are transcendental over $\Fq$. The product formula for the resultant shows
inductively that $E_k(x,Y)$ is nonzero and its roots have pole orders
\[
 w\omega_{i_1}\cdots\omega_{i_k}.
\]
Indeed, up to a nonzero leading coefficient, the next resultant is the product of
$E_k(z,Y)$ over the roots $z$ of $F(x,Z)$. Each $\omega_i$ is an integer greater
than one with a prime divisor different from $p$. Their product is neither a power
of $q$ nor the reciprocal of one. This proves \eqref{bc:graphs}.

For a root $\xi$ of $H_j$, applying Frobenius repeatedly gives
\[
 F(\xi^{q^{(\ell+1)j}},\xi^{q^{\ell j}})=0\qquad(\ell\ge0).
\]
Successive elimination gives $E_k(\xi^{q^{kj}},\xi)=0$.
If $\xi$ has degree $d$ and $v\equiv kj\pmod d$, it follows that
\[
 \begin{cases}
 E_k(\xi^{q^v},\xi)=0, &v\ge0,\\
 E_k(\xi,\xi^{q^{-v}})=0, &v<0,
 \end{cases}
\]
where in the second case we raise the equation to the $q^{-v}$th power. By
\eqref{bc:graphs} the respective degree bounds are $D^kq^v+b^k$ and $D^k+b^kq^{-v}$.

Consider the lattice $\{(k,v)\in\ZZ^2:v\equiv kj\pmod d\}$ of determinant $d$. Take the region
\[
 0\le k\le h/a,\qquad a'k-h\le v\le h-ak
\]
together with its negative. The resulting polygon is convex since $a\ge a'$, and its area is
\[
 2\int_0^{h/a}(2h-(a+a')x)\,dx
       =\frac{3a-a'}{a^2}h^2=4\kappa h^2.
\]
By Minkowski's convex body theorem it contains a nonzero lattice point. At equality
one may dilate the polygon slightly and use discreteness. Since $d>h$, this point
has $k\ne0$. Take $k>0$ by symmetry. For $v\ge0$ we have $ak+v\le h$ and
$a'k\le h$. For $v<0$ we have $ak\le h$ and $a'k-v\le h$. Thus the same nonzero
polynomial of degree at most $2q^h$ vanishes at all roots of degree $d$.
\end{proof}

\begin{theorem}\label{bc:new}
Let $m>0$ be divisible by $q-1$ and put $n_j=q^j(m+1)-1$ for $j\ge1$. With $L,g$ as
in \eqref{bc:indices} suppose $b=M(q^L+g)-1>0$. Let $\cP_j^*(m)$ consist of the new
prime divisors of $\num(BC_{n_j})$ of degree at least $L+j$. With $D=\deg_X F$ as
in \eqref{bc:prim} and $\kappa$ as in \eqref{bc:kappa}, one has uniformly for
$0<\eta<1$
\begin{equation}\label{bc:newsum}
 \sum_{\substack{P\in\cP_j^*(m)\\
        \deg P>\kappa(1-\eta)^2j^2}}\deg P
 = Dq^j+O_{q,m}\bigl(j^2q^{(1-\eta)j}+q^{j/2}\bigr).
\end{equation}
Every prime in the sum occurs to the first power for all sufficiently large $j$. In
particular, for each $0<c<\kappa$ the sum of the degrees of the new prime divisors
of degree greater than $cj^2$ is asymptotic to $Dq^j$.
\end{theorem}
\begin{proof}
Take $h=(1-\eta)j$. The number of elements of degree at most $h$ over $\Fq$ is at
most $\sum_{1\le d\le h}q^d=O_q(q^h)$. For each of the remaining degrees up to
$\kappa h^2$, Lemma~\ref{bc:iterate} gives at most $2q^h$ roots. Removing these
from \eqref{bc:mass} and using \eqref{bc:old} proves \eqref{bc:newsum}. Simplicity
follows from Lemma~\ref{bc:simple}. For the last assertion take
$\eta=1-\sqrt{c/\kappa}$. Then $\kappa h^2=cj^2\ge L+j$ for large $j$. In view of
\eqref{bc:width}, this proves Theorem~\ref{intro:newprimes}(1).
\end{proof}

Thus for every sufficiently large $j$ the numerator of $BC_{n_j}$ has a new simple
prime divisor $P$ with $0<n_j<q^{\deg P}-1$. Taking $\eta=(J+3)\log_q(j)/j$ for
fixed $J>0$ gives relative error $O_{q,m,J}(j^{-J})$ with lower bound
$\kappa j^2-O_{q,m,J}(j\log j)$. For every $q$ there are infinitely many choices of
$m$ with $b>0$. Indeed $m=(q-1)q^u$, $u\ge2$, gives $g=q^u-1$ and $R_a=u-1$ for all
$a$ by \eqref{bc:caps}.

\subsection{Examples over the fields of two and four elements}
\begin{example}\label{bc:binary}
Let $q=2$ and $m=4$. Then $L=3$, $g=3$, $N_*=11$ and $r=b=1$. By \eqref{forward},
\[
 \begin{aligned}
 \mathcal F_4(X,T)&=X^8+X^3+(X^2+X)T,\\
 C(X)&=X^2+X,\qquad
 F(X,T)=T+X^6+X^5+X^4+X^3+X^2 .
 \end{aligned}
\]
Here $D=6$, $\omega_1=6$ and $\kappa=3/(4\log_2 6)$. All the primes in $\cP_j(4)$
are simple since $H'_j=1$ for $j\ge1$ and $C$ splits over $\F_2$. The sets
$\cP_j(4)$ are pairwise disjoint. Indeed, if $P$ of degree $d$ belongs to
$\cP_i(4)$ and $\cP_j(4)$ with $i<j$, then at a root $\xi$ of $P$ the linear
polynomial $F(\xi,T)$ has the two distinct roots $\xi^{2^{d-i}}$ and $\xi^{2^{d-j}}$.

For $j=1$ the index is $9$ and
\[
 H_1=X(X+1)(X^4+X+1)(X^6+X^5+X^3+X^2+1).
\]
The last two factors are irreducible over $\F_2$. Thus the degrees in $\cP_1(4)$
are $4$ and $6$. For general $j$ the degree sum above $cj^2$ for $BC_{5\cdot2^j-1}$
is asymptotic to $6\cdot2^j$ whenever $0<c<3/(4\log_2 6)$.
\end{example}

\begin{example}\label{bc:342}
Take $q=4$ and $m=342=4^5-682$. Then $n_j=343\cdot4^j-1$,
$L=5$, $g=681$, $N_*=1705$, $r=2$ and $b=1$.
To compute \eqref{bc:extra}, write
\[
 e_i=[Y^i](1+XY)(1+TY)\prod_{h=1}^4(1+X^{2\cdot4^h}Y^2).
\]
By the reversed matrix \eqref{reverse},
\[
 \mathcal F_{342}(X,T)=(X^{1024}+e_7)(X^{1024}+e_4)+(1+e_3)e_8
                       =U_0(X)+TU_1(X).
\]
For an explicit calculation put $a_i=[Y^{2i}]\prod_{h=1}^4
(1+X^{2\cdot4^h}Y^2)$, with $a_{-1}=0$. Then $e_{2i}=a_i+XTa_{i-1}$ and
$e_{2i+1}=(X+T)a_i$. The two terms in $T^2$ cancel. Expansion
and the Euclidean algorithm over $\F_2$ give
\begin{align*}
 \deg U_0&=2048,\qquad \deg U_1=1696,\\
 C(X)&=\gcd(U_0,U_1)=(X^4+X)^{128}(X^{16}+X)^{33}(X^{64}+X)^8.
\end{align*}
It follows that $\deg C=512+528+512=1552$ and $D(342)=496$.
For $0<c<3/(4\log_4 496)$ Theorem~\ref{bc:new} gives
\[
 \sum_{\substack{P\ \mathrm{new\ at}\ j\\\deg P>cj^2}}\deg P
 \sim 496\cdot4^j.
\]
In fact every prime of $\cP_j(342)$ is simple for every $j\ge1$.
Every irreducible factor of $C$ has degree at most three. For
$P\in\cP_j(342)$ with root $\xi$, since $\deg P\ge5+j$ we have
$C(\xi)\ne0$, so $H_j(\xi)=0$. By the choice of $C$, the polynomial
$F(\xi^{4^j},T)$ is nonzero of degree at most one and vanishes at
$T=\xi$. Its linear coefficient is therefore nonzero and equals
$H'_j(\xi)$. The sets $\cP_j(342)$ are pairwise disjoint:
membership at $i<j$ would give two roots $\xi^{4^{d-i}}$ and
$\xi^{4^{d-j}}$ of $F(\xi,T)$, distinct since $d=\deg P\ge5+j$.
In contrast, fixing the complement $682$ gave the six primes in
Example~\ref{sixprimes}.
\end{example}

\section{Prime divisors for sparse complements}\label{bc:sparsesection}

\subsection{The upper bound for sparse complements}
For $d\ge2$ let $\I_d$ be the set of monic irreducible polynomials in $A$ of degree
$d$. For $1<N<q^d$ with $N\equiv1\pmod{q-1}$ put
\[
 \mathcal T_d(N)=
 \{P\in\I_d:P\mid\num(BC_{q^d-N})\},
 \qquad t(N)=\#\{h:b_h\ne0\}.
\]
Here the $b_h$ are the digits in \eqref{digits}. For an integer $t\ge1$ write
\[
 \mathcal U_t(d)=\bigcup_{\substack{1<N<q^d\\ N\equiv1\pmod{q-1}\\ t(N)\le t}}\mathcal T_d(N),
 \qquad \pi(d)=\min\{\ell:\ell\text{ prime},\ \ell\mid d\}.
\]
For characters of fixed type $s>1$ and fixed $a\in A_+$,
\cite[Proposition~9.6]{APT} gives the vanishing of $a$-torsion
for almost all characters, in the sense of a Zariski open condition.
Here the annihilator we test is the prime conductor itself, and the
restriction on the exponent concerns the number of occupied digit
positions. We first give the bound with its dependence on $t$.

\begin{theorem}\label{bc:sparse}
Fix $q=p^f$ and let $d$ vary with $\pi(d)\to\infty$. For every fixed integer $t\ge1$ one has
\begin{equation}\label{bc:fixedt}
 d\,|\mathcal U_t(d)|
 \le q^{(1-1/f)d+O_{q,t}(d\,\pi(d)^{-1/(t+1)})}.
\end{equation}
More generally, if $t=t(d)=o(\log\pi(d))$, then
\begin{equation}\label{bc:growingt}
 d\,|\mathcal U_t(d)|\le q^{(1-1/f)d+o(d)}.
\end{equation}
\end{theorem}

The estimate \eqref{bc:growingt} covers all complements with $0\le r\le r_0(d)$
when $r_0(d)=o(\log\pi(d))$, since $t(N)\le q+(q-1)r$. For $f=1$ the right hand
side of \eqref{bc:growingt} is $q^{o(d)}$. Since $d\,|\I_d|=q^d+O_q(q^{d/2})$, the
proportion of primes in $\I_d$ dividing at least one of these numerators is at most
$q^{-d/f+o(d)}$.

\begin{remark}
Even over a prime field, the subexponential bound for fixed $t$ in
Theorem~\ref{bc:sparse} can fail along sequences for which $\pi(d)$ is bounded.
For $q=2$, an odd prime $n$, $d=2n$ and $N=2^n+3$,
we have $t(N)=3$, $s=3$ and $r=1$. By \eqref{reverse},
\[
 B_N(X,X)=X+X^3+X^{2^n+1}+X^{2^n+2}=X(X+1)(X^{2^n}+X+1).
\]
Every root of $X^{2^n}+X+1$ satisfies $X^{2^{2n}}=X$, so all $2^n$ roots are
simple and lie in $\F_{2^{2n}}$. None belongs to $\F_{2^n}$ and exactly two
belong to $\F_4$, leaving $2^n-2$ roots of degree $d$. Lemma~\ref{bc:bridge}
therefore gives $d\,|\mathcal U_3(d)|\ge d\,|\mathcal T_d(2^n+3)|=2^{d/2}-2$.
\end{remark}

By Lemma~\ref{bc:bridge}, $\mathcal T_d(N)$ is empty if $\ell_q(N)=1$ or $q$. For
$r\ge1$, \eqref{bc:diag} gives
\[
 d\,|\mathcal T_d(N)|=
 \#\{\alpha\in\F_{q^d}:\lbrack\Fq(\alpha):\Fq\rbrack=d,\ B_N(\alpha,\alpha)=0\}.
\]

\subsection*{Initial forms and the number of points}
Work over $\Abar$. For positive weights on the variables $u_1,\ldots,u_K$, the
initial form of a polynomial is the sum of its terms of least weight.

\begin{lemma}\label{bc:dimension}
Let $y$ be a common zero of a family of polynomials in $K$ variables. Suppose that
after translation by $y$, for one choice of positive weights, $c$ of the
polynomials have nonzero initial forms in pairwise disjoint sets of variables. Then
every irreducible component of the common zero set through $y$ has codimension at
least $c$.
\end{lemma}
\begin{proof}
Translate $y$ to the origin and consider the monomials occurring in the $c$ given
polynomials. We may take the weights $w_i$ to be positive integers. Indeed the
equalities between the weights of these monomials define a rational linear
subspace, and we may approximate within it by rational weights preserving the
finitely many strict inequalities and clear denominators.

Let $V$ be a component through zero. In $\mathbb A^1\times\mathbb A^K$ take the closure of
\[
 \{(z,u):z\ne0,\ (z^{w_1}u_1,\ldots,z^{w_K}u_K)\in V\}.
\]
It is irreducible of dimension $\dim V+1$ and contains $(0,0)$. By the principal
ideal theorem its fibre at $z=0$ has dimension at least $\dim V$. For each of these
$c$ equations substitute $z^{w_i}u_i$ for $u_i$ and divide by the least power of
$z$ occurring. The resulting polynomial vanishes on the closure and restricts to
the initial form at $z=0$. Together these $c$ initial forms cut out a product of
hypersurfaces in disjoint sets of variables, with the remaining coordinates free.
Its dimension is $K-c$. Thus $\dim V\le K-c$.
\end{proof}

\begin{lemma}\label{bc:bezout}
Let $V,W\subset\mathbb A^K$ each be defined by $K$ polynomials of degrees at most
$D_0$ and $D_1$, respectively, where $D_0,D_1\ge1$. Suppose $W$ is finite. For
$0\le c\le K$ the number of points $y\in V\cap W$ for which every irreducible
component of $V$ through $y$ has codimension at least $c$ is at most
\[
 \sum_{j=c}^K\binom{K}{j}\binom{K}{K-j}D_0^jD_1^{K-j}
       \le 4^K D_0^K D_1^{K-c}.
\]
\end{lemma}
\begin{proof}
Intersect successively with the equations of $V$. A component contained in the next
hypersurface passes to the next step with its degree unchanged. Otherwise the
dimension drops by one on each component of the intersection, and the sum of their
degrees is at most the old degree times $D_0$, by B\'ezout applied to the
projective closures. A component of codimension $j$ requires $j$ proper
intersections. Their positions can be chosen in $\binom Kj$ ways, giving a total
degree at most $\binom KjD_0^j$. Only $j\ge c$ can contribute to the indicated
points. On each such component the equations of $W$ require $K-j$ proper
intersections to reach a point. The same argument gives the second binomial factor
and $D_1^{K-j}$.
\end{proof}

\subsection*{Grouping the Frobenius powers}
\begin{proposition}\label{bc:one}
Let $1<N<q^d$ with $N\equiv1\pmod{q-1}$. Let $t,B$ be integers with $t(N)\le t$,
$B\ge8$ and $B^t\le d/8$. Then there is an integer $1\le K\le B^t$ such that, with
$g_K=\gcd(K,fd)$,
\begin{equation}\label{bc:single}
 d\,|\mathcal T_d(N)|\le
 q^{(1-1/g_K)d+4d/B+O_q(K\log(t+2))}.
\end{equation}
\end{proposition}
\begin{proof}
By Lemma~\ref{bc:bridge} we may suppose $r\ge1$. Put $I=\{i:b_i\ne0\}\cup\{0\}$. In
the matrix of Proposition~\ref{mat}, replace each $X^{q^i}$ by $X_i$ and $Z$ by
$X_0$. Denote the determinant by $V((X_i)_{i\in I})$. Its coefficients belong to
$\Fp$ and
\[
 \deg V\le D_V:=1+(q-1)t^2+t
\]
since $s\le(q-1)t$ and $r\le t$. We have $V((X^{q^i})_{i\in I})=B_N(X,X)$.

\emph{The grouped polynomial.}
Partition the unit cube of dimension $|I|-1$ into boxes of side $1/B$. Two of the
$B^t+1$ multiples, starting at zero, of $(i/d)_{i\in I\setminus\{0\}}$ modulo one
lie in the same box. Subtracting, we obtain integers $1\le K\le B^t$ and
$0\le a_i\le K$, with $a_0=0$, such that
\[
 |i-a_iL_K|\le L_K/B,\qquad L_K=d/K.
\]
Put $l_a=\lfloor aL_K\rfloor$, $\theta_a=aL_K-l_a$ and $h=\lceil L_K/B\rceil+2$.
Then $l_{a+K}=l_a+d$ and $\theta_{a+K}=\theta_a$. With $Y_{a+K}=Y_a$ set
\begin{equation}\label{bc:phi}
 \Phi(\mathbf Y)=
 V\bigl((Y_{a_i}^{\,q^{h+i-l_{a_i}}})_{i\in I}\bigr).
\end{equation}
The exponents $h+i-l_{a_i}$ of $q$ lie between $2$ and $2L_K/B+4$. Hence $\deg\Phi\le D_0:=D_Vq^{2L_K/B+4}$.

Let $\sigma$ move the digit at $i$ to $i+1$ modulo $d$. We claim that
\begin{equation}\label{bc:rotation}
 \Phi\bigl((X^{q^{l_a}})_{0\le a<K}\bigr)
           =B_{\sigma^h N}(X,X^{q^h})\ne0 .
\end{equation}
For $a_i<K$ one has $h+i\le d-L_K+2L_K/B+3<d$ since $B,L_K\ge8$. For $a_i=K$ the
input is $Y_0$ and $2\le h+i-d<d$. Thus the first $s$ arguments of $\cB_s$ are
precisely the powers corresponding to $\sigma^h N$ and the last is $X^{q^h}$. The
rotated index has the same digit sum. Apply Theorem~\ref{orbit} with
$\theta=X^{q^h}$ and exponent $-fh$.

\emph{Hasse derivatives.}
Let $\alpha$ of degree $d$ satisfy $B_N(\alpha,\alpha)=0$ and put $y_a=\alpha^{q^{l_a}}$. Then $\Phi(y)=B_N(\alpha,\alpha)^{q^h}=0$. For a multi-index $\boldsymbol\nu\in\ZZ_{\ge0}^K$ write
\[
 \partial^{[\boldsymbol\nu]}\Phi(\mathbf Y)
        =\lbrack\uu^{\boldsymbol\nu}\rbrack\Phi(\mathbf Y+\uu).
\]
Among the nonzero polynomials $\Psi=\partial^{[\boldsymbol\nu]}\Phi$ vanishing at
$y$ choose one with $|\boldsymbol\nu|$ maximal. This is possible by
\eqref{bc:rotation}. There are at most $(1+D_0)^K$ choices.

For each variable occurring in $\Psi$ let $p^{e_a}$ be the largest power of $p$
dividing all its exponents. By Lucas' congruence \cite{Lucas}, a monomial
$\mathbf Y^{\mathbf m}$ of $\Phi$ contributes to $\Psi$ only if
$\nu_a\preceq_p m_a$ for every $a$. Since every exponent of $Y_a$ in \eqref{bc:phi}
is divisible by $q^2$, we have $q^2\mid m_a-\nu_a$, and hence $e_a\ge 2f$. The
derivative $\partial_{Y_a}^{[p^{e_a}]}\Psi$ is nonzero as a polynomial, since some
exponent has valuation $e_a$ and distinct monomials stay distinct. By the
composition rule it equals
\[
 \binom{\nu_a+p^{e_a}}{p^{e_a}}\,
        \partial^{[\boldsymbol\nu+p^{e_a}\mathbf e_a]}\Phi,
\]
where $\mathbf e_a$ is the coordinate vector. Thus the scalar is nonzero and
maximality gives a nonzero value at $y$. It follows that $\Psi(y+\uu)$ is a
polynomial in the $u_a^{p^{e_a}}$, with zero constant term and a nonzero linear
term in each of these powers.

\emph{The translated equations.}
For $0\le\ell<K$ put
\[
 \delta_{\ell a}=l_\ell+l_a-l_{\ell+a}\in\{0,-1\}.
\]
In $\Psi$ replace $Y_a$ by $Y_{a+\ell}^{q^{\delta_{\ell a}}}$ to obtain
$\Psi_\ell$. When $\delta_{\ell a}=-1$ this divides the exponents of that variable
by $q$, so $\Psi_\ell$ is a polynomial of degree at most $D_0$. Since
$y_{a+\ell}^{q^{\delta_{\ell a}}}=y_a^{q^{l_\ell}}$ and the coefficients lie in
$\Fp$, we have $\Psi_\ell(y)=\Psi(y)^{q^{l_\ell}}=0$.

Give $u_a$ weight $q^{-\theta_a}$. In $\Psi_\ell(y+\uu)$ the term coming from
$u_a^{p^{e_a}}$ has nonzero coefficient and the logarithm to base $q$ of its weight is
\[
 e_a/f+\delta_{\ell a}-\theta_{a+\ell}
              =e_a/f-\theta_a-\theta_\ell .
\]
Indeed the coefficient is the $q^{l_\ell}$th power of the corresponding translated
coefficient of $\Psi$. All terms of higher degree in these powers have weight
greater than the least of these weights. Let $S$ be the nonempty set of indices
minimizing $e_a/f-\theta_a$. The initial forms have supports in the translates
$\ell+S$ in $\ZZ/K\ZZ$. A tie between $a$ and $a'$ gives
\[
 K\mid fd(a-a').
\]
Thus $S$ is contained in one coset of the subgroup of order $g_K=\gcd(K,fd)$.
Taking $\ell$ in a set of representatives modulo this subgroup gives $K/g_K$
initial forms in disjoint sets of variables. Lemma~\ref{bc:dimension} gives
codimension at least $K/g_K$ for every component through $y$ of the common zero set
of the $\Psi_\ell$.

\emph{Counting the points.}
The $K$ equations
\[
 Y_{\ell+1}=Y_\ell^{q^{l_{\ell+1}-l_\ell}}\qquad(0\le\ell<K)
\]
have degrees at most $D_1=q^{L_K+1}$. They imply $Y_0^{q^d}=Y_0$ since $Y_K=Y_0$
and $l_K=d$, and determine all the other coordinates. Lemma~\ref{bc:bezout} applies
to these equations and the $\Psi_\ell$. Each point under consideration has
$y_0=\alpha$. Summing over the choices of $\Psi$ gives
\[
 \begin{aligned}
 d\,|\mathcal T_d(N)|
 &\le(1+D_0)^K 4^K D_0^K D_1^{K-K/g_K}\\
 &\le q^{(1-1/g_K)d+4d/B+O_q(K\log(t+2))},
 \end{aligned}
\]
since $KL_K=d$ and $\log D_V=O_q(\log(t+2))$.
\end{proof}

\begin{proof}[Proof of Theorem~\ref{bc:sparse}]
There are at most $(1+dq)^t$ choices for $N$, including all rotations. If
$B^t<\pi(d)$, then $(K,d)=1$ in Proposition~\ref{bc:one}, so $g_K=\gcd(K,f)\le f$.
For fixed $t$ take $B=\lfloor\pi(d)^{1/(t+1)}\rfloor$. For all sufficiently large
$\pi(d)$ we have $B\ge8$ and $B^t\le d/8$. Both $d/B$ and $B^t$ are
$O_t(d\,\pi(d)^{-1/(t+1)})$. Since $d\,\pi(d)^{-1/(t+1)}\ge\sqrt d$, the factor
$(1+dq)^t$ is absorbed in the error term on summing \eqref{bc:single}. This gives
\eqref{bc:fixedt}.

For $t=o(\log\pi(d))$ take
\[
 B=\lfloor\pi(d)^{1/(2(t+1))}\rfloor.
\]
Then $B\to\infty$ and $K\le B^t\le\sqrt{\pi(d)}$. Thus
\[
 d/B+K\log(t+2)+t\log(1+dq)=o(d).
\]
This proves \eqref{bc:growingt}.
\end{proof}

\subsection{Sharpness over \texorpdfstring{$\F_4$}{F4}}\label{bc:foursection}
For $u=2^a$, $a\ge1$, put
\[
 \operatorname{Kl}(u)=
 \sum_{x\in\F_u^\times}(-1)^{\Tr_{\F_u/\F_2}(x+x^{-1})}.
\]
Write $\mu$ for the M\"obius function. We compute three of the sets $\mathcal T_d(N)$ explicitly.

\begin{theorem}\label{bc:four}
Let $q=4$, $d=2k+1\ge5$ and $Q=4^d$. Put
\begin{equation}\label{bc:three}
 \begin{aligned}
 N^{(1)}&=1+2\cdot4^{k-1}+3\cdot4^k+4^{d-1},\\
 N^{(2)}&=3+4+2\cdot4^k+4^{k+1},\\
 N^{(3)}&=3\cdot4^{k-1}+4^k+2\cdot4^{d-2}+4^{d-1}.
 \end{aligned}
\end{equation}
Each $N^{(i)}$ has four nonzero base-$4$ digits and $r=1$. The sets
\[
 \mathcal T_i=\mathcal T_d(N^{(i)})=
 \{P\in\I_d:P\mid\num(BC_{Q-N^{(i)}})\}
 \qquad(1\le i\le3)
\]
are pairwise disjoint and
\begin{equation}\label{bc:counts}
 \begin{aligned}
 d|\mathcal T_1|&=4\sum_{j\mid d}\mu(d/j)2^j,\\
 d|\mathcal T_2|=d|\mathcal T_3|
   &=\sum_{j\mid d}\mu(d/j)\bigl(2^j+1-3\operatorname{Kl}(2^j)\bigr).
 \end{aligned}
\end{equation}
For $P\in\mathcal T_i$,
\begin{equation}\label{bc:values}
 v_P(BC_{Q-N^{(i)}})=
 \begin{cases}1,&i=1,2,\\4^{k-1},&i=3,\end{cases}
 \qquad \ord_P B_{N^{(i)}}(X,X)=1 .
\end{equation}
In particular
\[
 d\,|\mathcal T_1\cup\mathcal T_2\cup\mathcal T_3|
            =6\cdot2^d+O(2^{d/2}).
\]
\end{theorem}

\begin{proof}
Put $u=2^d$, so $Q=u^2$. For $x\in\F_Q$ write
\[
 \overline x=x^u,\quad \mathcal N(x)=x\overline x,\quad
 U(x)=x^2+\overline x,\quad H=\{x\in\F_Q:\mathcal N(x)=1\}.
\]
Since $d$ is odd, $\overline a=a^2$ for $a\in\F_4$. The additive map $U$ has kernel
$\F_4$, since $x^2=\overline x$ implies $x^4=x$. Its image is
$\ker\Tr_{\F_Q/\F_4}$, as the two terms have the same trace and the cardinalities
agree.

\emph{Equations and disjointness.}
Each digit sum in \eqref{bc:three} is seven, so $r=1$. Write
$b_h=\epsilon_h+2\epsilon'_h$ with $\epsilon_h,\epsilon'_h\in\{0,1\}$. Let
$x_1,x_2,x_3$ be the three powers $X^{4^h}$ with $\epsilon_h=1$ and $y_1,y_2$ the
two powers $X^{2\cdot4^h}$ with $\epsilon'_h=1$. By \eqref{reverse} the polynomial
is $Z+e_4$, where $e_4$ is the coefficient of $z^4$ in
\[
 (1+x_1z)(1+x_2z)(1+x_3z)(1+y_1z^2)(1+y_2z^2).
\]
Thus it is
\[
 J(Z;x_1,x_2,x_3;y_1,y_2)=Z+y_1y_2+(y_1+y_2)(x_1x_2+x_2x_3+x_3x_1).
\]
For $T\in\F_Q$ put $V=\overline T$, $W=T^2+V$ and $W'=\overline W=V^2+T$. Substitution gives
\begin{equation}\label{bc:identities}
 \begin{aligned}
 J(T^4;T^4,T,V^2;V,V^4)
   &=W'\prod_{a\in\F_4}\bigl(1+(T+a)(V+a^2)\bigr),\\
 J(T;T,T^4,V^2;V,T^2)
   &=(T^4+T)(1+WW'),\\
 J(T^8;V,T^2,V^4;T,V^2)
   &=W\bigl(W^3+(W')^3+WW'\bigr).
 \end{aligned}
\end{equation}
For the first identity the factor at $a=0$ is $1+TV$. For $a\ne0$ use $a^3=1$ and
multiply $TV+aV+a^2T$ over the three cube roots of unity. The other two identities
follow by expansion.

At a root $\alpha$ of $P$ take respectively $T^4=\alpha$, $T=\alpha$ and
$T^8=\alpha$. These substitutions give the arguments corresponding to
\eqref{bc:three}, using $T^{4^d}=T$. For instance in the third line the power at
$k-1$ is $T^{8\cdot4^{k-1}}=V$ and its square is $V^2$. An element of degree $d$
has $WW'(T^4+T)\ne0$. All three conditions below are preserved by squaring, which
commutes with $U$ and permutes $\F_4$. Hence by \eqref{bc:diag} the tests for the
respective sets are, with $W=U(\alpha)$,
\begin{equation}\label{bc:tests}
 \begin{aligned}
 \textup{(i)}\ &\mathcal N(\alpha+a)=1\quad\text{for some }a\in\F_4,\\
 \textup{(ii)}\ &\mathcal N(W)=1,\\
 \textup{(iii)}\ &W\ne0,\qquad W^3+\overline W^{\,3}=\mathcal N(W).
 \end{aligned}
\end{equation}

In (i) put $x=\alpha+a$. Then $W=x^2+x^{-1}$ and
\[
 \mathcal N(W)=z:=x^3+x^{-3},\qquad
 W^3+\overline W^{\,3}=z^2.
\]
Either (ii) or (iii) gives $z=1$ since $W\ne0$. Thus $x^9=1$ and
$\alpha\in\F_{4^3}$, which is impossible for an element of degree $d\ge5$. If two
distinct translates in (i) have norm one, division by the difference of the
translates gives $\mathcal N(y)=\mathcal N(y+1)=1$. Hence $y^2+y+1=0$ and
$\alpha\in\F_4$.

If (ii) and (iii) hold, then $W^3+W^{-3}=1$ and $W$ has order nine. Thus $3\mid d$
and $W\in\F_{4^3}$. Its trace to $\F_4$ in this subfield is
\[
 W+W^4+W^{16}=W(1+W^3+W^6)=0 .
\]
On $\F_{4^3}$ conjugation restricts to $x\mapsto x^{2^3}$. The image description of
$U$ in this subfield gives a preimage there, and all preimages differ by elements
of $\F_4$. This again forces $\alpha\in\F_{4^3}$.

\emph{Counting the points.}
We first count solutions of \eqref{bc:tests} in $\F_Q$ without a degree
restriction. The group $H$ has order $u+1$. In (i) there are $4(u+1)$ pairs
$(\alpha,a)$. Each element of $\F_4$ is counted three times and there are no other
repetitions. This gives $4u-4$ solutions.

Put $\chi(v)=(-1)^{\Tr_{\F_u/\F_2}(v)}$. For each $w\in\F_Q$ the number of preimages under $U$ is
\[
 \sum_{a\in\F_4}(-1)^{\Tr_{\F_Q/\F_2}(aw)} .
\]
Both sets of nonzero $w$ in (ii) and (iii) are stable under multiplication by
$\F_4^\times$. Thus for either set $S$ the required count is
\begin{equation}\label{bc:trace}
 |S|+3\sum_{w\in S}\chi(w+\overline w).
\end{equation}
In (ii) take $S=H$. The map $w\mapsto v=w+w^{-1}$ on $H$ has one preimage at zero
and $1-\chi(1/v)$ preimages for $v\in\F_u^\times$. Indeed $w=vz$ gives
$z^2+z=1/v^2$. For $v\ne0$ the two roots give conjugate elements of norm one
precisely when the quadratic is irreducible over $\F_u$, or $\chi(1/v)=-1$.
Consequently
\[
 \sum_{w\in H}\chi(w+w^{-1})
    =1+\sum_{v\in\F_u^\times}(1-\chi(1/v))\chi(v)
    =-\operatorname{Kl}(u).
\]

For (iii) put $\tau=w/\overline w$. Substitution in
$w^3+\overline w^{\,3}=w\overline w$ gives the bijection
\[
 \tau\in H\setminus\F_4^\times\longmapsto w=\frac{\tau^2}{1+\tau^3}.
\]
Indeed $\overline w=\tau/(1+\tau^3)$ and the ratio recovers $\tau$. Here $|S|=u-2$
and $w+\overline w=1/(1+v)$ with $v=\tau+\tau^{-1}$. The excluded values of $v$ are
$0,1$. By the same fibre count,
\[
 \sum_{w\in S}\chi(w+\overline w)
 =\sum_{v\in\F_u\setminus\{0,1\}}
      \bigl(1-\chi(1/v)\bigr)\chi\bigl(1/(1+v)\bigr).
\]
The sum of $\chi(1/(1+v))$ on this domain is zero since $\chi(1)=-1$. The change of
variable $x=v/(1+v)$ permutes the domain and gives $1/v+1/(1+v)=x+x^{-1}$. Thus the
last display is $1-\operatorname{Kl}(u)$. By \eqref{bc:trace} the counts for (ii)
and (iii) are both $u+1-3\operatorname{Kl}(u)$.

For every $j\mid d$ the ratio $d/j$ is odd. On $\F_{4^j}$ the map
$x\mapsto\overline x$ is therefore $x\mapsto x^{2^j}$. The three tests restrict to
the same tests with $d$ replaced by $j$. M\"obius inversion and division by the
orbit length $d$ give \eqref{bc:counts}.

The nonsingular cubic $y^2+xy=x^3+x$ has $u+1+\operatorname{Kl}(u)$ points over
$\F_u$. For $x\ne0$ put $z=y/x$. Dividing by $x^2$ gives $z^2+z=x+x^{-1}$, with
$1+\chi(x+x^{-1})$ solutions. There is one point at $x=0$ and one at infinity.
Hasse's bound gives $|\operatorname{Kl}(u)|\le2\sqrt u$. Since each proper divisor
of $d$ is at most $d/3$, their total contribution to \eqref{bc:counts} is
$O(2^{d/3})$. This gives the asserted size of the union.

\emph{Local orders and class-module lengths.}
Return to the specialization $B_{N^{(i)}}(X,Z)$ and put $X=\alpha+z$. We use
\eqref{bc:identities} to evaluate the variables $x_j,y_j$ at $z=0$. For $i=1,2$ the
only one varying to first order is $x_1=X$. Its coefficient in $J$ is
$(y_1+y_2)(x_2+x_3)$. In the first line take $x=T+a$ with $\mathcal N(x)=1$. The
coefficient is
\[
 (V+V^4)(T+V^2)=(x^{-1}+x^{-4})(x+x^{-2})=1+x^{-6}.
\]
It is neither zero nor one, since $x^6=1$ would give $x\in\F_4$. In the second line
it is $(V+T^2)(T^4+V^2)=W^3$. This too is neither zero nor one, since $W\ne0$ has
trace zero to $\F_4$ and $d$ is odd. Substituting $Z=X^Q$ contributes no linear
term, whereas $Z=X$ adds one.

In the third line the first varying term is $x_1=X^{4^{k-1}}$ and its coefficient
is $(T+V^2)(T^2+V^4)=(\overline{U(T)})^3\ne0$. The change in $Z$ is $z^Q$ for
$Z=X^Q$ and $z$ for $Z=X$. Lemma~\ref{bc:bridge} proves \eqref{bc:values}.
\end{proof}

For $P\in\mathcal T_i$ the local module
$H_{P,\vartheta_P^{N^{(i)}}}$ has length one by
Proposition~\ref{local-length}, since all three polynomials are
linear in $Z$. Thus the three Bernoulli--Carlitz orders in
\eqref{bc:values} are $(1,1,4^{k-1})$, whereas the corresponding
lengths are $(1,1,1)$.
The order $4^{k-1}$ in the third case of \eqref{bc:values} comes from the index. Indeed
\[
 v_2(Q-N^{(3)})=2(k-1),\qquad \mathfrak b_{2n}=\mathfrak b_n^2\quad(n\ge0).
\]
The first equality follows from \eqref{bc:three}. For the second use \eqref{genBC}
in characteristic two and take the even part of
\[
 \frac{z}{e_C(z)}=\frac{e_C(z)}z\left(\frac z{e_C(z)}\right)^2.
\]
The nonconstant terms of $e_C(z)/z$ have odd degree. For $P\in\mathcal T_3$ the
factorials are $P$-units, so the order at the odd index $(Q-N^{(3)})/4^{k-1}$ is one.

Since $t(N^{(i)})=4$, Theorems~\ref{bc:sparse} and \ref{bc:four} give
\[
 \lim_{\substack{d\to\infty\\ d\ \mathrm{prime}}}
       \frac{\log_4\bigl(d\,|\mathcal U_4(d)|\bigr)}{d}=\frac12.
\]
This proves Theorem~\ref{intro:sparse}.

\begin{example}\label{bc:seven}
Write $K_j=\operatorname{Kl}(2^j)$ for $j\ge1$. The cubic in the proof has four
points over $\F_2$, so its Frobenius $\varphi$ satisfies $\varphi^2+\varphi+2=0$.
With $K_0=-2$, taking traces and using $K_j=-\Tr(\varphi^j)$ gives
\[
 K_0=-2,\qquad K_1=1,\qquad K_{j+2}=-K_{j+1}-2K_j.
\]
For $d=7$ the complements are $4321$, $391$ and $6256$. Since $K_7=-13$, \eqref{bc:counts} gives
\[
 |\mathcal T_1|=72,\qquad |\mathcal T_2|=|\mathcal T_3|=24.
\]
The orders of the corresponding Bernoulli--Carlitz numbers are $1,1,16$,
respectively, and in all three cases $\ord_P B_{N^{(i)}}(X,X)=1$.

For $d=9$ the proper subfield contributing to \eqref{bc:counts} is $\F_{4^3}$. As
$K_9=K_3=-5$, we obtain
\[
 |\mathcal T_1|=\frac{4(2^9-2^3)}9=224,\qquad
 |\mathcal T_2|=|\mathcal T_3|=\frac{2^9-2^3}9=56 .
\]
\end{example}

\appendix
\section{Principal subresultants of Frobenius graphs}\label{psc}
\subsection*{Interleaving two slope lists}
We extend \eqref{degreeeval} to several graphs. In this calculation
the finite orders and the degrees can be treated independently.
We begin over an arbitrary field with a real-valued valuation.
For monic polynomials $F,H$ of degrees $r,e$, respectively, let
$0\le t\le\min(r,e)$, $k=r-t$ and $l=e-t$. Write
\[
 F=\sum_{a=0}^r f_a Z^{r-a},\qquad H=\sum_{b=0}^e h_b Z^{e-b}.
\]
Use zero coefficients outside the displayed ranges. Define $S_t(F,H)$ as the determinant of the rows
\[
 Z^{l-1}F,\ldots,F,\quad Z^{k-1}H,\ldots,H
\]
in descending columns $Z^{r+e-t-1},\ldots,Z^t$. A block with zero rows is omitted.
This fixes the sign of the principal subresultant; the empty determinant is one.

\begin{lemma}[(Interleaving of two slope lists)]\label{shuffle}
Suppose the coefficients are nonzero in a field with additive real valuation $v$.
Assume that the differences
\[
 \alpha_i=v(f_i)-v(f_{i-1}),\qquad \beta_j=v(h_j)-v(h_{j-1})
\]
are strictly increasing in each list and that the first $k$ members of the first
list and the first $l$ members of the second list are disjoint. Then a unique
permutation minimizes the valuation in $S_t(F,H)$ and
\begin{equation}\label{pairmin}
 v(S_t(F,H))=\sum_{i=1}^k\sum_{j=1}^l\min(\alpha_i,\beta_j).
\end{equation}
The permutation is obtained by merging the $\alpha_i$ and $\beta_j$ in increasing
order, writing an $H$-row for each $\alpha_i$ and an $F$-row for each $\beta_j$,
preserving order within either block.
\end{lemma}
\begin{proof}
Index the columns from zero. Within the first block, row $a$ (also starting from
zero) has entry $f_{c-a}$ in column $c$. If rows $a<a'$ are assigned columns $c>c'$
in a nonzero product, then the indices $c-a,c'-a'$ are the two extremes.
Interchanging the columns gives two indices strictly between them with the same
sum. These are feasible and strictly lower the sum of valuations: strict increase
of successive differences makes the sum strictly smaller after any such inward
move. The same argument applies to the second block. A minimum must therefore
preserve the order in each block.

Such an assignment is a word of $l$ letters $F$ and $k$ letters $H$ read from left
to right across the columns. All words are feasible: the $j$th $F$-row takes $f_a$
where $a$ is the number of earlier $H$-rows, and the $i$th $H$-row takes $h_b$
where $b$ is the number of earlier $F$-rows. In particular $a\le k\le r$,
$b\le l\le e$. By telescoping and monicity, the pair comprising the $i$th $H$ and
the $j$th $F$ contributes $\alpha_i$ if $H$ is first and $\beta_j$ otherwise. The
indicated merge realizes $\min(\alpha_i,\beta_j)$ for every pair at once. Since the two
truncated lists do not meet, these comparisons determine the word. No other product
attains this minimum valuation. This includes the triangular cases $kl=0$.
\end{proof}

\begin{remark}
Over a Laurent series field with a fixed uniformizer, the argument gives the
initial coefficient as well: multiply the initial coefficients at the selected
positions and use the sign of the shuffle.
Disjointness is needed for this conclusion; for example, if $F=H=Z-X$ the resultant
is zero although both coefficient lists have finite valuations.
\end{remark}

\subsection*{Exact orders and residual degrees}
\begin{lemma}\label{psctranslation}
The principal subresultant $S_t(F,H)$ is invariant under simultaneous
translation of the variable $Z$ in both polynomials.
\end{lemma}
\begin{proof}
Up to transposition the determinant represents the linear map
\[
 (P,Q_1)\longmapsto PF+Q_1H\pmod{K[Z]_{<t}}
\]
from $K[Z]_{<l}\oplus K[Z]_{<k}$ into $K[Z]_{<r+e-t}/K[Z]_{<t}$ over the
coefficient field $K$, where $K[Z]_{<n}$ denotes the space of polynomials of degree
less than $n$. Translation preserves all these spaces and has unitriangular
matrices on them and on the quotient. Translating the two inputs and the output
intertwines the original map with that for the translated pair. The determinants agree.
\end{proof}

Fix distinct nonnegative integers $a_1,\ldots,a_e$ with $e\ge1$, write
$\mu_1>\cdots>\mu_e$ for the powers $p^{a_j}$ in decreasing order, and put
\[
 \Phi=\prod_{j=1}^e(Z-X^{\mu_j}),\qquad d=\gcd(f,a_1,\ldots,a_e),\qquad Q=p^d.
\]
\begin{theorem}\label{pscthm}
For every $0\le t\le\min(e,r)$, set $S_t=S_t(B_N,\Phi)$, $k=r-t$, $l=e-t$. Then $S_t\ne0$ and $S_t\in\Fp[X^Q-X]$. For every $c\in\mathbb F_Q$ one has
\begin{equation}\label{pscord}
 \ord_{X-c}S_t=\sum_{i=1}^k\sum_{j=1}^l\min(\rho_i,\mu_{e+1-j}),
\end{equation}
and the degree is
\begin{equation}\label{pscdeg}
 \deg_X S_t=\sum_{i=1}^k\sum_{j=1}^l\max(\lambda_i,\mu_j).
\end{equation}
\end{theorem}
\begin{proof}
The elementary symmetric coefficient of index $j$ in $\Phi$ has a unique product of
lowest exponent, using the $j$ smallest powers, and a unique one of highest
exponent, using the $j$ largest. For $v=\ordX$ the two lists of differences are
therefore $\rho_i$ and $\mu_{e+1-j}$ by Theorem~\ref{polygons}(1). They are
strictly increasing and disjoint. Lemma~\ref{shuffle} gives nonvanishing and
\eqref{pscord} at zero. For the degree formula take $v=-\deg_X$ on $\Fp(X)$. The
two lists are $-\lambda_i$ and $-\mu_j$, and are strictly increasing and disjoint
by Theorem~\ref{polygons}(2) and the choice of the $\mu_j$. Negating
\eqref{pairmin} gives \eqref{pscdeg}.

For $c\in\mathbb F_Q$ one has $c\in\Fq$ and $c^{\mu_j}=c$ for all $j$. Thus both
polynomials are invariant under $(X,Z)\mapsto(X+c,Z+c)$. Lemma~\ref{psctranslation}
removes translation in $Z$, and Lemma~\ref{invariants} gives the asserted invariant
ring in $X$. This also transports the order at zero to $c$.
\end{proof}

\begin{corollary}[(Residual degree)]\label{residual}
Let $b_t$ denote the right side of \eqref{pscord}. There is a unique $U_t\in\Fp[T]$
with $U_t(0)\ne0$ such that
\[
 S_t=(X^Q-X)^{b_t}U_t(X^Q-X).
\]
The right side of \eqref{pscdeg} minus $Qb_t$ is a nonnegative multiple of $Q$,
equal to $Q\deg U_t$.
\end{corollary}
\begin{proof}
The polynomial $X^Q-X$ has a simple zero at zero. Extract the exact power of $T$
from the unique polynomial in $T=X^Q-X$ representing $S_t$ and compare degrees.
\end{proof}

In fact $\deg S_t-Qb_t$ is always divisible by $Q(Q-1)$. For
$a\in\mathbb F_Q^\times$ the coefficient of index $i$ in either input scales under
$X\mapsto aX$ by $a^i$ by \eqref{affine} and $\mu_j\equiv1\pmod{Q-1}$. Each
determinant product has index sum $\binom{k+l}2-\binom k2-\binom l2=kl$ by
subtracting row offsets from column indices. Hence $S_t(aX)=a^{kl}S_t(X)$ and
$b_t\equiv kl\pmod{Q-1}$. Since $X^Q-X$ scales by $a$, we get $U_t(aT)=U_t(T)$, so
$U_t\in\Fp[T^{Q-1}]$.

\subsection*{Frobenius divided differences}
Let $1\le e\le r+1$ and $z_j=X^{\mu_j}$. Define the divided difference of $B_N$ in $Z$ by
\[
 \mathcal D=\sum_{j=1}^e\frac{B_N(X,z_j)}{\prod_{i\ne j}(z_j-z_i)}.
\]

\begin{corollary}\label{dd}
One has $\mathcal D=(-1)^{r-e+1} S_{e-1}\in\Fp[X^Q-X]\setminus\{0\}$.
For $c\in\mathbb F_Q$,
\[
 \ord_{X-c}\mathcal D=\sum_{i=1}^{r-e+1}\min(\rho_i,\mu_e),
 \qquad
 \deg_X\mathcal D=\sum_{i=1}^{r-e+1}\max(\lambda_i,\mu_1).
\]
\end{corollary}
\begin{proof}
The remainder of $B_N$ on division by $\Phi$ is the polynomial of
degree $<e$ interpolating the given values. By Lagrange interpolation
its coefficient of $Z^{e-1}$ is $\mathcal D$; see also \cite{deBoor}.
At $t=e-1$ the first block of the determinant has just one row.
Subtracting multiples of the shifted $\Phi$-rows replaces this row
by the remainder. Only the last of the $r-e+2$ columns can now have
a nonzero entry in that row, and the complementary minor is
unitriangular. Expansion along the row gives the asserted sign.
The formulas follow from Theorem~\ref{pscthm}. When $e=r+1$ the
remainder is $B_N$ itself and the divided difference is one.
\end{proof}

\section*{AI declaration}
The authors used AI tools to assist with exposition, language editing,
manuscript review and computational checks of small-degree examples.
The authors reviewed the AI-assisted work and take full responsibility
for the content of this paper.

\end{document}